\documentclass[12pt]{article}
\usepackage{amsmath,amssymb,amsthm,mathtools,multicol,graphicx,float}
\usepackage{lmodern}
\usepackage{tikz}
\usepackage{fbb}
\usepackage{multirow}
\usepackage[libertine]{newtxmath}
\usepackage[margin=1 in,a4paper]{geometry}

\usepackage{scalerel}
\usepackage{keytheorems}
\usepackage{zref-clever}
\zcsetup{
  tlastsep = {, and~},
    lastsep = {, and~}
}
\usepackage{booktabs}
\zcsetup{cap=true}
\usepackage{textpos}
\usepackage{hyperref}
\usepackage{authblk,enumitem}
\usepackage{lineno}
\usepackage{tcolorbox}
\usepackage{blkarray}
\usetikzlibrary{shapes.geometric, arrows.meta, positioning}

\hypersetup{
    colorlinks=true,
    citecolor=blue,
    linkcolor=blue,
    filecolor=blue,
    urlcolor=blue,
    pdftitle={Excluding a forest vertex-minor},
    pdfauthor={Mujin Choi and Sang-il Oum}
}

\newkeytheorem{theorem}[name=Theorem,parent=section,refname={Theorem,Theorems}, Refname={Theorem,Theorems}]
\newkeytheorem{lemma,proposition,corollary,conjecture,definition,remark,claim}[sibling=theorem]
\zcRefTypeSetup{claim}{
  Name-sg = Claim,
  name-sg = claim,
  Name-pl = Claims,
  name-pl = claims,
}
\zcRefTypeSetup{conjecture}{
  Name-sg = Conjecture,
  name-sg = conjecture,
  Name-pl = Conjectures,
  name-pl = conjectures,
}
\newenvironment{subproof}[1][\proofname]{\begin{proof}[#1]}{\end{proof}}

\newcommand{\rw}{\mathsf{rw}}
\newcommand{\lrw}{\mathsf{lrw}}
\newcommand{\cutrk}{\mathsf{cutrk}}
\newcommand{\obs}{\mathsf{Obs}}
\newcommand{\sub}{\mathsf{sub}}

\newcommand{\bin}{\mathsf{Bin}}

\title{Excluding a forest vertex-minor}

\author[2,1]{Mujin Choi\thanks{Supported by the Institute for Basic Science (IBS-R029-C1)}}
\affil[1]{Discrete Mathematics Group, Institute for Basic Science (IBS), Daejeon,~South~Korea}
\affil[2]{Department of Mathematical Sciences, KAIST, Daejeon, South~Korea}
\author[1,2]{Sang-il~Oum\textsuperscript{\textasteriskcentered}}
\affil[ ]{\small \textit{Email addresses:} 
\texttt{mujinchoi@kaist.ac.kr},
\texttt{sangil@ibs.re.kr}}
\date{\today}

\begin{document}

\maketitle

\begin{abstract}
We prove that every graph with sufficiently large linear rank-width has a vertex-minor isomorphic to a fixed tree.
This resolves a conjecture of Kant\'e and Kwon (2018).
Therefore, a class of graphs closed under taking vertex-minors has bounded linear rank-width if and only if it does not contain some distance-hereditary graph.
\end{abstract}

\section{Introduction}\label{sec:intro}
Rank-width, introduced by Oum and Seymour~\cite{Oum2006Approximatingcliquewidth}, is a width parameter of graphs, which measures difficulty of splitting a graph recursively into a tree-like structure by cuts of small rank.
Linear rank-width is a linear variant of rank-width, restricted to a path-like structure.
Rank-width and linear rank-width can be seen as dense analogues of tree-width and path-width, introduced by Robertson and Seymour~\cite{Robertson1983GraphMinorI,Robertson1986GraphMinorV}.
Their formal definitions will be given in \zcref{sec:prelim}.

Vertex-minor is a containment relation between graphs defined as follows.
\emph{Local complementation} at a vertex $v$ of a graph $G$ is an operation to complement the subgraph induced by the set of all neighbors of $v$.
A vertex-minor of a graph $G$ is a graph obtained from $G$ by a sequence of local complementations and vertex deletions.
When we replace a graph by its vertex-minor, neither rank-width nor linear rank-width increases, see~\cite{Kim2024Vertexminorsurvey}.

Robertson and Seymour~\cite{Robertson1983GraphMinorI} proved that every graph of sufficiently large path-width contains a fixed tree as a minor.
Motivated by this theorem, Kant\'e and Kwon~\cite{Kante2018distancehereditary} conjectured its vertex-minor analogue, for linear rank-width.
Here is our main theorem, answering their conjecture.

\begin{theorem}[label=thm:Main_Tree,store=thm:Main_Tree]
    For each tree $T$, there exists an integer $c_T$ such that every graph of linear rank-width at least $c_T$ has a vertex-minor isomorphic to $T$.
\end{theorem}

In fact, this characterizes the class of graphs of bounded linear rank-width closed under taking vertex-minors.
A graph $G$ is \emph{distance-hereditary} if for every connected induced subgraph~$H$ of $G$ and vertices $u,v$ in $H$, the distance between $u$ and $v$ in $H$ is the same as in~$G$~\cite{Howorka1977}.
Oum~\cite{OUM200579} showed that distance-hereditary graphs are precisely graphs of rank-width at most $1$.

\begin{theorem}[label=thm:Main_Theorem2,store=thm:Main_Theorem2]
    Let $\mathcal{C}$ be a class of graphs closed under taking vertex-minors.
    Then $\mathcal{C}$ has bounded linear rank-width if and only if some distance-hereditary graph is not contained in $\mathcal{C}$.
\end{theorem}
\begin{proof}[Proof assuming \zcref{thm:Main_Tree}]
    First, observe that trees have unbounded linear rank-width.
    This follows from a theorem of Adler and Kant\'{e}~\cite{Adler2015linearrankwidthoftrees} and Robertson and Seymour~\cite{Robertson1983GraphMinorI}.
    Note that every tree is distance-hereditary.

    Now, we use the fact that every distance-hereditary graph is a vertex-minor of a tree, proved by Kwon and Oum~\cite{Kwon2014smallrankwidth}.
    Therefore, if $\mathcal{C}$ does not contain some distance-hereditary graph, then $\mathcal{C}$ does not contain some tree $T$.
    Thus no graph in $\mathcal{C}$ has a vertex-minor isomorphic to $T$.
    By \zcref{thm:Main_Tree}, $\mathcal{C}$ has bounded linear rank-width.
\end{proof}

Here is a brief sketch of our proof.
Geelen, Kwon, McCarty, and Wollan~\cite{Geelen2023GridTheoremforVertexMinor} showed that every graph of large rank-width has a vertex-minor isomorphic to a fixed circle graph.
Since every tree is a circle graph, we may assume that the rank-width of $G$ is small.

Boja\'{n}czyk and Ohlmann~\cite{bojanczyk2026treesgraphslargelinear} characterized a list of unavoidable induced subgraphs up to bounded `flips' such that every graph class of bounded rank-width and unbounded linear rank-width contains an induced subgraph in the list.
A \emph{$t$-flip} is an operation that, for a given pair $(\mathcal{P},F)$ of a collection $\mathcal{P}$ of $t$ disjoint vertex subsets $P_1,\ldots,P_t$ and a subset $F\subseteq \mathcal{P}^2$, changes the adjacency between every pair of vertices $u$ and $v$ if $u\in P_i$ and $v\in P_j$ for some $(P_i,P_j)\in F$.

We first show that if a graph has a vertex-minor isomorphic to a large complete binary tree, then after applying an arbitrary $t$-flip, we can still find a vertex-minor isomorphic to a desired tree.
Finally, we find a vertex-minor isomorphic to a large complete binary tree from each of the graphs in the list of Boja\'{n}czyk and Ohlmann.
This part is our main contribution, which is the most technical part of our proof since the graphs in the list are constructed recursively in a highly complicated manner.

\medskip
This paper is organized as follows.
\zcref{sec:prelim} reviews several definitions and known theorems, including the formal definitions of linear rank-width and vertex-minor.
In \zcref{sec:obstruction}, we state the result of Boja\'{n}czyk and Ohlmann~\cite{bojanczyk2026treesgraphslargelinear}.
Next, in \zcref{sec:kflip}, we show that if a graph has a vertex-minor isomorphic to a complete binary tree, then its flipped graph also has a vertex-minor isomorphic to a smaller complete binary tree.
In \zcref{sec:findingtree,sec:halfgraph}, we show that the graphs from \zcref{sec:obstruction} have a vertex-minor isomorphic to a complete binary tree.
Lastly, in \zcref{sec:Finalproof}, we prove \zcref{thm:Main_Tree}.

\section{Preliminaries}\label{sec:prelim}
For two sets $X$ and $Y$, their \emph{symmetric difference}, denoted by $X\triangle Y$, is the set $(X\setminus Y)\cup (Y\setminus X)$.
For an integer $n$, we denote by $[n]$ the set of positive integers less than or equal to $n$.

A vertex set $A$ of a graph $G$ is called \emph{independent} if no two vertices in $A$ are adjacent.
For a vertex $v$ of a graph $G$, we denote by $N_G(v)$ the set of neighbors of $v$ in $G$ and let $N_G[v]=\{v\}\cup N_G(v)$.
We denote by $G-X$ the graph obtained from $G$ by removing all vertices in $X$ and all edges incident with vertices in $X$.

For a graph $G$ and an integer $k$, let $kG$ be a graph obtained by taking disjoint union of~$k$ copies of $G$.

For a non-negative integer $k$ and an edge $e$ of a graph $G$, \emph{subdividing $e$ by $k$ times} is an operation that replaces $e$ by a path of length $k+1$ whose ends are the ends of $e$ and internal vertices are disjoint from the vertices of $G$.
A \emph{subdivision} of $G$ is a graph obtained from $G$ by subdividing some edges of $G$.
An \emph{even subdivision} of $G$ is a graph obtained from $G$ by subdividing some edge of $G$ by even number of times.
The \emph{incidence graph}, denoted by $I(G)$, is a $1$-subdivision of $G$.
For an edge set $F\subseteq E(G)$, an \emph{$F$-subdivision} of $G$ is a graph obtained from~$G$ by subdividing some edges of $F$.

A \emph{half graph}, denoted by $\overline{K_n}\boxbslash\overline{K_n}$, is a bipartite graph with a bipartition $\{u_1,u_2,\ldots,u_n\}\cup\{v_1,v_2,\ldots,v_n\}$ where $u_iv_j$ is an edge if and only if $i\leq j$.

\subsection{Vertex-minors and pivot-minors.}
Let $G$ be a graph and let $v$ be a vertex.
The graph obtained by applying \emph{local complementation} at $v$ to $G$ is
\[ G*v\coloneq (V(G),E(G)\triangle \{xy\colon x,y\in N_G(v),\ x\neq y\}). \]
We say that two graphs are \emph{locally equivalent} if one can be obtained from the other by a sequence of local complementations.
We say that a graph $H$ is a \emph{vertex-minor} of a graph~$G$ if~$H$ is an induced subgraph of a graph locally equivalent to~$G$.
It is easy to see that if a graph~$H$ is a subdivision of $G$, then $H$ has a vertex-minor isomorphic to $G$.

Note that local complementations need not commute: in general, $G*u*v$ and $G*v*u$ are not necessarily equal, unless $u$ and $v$ are non-adjacent.
For an independent set $A=\{v_1,\ldots,v_k\}\subseteq V(G)$, we may write $G*A=G*v_1*\cdots*v_k$.

\smallskip
For a graph $G$ and disjoint vertex sets $X,Y\subseteq V(G)$, we denote by $G*(X,Y)$ the graph $(V(G),E(G)\triangle\{xy\colon x\in X,y\in Y \})$.
In general, $G*(X,Y)$ is not necessarily locally equivalent to~$G$.

\smallskip
For an edge $uv$ of $G$, the graph obtained by \emph{pivoting} $uv$ is
\[ G\wedge uv \coloneq G*u*v*u.\]
From the following lemma, we can see that this is well-defined since $G*u*v*u=G*v*u*v$.

\begin{lemma}[label=lem:pivot,note={Oum~\cite{OUM200579}}]
    Let $uv$ be an edge of a graph $G$.
    Let
    \begin{align*}
        A&=N_G(u)\setminus N_G[v]\\
        B&=N_G(v)\setminus N_G[u]\\
        C&=N_G(u)\cap N_G(v).
    \end{align*}
    Then $G\wedge uv$ is identical to the graph $G*(A,B)*(A,C)*(B,C)$ after exchanging the labels of $u$ and $v$.
\end{lemma}

We say that a graph $H$ is a \emph{pivot-minor} of a graph $G$ if $H$ is an induced subgraph of a graph that can be obtained from $G$ by applying a sequence of pivoting edges.
It is easy to see that if a graph $H$ is an even subdivision of $G$, then $H$ has a pivot-minor isomorphic to~$G$.

\subsection{Principal pivot transformation.}
For a graph $G$, we denote by $A_G$ the adjacency matrix of $G$ over the binary field.

For sets $X$ and $Y$, an $X\times Y$ matrix is a matrix whose rows and columns are indexed by $X$ and $Y$, respectively.
For an $X\times Y$ matrix $A$ and subsets $X'\subseteq X$ and $Y'\subseteq Y$, let $A[X',Y']$ be the $X'\times Y'$ submatrix of $A$.
In the case where $X'=Y'$, we simply write $A[X']=A[X',Y']$.

A \emph{skew-symmetric matrix} is a matrix $A$ whose diagonal entries are zero and $A=-A^\top$.

Let $V$ be a finite set and let $X\subseteq V$.
Let $M$ be a skew-symmetric matrix.
If $A=M[X]$ is non-singular, then we define the \emph{principal pivot transformation} of $M$ with respect to $X$, denoted by $M*X$, as follows:
\[
    M*X= \begin{blockarray}{c>{\scriptstyle}c>{\scriptstyle}c}
      & X & V\setminus X\\
    \begin{block}{>{\scriptstyle}c(cc)}
      X & A^{-1} & A^{-1}B\\
      V\setminus X & -CA^{-1} & D-CA^{-1}B\\
    \end{block}
\end{blockarray}, \text{ where } M=\begin{blockarray}{c>{\scriptstyle}c>{\scriptstyle}c}
      & X & V\setminus X\\
    \begin{block}{>{\scriptstyle}c(cc)}
      X & A & B\\
      V\setminus X & C & D\\
    \end{block}
\end{blockarray}.
\]
We use the convention that the $\emptyset\times \emptyset$ matrix is non-singular.

The following lemma is well known; see, for instance,
Kwon and Oum~\cite{Kwon2014smallrankwidth}.

\begin{lemma}\label{lem:Adjacency_pivot}
    If $uv$ is an edge of a graph $G$, then $A_{G\wedge uv}=A_G*\{u,v\}$.
\end{lemma}

When we need to apply principal pivot transformations several times, we can use the following theorem.

\begin{theorem}\label{thm:tucker}
  Let $M$ be a $V\times V$ matrix over a field, and let $X,Y\subseteq V$ be such that $M[X]$ is non-singular.
  \begin{enumerate}[label=\textup{(\roman*)}]
    \item \textup{(Tucker~\cite{tucker1960combinatorial})} The matrix $(M*X)[Y]$ is non-singular if and only if $M[X\triangle Y]$ is non-singular.
    \item \textup{(Geelen~\cite[Theorem 2.8]{Geelen1995MatchingsMA})} If $(M*X)[Y]$ is non-singular, then $(M*X)*Y=M*(X\triangle Y)$.
  \end{enumerate}
\end{theorem}

By \zcref{lem:Adjacency_pivot,thm:tucker}, we obtain the following corollary, which can be used to track the adjacency matrix of a graph after pivoting several edges at once.
For the completeness of our paper, we include the proof.

\begin{corollary}\label{cor:Matrixpivot}
    Let $G$ and $H$ be graphs on the same vertex set, and let $X\subseteq V(G)$.
    Then the following are equivalent:
    \begin{enumerate}[label=\textup{(\roman*)}]
        \item There is a sequence of pairs of vertices $(u_1,v_1),\ldots,(u_k,v_k)$ such that $G\wedge u_1v_1\wedge \cdots \wedge u_kv_k$ is well-defined and equal to $H$, and $X=\{u_1,v_1\}\triangle \cdots \triangle \{u_k,v_k\}$.
        \item $A_G[X]$ is non-singular and $A_G*X=A_H$.
    \end{enumerate}
\end{corollary}
\begin{proof}
    First, suppose that we have a sequence of pairs of vertices $(u_1,v_1),\ldots,(u_k,v_k)$ that satisfies the first condition.
    Then by \zcref{lem:Adjacency_pivot,thm:tucker}, $A_H=A_G*\{u_1,v_1\}*\cdots *\{u_k,v_k\}=A_G*(\{u_1,v_1\}\triangle \cdots \triangle \{u_k,v_k\})$.
    Also by \zcref{thm:tucker}(i), since $(A_G*X)[\emptyset]$ is non-singular, $A_G[X]$ is also non-singular.

    Conversely, suppose that $A_G[X]$ is non-singular and $A_G*X=A_H$.
    We use induction on the size of $X$.
    If $|X|\leq 1$, then since $A_G$ is skew-symmetric, we have $X=\emptyset$.
    So the statement holds trivially since $A_G=A_H$.

    Now suppose that $|X|\geq 2$.
    Since $A_G[X]$ is non-singular, there should be a non-zero entry of $A_G[X]$, so we can find $u,v\in V(G)$ such that $A_G[\{u,v\}]$ is non-singular.
    Note that in this case, $uv$ is an edge of $G$.
    Let $Y=X\setminus \{u,v\}$.
    Then by \zcref{thm:tucker}, $(A_G*\{u,v\})[Y]$ is non-singular and $A_G*X=(A_G*\{u,v\})*Y$.
    By \zcref{lem:Adjacency_pivot}, $A_G*\{u,v\}=A_{G\wedge uv}$, so from the induction hypothesis, there is a sequence of pairs of vertices $(u_1,v_1),\ldots,(u_\ell,v_\ell)$ such that $(G\wedge uv)\wedge u_1v_1\wedge\cdots \wedge u_\ell v_\ell$ is well-defined and equal to $H$, and $Y=\{u_1,v_1\}\triangle \cdots \triangle \{u_\ell,v_\ell\}$.
    This completes the proof.
\end{proof}

Therefore, if $A_G[X]$ is non-singular, then we define $G\wedge X$ to be a graph whose adjacency matrix is $A_G*X$.
By \zcref{cor:Matrixpivot}, $G\wedge X$ can be obtained from $G$ by applying a sequence of pivots to $G$.
In particular, if $G[X]$ has a unique perfect matching, then $A_G[X]$ is non-singular, and therefore, $G\wedge X$ is well-defined.

\subsection{Linear rank-width and rank-width.}
Let us review the linear rank-width~\cite{Kim2024Vertexminorsurvey}, which is a linear variant of rank-width.

Let $G$ be a graph.
The \emph{cut-rank function} of $G$ is the function $\cutrk_G:2^{V(G)}\rightarrow \mathbb{Z}$ such that for each $X\subseteq V(G)$,
\[
 \cutrk_G(X)=\mathsf{rank}(A_G[X,V(G)\setminus X]).
\]

The \emph{width} of an ordering $(v_1,v_2,\cdots, v_n)$ of the vertex set $V(G)$ is defined as
\[
 \max_{1\leq i\leq n}\{\cutrk_G(\{v_1,\cdots,v_i\})\}.
\]
The \emph{linear rank-width} of $G$, denoted by $\lrw(G)$, is defined as the minimum width over all orderings of the vertices of $G$.

\medskip
For the completeness of this paper, we include the definition of the rank-width, defined by Oum and Seymour~\cite{Oum2006Approximatingcliquewidth}.
In fact, to understand our proof, we only need the following theorem.
A \emph{circle graph} is the intersection graph of chords of a circle.

\begin{theorem}[label=thm:rwGridTheorem, note={Geelen, Kwon, McCarty, and Wollan~\cite{Geelen2023GridTheoremforVertexMinor}}]
    For a circle graph $H$, there is an integer $c_H$ such that if the rank-width of a graph $G$ is at least~$c_H$, then $G$ has a vertex-minor isomorphic to~$H$.
\end{theorem}

A tree is called \emph{subcubic} if its vertices have degree $1$, $2$, or $3$.
A \emph{rank-decomposition} of a graph~$G$ is a pair $(T,\mathcal{L})$ of a subcubic tree $T$ and a bijection $\mathcal{L}$ from $V(G)$ to the set of leaves of $T$.
For every edge $e$ of $T$, $T-e$ gives a partition $(A_e,B_e)$ of the leaves of $T$ and the \emph{width} of an edge $e$ in $T$ is defined as $\cutrk_G(\mathcal{L}^{-1}(A_e))$.
The \emph{width} of $(T,\mathcal{L})$ is defined as the maximum width of all edges of $T$.
The \emph{rank-width} of a graph $G$, denoted by $\rw(G)$, is the minimum width of all rank-decompositions of $G$.
If $|V(G)|\leq 1$, then $G$ admits no rank-decomposition and we define the rank-width of $G$ to be $0$.

\subsection{Complete binary trees.}
\begin{figure}
	\centering
	\begin{tikzpicture}
		\tikzstyle{v}=[circle, draw, solid, fill=black, inner sep=0pt, minimum width=3pt]
		\node [v,label=above:$v^1_0$] (v01) at (0,0) {};
		\node [v,label=above left:$v^1_1$] (v11) at (-2,-1) {};
		\node [v,label=above right:$v^2_1$] (v12) at (2,-1) {};
		\node [v,label=above left:$v^1_2$] (v21) at (-3,-2) {};
		\node [v,label=above right:$v^2_2$] (v22) at (-1,-2) {};
		\node [v,label=above left:$v^3_2$] (v23) at (1,-2) {};
		\node [v,label=above right:$v^4_2$] (v24) at (3,-2) {};
		\node [v,label=below:$v^1_3$] (v31) at (-3.5,-3) {};
		\node [v,label=below:$v^2_3$] (v32) at (-2.5,-3) {};
		\node [v,label=below:$v^3_3$] (v33) at (-1.5,-3) {};
		\node [v,label=below:$v^4_3$] (v34) at (-0.5,-3) {};
		\node [v,label=below:$v^5_3$] (v35) at (0.5,-3) {};
		\node [v,label=below:$v^6_3$] (v36) at (1.5,-3) {};
		\node [v,label=below:$v^7_3$] (v37) at (2.5,-3) {};
		\node [v,label=below:$v^8_3$] (v38) at (3.5,-3) {};
		\draw (v01)--(v11) (v01)--(v12);
		\draw (v11)--(v21) (v11)--(v22);
		\draw (v12)--(v23) (v12)--(v24);
		\draw (v21)--(v31) (v21)--(v32);
		\draw (v22)--(v33) (v22)--(v34);
		\draw (v23)--(v35) (v23)--(v36);
		\draw (v24)--(v37) (v24)--(v38);
	\end{tikzpicture}
\caption{The complete binary tree $\mathsf{Bin}_3$.}
\label{fig:Bin}
\end{figure}
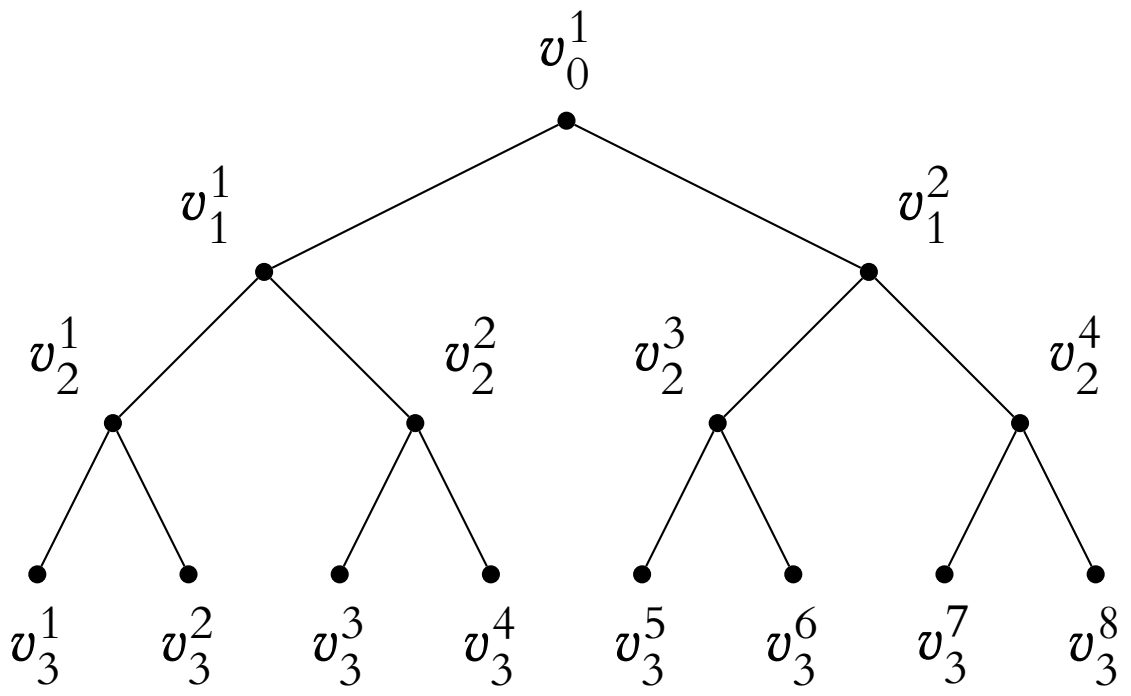

For a nonnegative integer $k$, the \emph{complete binary tree} of height $k$, denoted by $\mathsf{Bin}_k$, is the rooted tree with vertex set
\[ V(\mathsf{Bin}_k)=\{v_i^j\colon i\in[k]\cup\{0\}, j\in [2^i] \} \]
and edge set 
\[ E(\mathsf{Bin}_k)=\bigcup_{i\in [k-1]\cup\{0\},\ j\in [2^i]}\{ v_i^j v_{i+1}^{2j-1},v_i^j v_{i+1}^{2j}\}. \]
See \zcref{fig:Bin} for an example.
We will use this labeling of vertices for $\mathsf{Bin}_k$ throughout the paper.

Kant\'{e} and Kwon~\cite{Kante2018distancehereditary} showed that every tree $T$ is a pivot-minor of some subcubic tree $T'$ with $|V(T')|\leq 5|V(T)|$.
Since every subcubic tree on $n$ vertices is an induced subgraph of $\mathsf{Bin}_{n}$, we obtain the following lemma.

\begin{lemma}\label{lem:Every_tree}
    Let $T$ be an $n$-vertex tree.
    Then $\mathsf{Bin}_{5n}$ has a pivot-minor isomorphic to $T$.
\end{lemma}

Therefore, instead of finding each tree as a vertex-minor, we will simply find a complete binary tree as a vertex-minor.

\subsection{$t$-flip.}
We present the definition of a $t$-flip, following~\cite{Campbell2025}.
Let $G$ be a graph and let $\mathcal{P}$ be a collection of pairwise disjoint non-empty subsets of $V(G)$.
For each vertex $v\in V(G)$, if $v$ is contained in $X\in \mathcal{P}$, we denote $\mathcal{P}(v)=X$, and otherwise we let $\mathcal{P}(v)=\{v\}$.
A subset $F$ of $\mathcal{P}^2$ is called \emph{symmetric} if for all $X,X'\in \mathcal{P}$, $(X,X')\in F$ implies $(X',X)\in F$.
A \emph{$t$-flip} of~$G$ is a pair $(\mathcal{P},F)$ of a collection $\mathcal{P}$ of at most $t$ pairwise disjoint non-empty subsets of $V(G)$ and a symmetric subset $F\subseteq \mathcal{P}^2$.

Now we describe the graph obtained by applying a $t$-flip $(\mathcal{P},F)$.
Let $G\oplus (\mathcal{P},F)$ be a graph with vertex set $V(G)$ such that distinct vertices $u$ and $v$ are adjacent in $G\oplus (\mathcal{P},F)$ if and only if either
\begin{itemize}
    \item $uv\notin E(G)$ and $(\mathcal{P}(u),\mathcal{P}(v))\in F$, or
    \item $uv\in E(G)$ and $(\mathcal{P}(u),\mathcal{P}(v))\notin F$.
\end{itemize} 
We say that $H$ is a \emph{$t$-flipped graph} of $G$ if there is a $t$-flip $(\mathcal{P},F)$ such that $H=G\oplus (\mathcal{P},F)$.

\subsection{Words.}
When we define graphs, we will often index the vertices by a word on $\{0,1\}$.
We denote the empty word by $\varepsilon$.
For a word $s$, we denote the length of $s$ by $|s|$.
We denote the set of words of length $k$ by $\{0,1\}^k$ and the set of words of length at most $k$ by $\{0,1\}^{\leq k}$.
For simplicity, we also let $\{0,1\}^{\leq -1}=\{0,1\}^{-1}=\emptyset$.

For two words $\sigma_1$ and $\sigma_2$, we denote by $\sigma_1\sigma_2$ the concatenation of $\sigma_1$ and $\sigma_2$.
For a word~$\sigma$ and $i\in [|\sigma|]$, let $\sigma_i$ denote the $i$-th letter of $\sigma$.
Let $0^k$ and $1^k$ denote the length-$k$ words whose $i$-th position is $0$ and $1$ for each $i\in [k]$, respectively.

Let us define a partial order on the set of all words that is the disjoint union of linear orders (or lexicographic orders) as follows.
For two words $r_1r_2\cdots r_k$ and $s_1s_2\cdots s_\ell$ with $r_i,s_j\in \{0,1\}$ for all $i,j$, we say $r_1r_2\cdots r_k\preccurlyeq s_1s_2\cdots s_\ell$ if $k=\ell$ and for $i_0=\min(\{k+1\}\cup \{j\in[k]: r_j\neq s_j \})$, we have either $i_0=k+1$ or $r_{i_0}< s_{i_0}$.
We write $r_1r_2\cdots r_k\prec s_1s_2\cdots s_\ell$ if $r_1r_2\cdots r_k\preccurlyeq s_1s_2\cdots s_\ell$ and $r_1r_2\cdots r_k\neq s_1s_2\cdots s_\ell$.
For a word $\sigma$, we write $S(\sigma)$ for the \emph{immediate successor} of $\sigma$. 
In other words, $S(\sigma)$ is a word $\sigma'$ such that $\sigma\prec \sigma'$ and there is no word $\sigma''$ such that $\sigma\prec \sigma''\prec \sigma'$.
Note that not every word has an immediate successor;~$1^k$ has no immediate successor for every $k$.
The \emph{immediate predecessor} $S^{-}(\sigma)$ of a word $\sigma$ is defined as a word $\sigma'$ whose immediate successor is $\sigma$.

\section{Obstructions}\label{sec:obstruction}
Let us review the theorem by Boja\'{n}czyk and Ohlmann~\cite{bojanczyk2026treesgraphslargelinear}, which is the central ingredient for our proof.
Boja\'{n}czyk and Ohlmann~\cite{bojanczyk2026treesgraphslargelinear} constructed eleven graph classes\footnote{Boja\'{n}czyk and Ohlmann constructed sixteen graph classes. However, some of these classes differ from one another only by subdivision, and hence are equivalent under taking vertex-minors. More precisely, their obstructions $E'$, $H'$, and $I'$ are subdivisions of obstructions $E$, $H$, and $I$, respectively, and we merge each with the latter; their obstructions duo $F$ and duo $G$ account for our $\obs(F,k)$, $\obs(\overline{F},k)$, $\obs(G,k)$, and $\obs(\overline{G},k)$.}, whose flipped graphs are unavoidable induced subgraphs for classes of unbounded linear rank-width and bounded rank-width.

In \cite{bojanczyk2026treesgraphslargelinear}, Boja\'{n}czyk and Ohlmann stated the theorem in terms of clique-width and linear clique-width.
Oum and Seymour~\cite{Oum2006Approximatingcliquewidth} showed that a graph class $\mathcal{C}$ has bounded rank-width if and only if $\mathcal{C}$ has bounded clique-width.
Similarly, a graph class $\mathcal{C}$ has bounded linear rank-width if and only if $\mathcal{C}$ has bounded linear clique-width; see~\cite{OUM2017Rank-width:results}.
Thus we can state as follows:

\begin{theorem}[label=thm:The_blackbox,note={Boja\'{n}czyk and Ohlmann~\cite[Theorem 3.7]{bojanczyk2026treesgraphslargelinear}}]
    Let $\mathcal{C}$ be a class of graphs of bounded rank-width and unbounded linear rank-width.
    Then there exist an integer $t$ and an obstruction $O\in \mathcal{O}$ such that for every $k\geq 0$, some graph in $\mathcal{C}$ contains an induced subgraph isomorphic to a $t$-flipped graph of some $\mathsf{sub}(O,k)$-subdivision of $\obs(O,k)$.
\end{theorem}

Now we define the eleven graph classes.
Let $\mathcal{O}=\{A,B,C,D,E,F,\overline{F},G,\overline{G},H,I\}$.
For each non-negative integer $k$ and for each $O\in \mathcal{O}$, we will define a graph $\obs(O,k)$.
For each $\obs(O,k)$, we also define a set of edges $\sub(O,k)\subseteq E(\obs(O,k))$.

\subsection{Four obstructions based on the complete binary trees}

First we define four obstructions based on the complete binary trees.

\begin{description}
    \item[Type $A$.]
    Let $\obs(A,k)=\mathsf{Bin}_k$ be the complete binary tree of height $k$ and let $\sub(A,k)=E(\obs(A,k))$.
    \item[Type $B$.]
    Let $B_k$ be the graph obtained from $\mathsf{Bin}_k$ by subdividing each edge and adding a degree~$1$ vertex adjacent to its root.
    Let $\obs(B,k)$ be the line graph of $B_k$ and let $\sub(B,k)$ be the set of edges of $\obs(B,k)$ that are not contained in a triangle.
    \item[Type $C$.]
    Let $\obs(C,k)$ be the transitive closure of $\mathsf{Bin}_k$.
    In other words,
    \begin{align*}
    V(\obs(C,k))=&\ V(\mathsf{Bin}_k) \text{ and}\\
    E(\obs(C,k))=&\ \{uv\colon u,v\in V(\mathsf{Bin}_k),\ v\text{ is an ancestor of }u\}.
    \end{align*}
    Let $\sub(C,k)=\emptyset$.
    \item[Type $D$.]
    Let $\obs(D,0)=\obs(C,0)$ and $\obs(D,k)=\obs(C,k)-E(\obs(C,k-1))$ for $k\geq 1$.
In other words,
    \begin{align*}
    V(\obs(D,k))=&\ V(\mathsf{Bin}_k) \text{ and}\\
    E(\obs(D,k))=&\ \{uv\colon u,v\in V(\mathsf{Bin}_k),\ u\text{ is a leaf and } v\text{ is an ancestor of }u\}.
    \end{align*}
    Let $\sub(D,k)=\emptyset$.
\end{description}

See \zcref{fig:Comp_Tree} for illustrations.
For the sake of simplicity, we will say that a vertex $u$ is an \emph{ancestor} of a vertex $v$ in $\obs(C,k)$ or $\obs(D,k)$ if $u$ is an ancestor of $v$ in $\mathsf{Bin}_k$.

\begin{center}
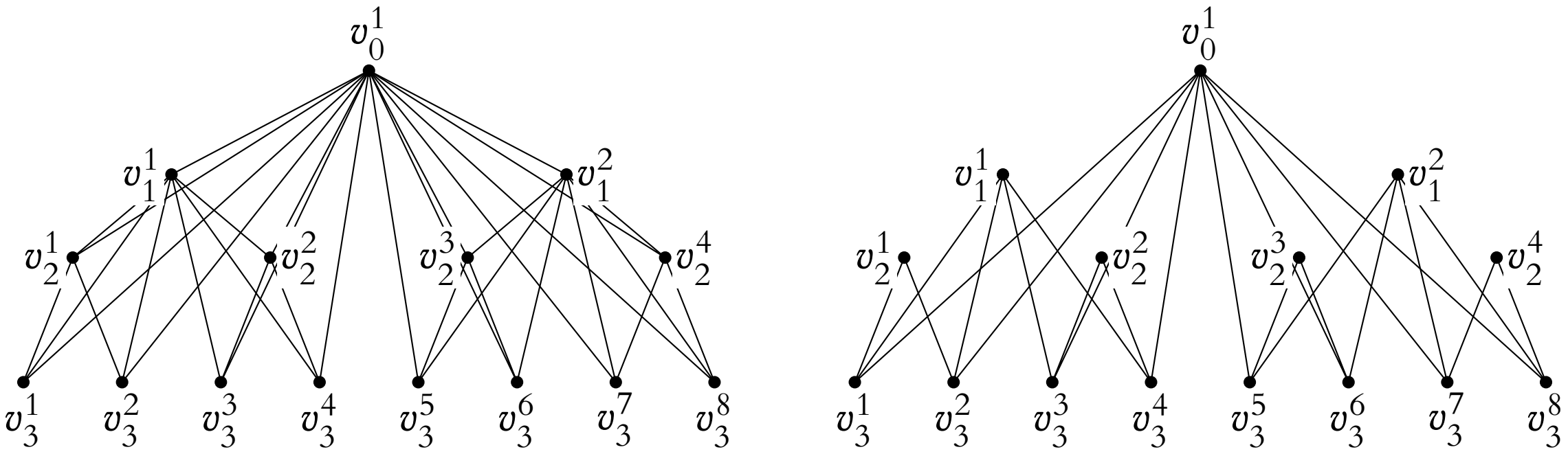
\begin{figure}[t]
	\centering
	\begin{tikzpicture}
		\tikzstyle{v}=[circle, draw, solid, fill=black, inner sep=0pt, minimum width=3pt]
		\tikzstyle{w}=[solid, fill=white, inner sep=1pt]
		\begin{scope}[xshift=0cm]
\coordinate (v01) at (0,1.5);
			\coordinate (v11) at (-1.9,0.5);
			\coordinate (v12) at (1.9,0.5);
			\coordinate (v21) at (-2.85,-0.3);
			\coordinate (v22) at (-0.95,-0.3);
			\coordinate (v23) at (0.95,-0.3);
			\coordinate (v24) at (2.85,-0.3);
			\coordinate (v31) at (-3.325,-1.5);
			\coordinate (v32) at (-2.375,-1.5);
			\coordinate (v33) at (-1.425,-1.5);
			\coordinate (v34) at (-0.475,-1.5);
			\coordinate (v35) at (0.475,-1.5);
			\coordinate (v36) at (1.425,-1.5);
			\coordinate (v37) at (2.375,-1.5);
			\coordinate (v38) at (3.325,-1.5);
			\draw (v01)--(v11);
			\draw (v01)--(v12);
			\draw (v01)--(v21) (v11)--(v21);
			\draw (v01)--(v22) (v11)--(v22);
			\draw (v01)--(v23) (v12)--(v23);
			\draw (v01)--(v24) (v12)--(v24);
			\draw (v01)--(v31) (v11)--(v31) (v21)--(v31);
			\draw (v01)--(v32) (v11)--(v32) (v21)--(v32);
			\draw (v01)--(v33) (v11)--(v33) (v22)--(v33);
			\draw (v01)--(v34) (v11)--(v34) (v22)--(v34);
			\draw (v01)--(v35) (v12)--(v35) (v23)--(v35);
			\draw (v01)--(v36) (v12)--(v36) (v23)--(v36);
			\draw (v01)--(v37) (v12)--(v37) (v24)--(v37);
			\draw (v01)--(v38) (v12)--(v38) (v24)--(v38);
			\node [v,label={[w]above:$v^1_0$}] at (v01) {};
			\node [v,label={[w]left:$v^1_1$}] at (v11) {};
			\node [v,label={[w]right:$v^2_1$}] at (v12) {};
			\node [v,label={[w]left:$v^1_2$}] at (v21) {};
			\node [v,label={[w]right:$v^2_2$}] at (v22) {};
			\node [v,label={[w]left:$v^3_2$}] at (v23) {};
			\node [v,label={[w]right:$v^4_2$}] at (v24) {};
			\node [v,label={[w]below:$v^1_3$}] at (v31) {};
			\node [v,label={[w]below:$v^2_3$}] at (v32) {};
			\node [v,label={[w]below:$v^3_3$}] at (v33) {};
			\node [v,label={[w]below:$v^4_3$}] at (v34) {};
			\node [v,label={[w]below:$v^5_3$}] at (v35) {};
			\node [v,label={[w]below:$v^6_3$}] at (v36) {};
			\node [v,label={[w]below:$v^7_3$}] at (v37) {};
			\node [v,label={[w]below:$v^8_3$}] at (v38) {};
		\end{scope}
		\begin{scope}[xshift=8cm]
\coordinate (v01) at (0,1.5);
			\coordinate (v11) at (-1.9,0.5);
			\coordinate (v12) at (1.9,0.5);
			\coordinate (v21) at (-2.85,-0.3);
			\coordinate (v22) at (-0.95,-0.3);
			\coordinate (v23) at (0.95,-0.3);
			\coordinate (v24) at (2.85,-0.3);
			\coordinate (v31) at (-3.325,-1.5);
			\coordinate (v32) at (-2.375,-1.5);
			\coordinate (v33) at (-1.425,-1.5);
			\coordinate (v34) at (-0.475,-1.5);
			\coordinate (v35) at (0.475,-1.5);
			\coordinate (v36) at (1.425,-1.5);
			\coordinate (v37) at (2.375,-1.5);
			\coordinate (v38) at (3.325,-1.5);
			\draw (v01)--(v31) (v11)--(v31) (v21)--(v31);
			\draw (v01)--(v32) (v11)--(v32) (v21)--(v32);
			\draw (v01)--(v33) (v11)--(v33) (v22)--(v33);
			\draw (v01)--(v34) (v11)--(v34) (v22)--(v34);
			\draw (v01)--(v35) (v12)--(v35) (v23)--(v35);
			\draw (v01)--(v36) (v12)--(v36) (v23)--(v36);
			\draw (v01)--(v37) (v12)--(v37) (v24)--(v37);
			\draw (v01)--(v38) (v12)--(v38) (v24)--(v38);
			\node [v,label={[w]above:$v^1_0$}] at (v01) {};
			\node [v,label={[w]left:$v^1_1$}] at (v11) {};
			\node [v,label={[w]right:$v^2_1$}] at (v12) {};
			\node [v,label={[w]left:$v^1_2$}] at (v21) {};
			\node [v,label={[w]right:$v^2_2$}] at (v22) {};
			\node [v,label={[w]left:$v^3_2$}] at (v23) {};
			\node [v,label={[w]right:$v^4_2$}] at (v24) {};
			\node [v,label={[w]below:$v^1_3$}] at (v31) {};
			\node [v,label={[w]below:$v^2_3$}] at (v32) {};
			\node [v,label={[w]below:$v^3_3$}] at (v33) {};
			\node [v,label={[w]below:$v^4_3$}] at (v34) {};
			\node [v,label={[w]below:$v^5_3$}] at (v35) {};
			\node [v,label={[w]below:$v^6_3$}] at (v36) {};
			\node [v,label={[w]below:$v^7_3$}] at (v37) {};
			\node [v,label={[w]below:$v^8_3$}] at (v38) {};
		\end{scope}
	\end{tikzpicture}
\caption{$\obs(C,3)$ (left) and $\obs(D,3)$ (right).}
\label{fig:Comp_Tree}
\end{figure}
\end{center}

\subsection{Seven obstructions based on the half graphs}

\paragraph{Type $E$.}

For each integer $k\geq 0$, we recursively define a bipartite graph $\obs(E,k)$ with a bipartition $V(\obs(E,k))=U_k\cup V_k$, where $U_k=\{u^r_{k-|r|}\colon r\in \{0,1\}^{\leq k}\}$ and $V_k=\{v^r_{k-|r|}\colon r\in \{0,1\}^{\leq k}\}$.

For the base case, let $\obs(E,0)$ consist of the single edge $u_0^\varepsilon v_0^\varepsilon$.
Thus, $\obs(E,0)$ is isomorphic to $K_2$.

Now suppose that the graph $\obs(E,k-1)$ with a bipartition $V(\obs(E,k-1))=U_{k-1}\cup V_{k-1}$ has been defined.
Let $\obs(E,k)$ be the graph on $U_{k}\cup V_{k}$ such that two vertices $u^r_{k-|r|}$ and~$v^s_{k-|s|}$ are adjacent in $\obs(E,k)$ if and only if one of the following holds.
\begin{enumerate}
    \item $u^{r'}_{k-1-|r'|}$ is adjacent to $v^{s'}_{k-1-|s'|}$ in $\obs(E,k-1)$ where $r=ir'$ and $s=is'$ for some $i\in \{0,1\}$ and $r',s'\in \{0,1\}^{\leq k-1}$.
    \item $r=0r'$ and $s=1s'$ for some  $r',s'\in \{0,1\}^{\leq k-1}$.
    \item $r=s=\varepsilon$.
\end{enumerate}
Let 
\[\sub(E,k)=\{ u^r_{k-|r|}v^r_{k-|r|}\colon r\in \{0,1\}^{\leq k-1} \}.\]

It is easy to see that $\obs(E,k)$ is obtained from the disjoint union of two copies of $\obs(E,k-1)$ by joining every vertex of $U_{k-1}$ from one copy to every vertex of $V_{k-1}$ of the other copy, and adding an isolated edge $u_{k}^\varepsilon v_{k}^\varepsilon$.
See \zcref{fig:Example_E} for illustrations.
Note that the vertex set $\{u_0^s\colon s\in \{0,1 \}^k\}\cup \{v_0^s\colon s\in \{0,1\}^k\}$ induces a half graph $\overline{K_{2^{k}}}\boxbslash \overline{K_{2^k}}$ which does not share a vertex with edges in $\sub(E,k)$.

\begin{center}
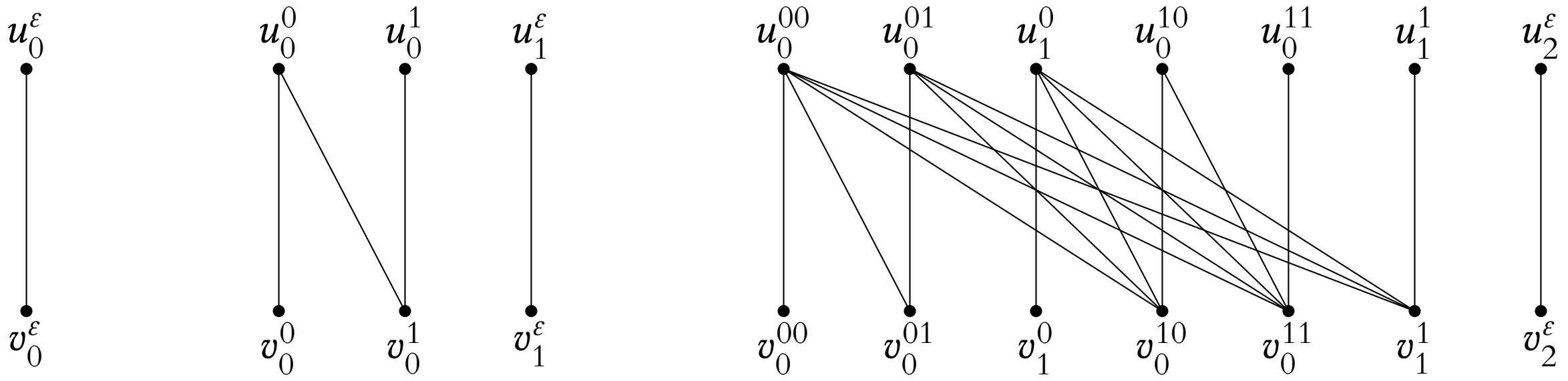
\begin{figure}[t]
	\centering
	\begin{tikzpicture}
		\tikzstyle{v}=[circle, draw, solid, fill=black, inner sep=0pt, minimum width=3pt]
		\tikzstyle{w}=[solid, fill=white, inner sep=1pt]
\coordinate (aue) at (-7.5,1.2);
		\coordinate (ave) at (-7.5,-1.2);
		\draw (aue)--(ave);
		\node [v,label={[w]above:$u_{0}^\varepsilon$}] at (aue) {};
		\node [v,label={[w]below:$v_{0}^\varepsilon$}] at (ave) {};
\coordinate (bu0) at (-5,1.2);
		\coordinate (bv0) at (-5,-1.2);
		\coordinate (bu1) at (-3.75,1.2);
		\coordinate (bv1) at (-3.75,-1.2);
		\coordinate (bue) at (-2.5,1.2);
		\coordinate (bve) at (-2.5,-1.2);
		\draw (bue)--(bve);
		\draw (bu0)--(bv0) (bu0)--(bv1);
		\draw (bu1)--(bv1);
		\node [v,label={[w]above:$u_{0}^0$}] at (bu0) {};
		\node [v,label={[w]below:$v_{0}^0$}] at (bv0) {};
		\node [v,label={[w]above:$u_{0}^1$}] at (bu1) {};
		\node [v,label={[w]below:$v_{0}^1$}] at (bv1) {};
		\node [v,label={[w]above:$u_{1}^\varepsilon$}] at (bue) {};
		\node [v,label={[w]below:$v_{1}^\varepsilon$}] at (bve) {};
\coordinate (cu00) at (0,1.2);
		\coordinate (cv00) at (0,-1.2);
		\coordinate (cu01) at (1.25,1.2);
		\coordinate (cv01) at (1.25,-1.2);
		\coordinate (cu0) at (2.5,1.2);
		\coordinate (cv0) at (2.5,-1.2);
		\coordinate (cu10) at (3.75,1.2);
		\coordinate (cv10) at (3.75,-1.2);
		\coordinate (cu11) at (5,1.2);
		\coordinate (cv11) at (5,-1.2);
		\coordinate (cu1) at (6.25,1.2);
		\coordinate (cv1) at (6.25,-1.2);
		\coordinate (cue) at (7.5,1.2);
		\coordinate (cve) at (7.5,-1.2);
		\draw (cue)--(cve);
		\draw (cu0)--(cv0) (cu0)--(cv1) (cu0)--(cv10) (cu0)--(cv11);
		\draw (cu00)--(cv00) (cu00)--(cv01) (cu00)--(cv1) (cu00)--(cv10) (cu00)--(cv11);
		\draw (cu01)--(cv01) (cu01)--(cv1) (cu01)--(cv10) (cu01)--(cv11);
		\draw (cu1)--(cv1);
		\draw (cu10)--(cv10) (cu10)--(cv11);
		\draw (cu11)--(cv11);
		\node [v,label={[w]above:$u_{0}^{00}$}] at (cu00) {};
		\node [v,label={[w]below:$v_{0}^{00}$}] at (cv00) {};
		\node [v,label={[w]above:$u_{0}^{01}$}] at (cu01) {};
		\node [v,label={[w]below:$v_{0}^{01}$}] at (cv01) {};
		\node [v,label={[w]above:$u_{1}^0$}] at (cu0) {};
		\node [v,label={[w]below:$v_{1}^0$}] at (cv0) {};
		\node [v,label={[w]above:$u_{0}^{10}$}] at (cu10) {};
		\node [v,label={[w]below:$v_{0}^{10}$}] at (cv10) {};
		\node [v,label={[w]above:$u_{0}^{11}$}] at (cu11) {};
		\node [v,label={[w]below:$v_{0}^{11}$}] at (cv11) {};
		\node [v,label={[w]above:$u_{1}^1$}] at (cu1) {};
		\node [v,label={[w]below:$v_{1}^1$}] at (cv1) {};
		\node [v,label={[w]above:$u_{2}^\varepsilon$}] at (cue) {};
		\node [v,label={[w]below:$v_{2}^\varepsilon$}] at (cve) {};
	\end{tikzpicture}
\caption{$\obs(E,0)$ (left), $\obs(E,1)$ (center), and $\obs(E,2)$ (right).}
\label{fig:Example_E}
\end{figure}
\end{center}

\paragraph{Type $F$.}

For each integer $k\geq 0$, we recursively define a tripartite graph $\obs(F,k)$ with tripartition $V(\obs(F,k))=U_k\cup V_k\cup W_k$, where $U_k=\{u^r_{0}\colon r\in \{0,1\}^{k}\}$, $V_k=\{v^r_{k-|r|}\colon r\in \{0,1\}^{\leq k}\}$, and $W_k=\{w^r_{0}\colon r\in \{0,1\}^{k}\}$.

For the base case, let $\obs(F,0)$ consist of two edges $u_0^\varepsilon v_0^\varepsilon$ and $v_0^\varepsilon w_0^\varepsilon$.
Thus, $\obs(F,0)$ is isomorphic to $K_{1,2}$.

Now suppose that the graph $\obs(F,k-1)$ with tripartition $V(\obs(F,k-1))=U_{k-1}\cup V_{k-1}\cup W_{k-1}$ has been defined.
Let $\obs(F,k)$ be the graph on $U_k\cup V_k\cup W_k$ such that two vertices $a$ and~$b$ are adjacent in $\obs(F,k)$ if and only if one of the following holds.

\begin{enumerate}
    \item $a=u^{ir}_{0}\in U_k$, $b=v^{is}_{k-1-|s|}\in V_k$, and $u^{r}_{0}$ is adjacent to $v^{s}_{k-1-|s|}$ in $\obs(F,k-1)$ for some $i\in \{0,1\}$, $r\in \{0,1\}^{k-1}$, and $s\in \{0,1\}^{\leq k-1}$.
    \item $a=u^{0r}_{0}\in U_k$ and $b=v^{1s}_{k-1-|s|}\in V_k$ for some $r\in \{0,1\}^{k-1}$ and $s\in \{0,1\}^{\leq k-1}$.
    \item $a=v^{ir}_{k-1-|r|}\in V_k$, $b=w^{is}_{0}\in W_k$, and $v^{r}_{k-1-|r|}$ is adjacent to $w^{s}_{0}$ in $\obs(F,k-1)$ for some $i\in \{0,1\}$, $r\in \{0,1\}^{\leq k-1}$, and $s\in \{0,1\}^{k-1}$.
    \item $a=v^{0r}_{k-1-|r|}\in V_k$ and $b=w^{1s}_{0}\in W_k$ for some $r\in \{0,1\}^{\leq k-1}$ and $s\in \{0,1\}^{k-1}$.
\end{enumerate}
Let $\sub(F,k)=\emptyset$.

In other words, $\obs(F,k)$ is obtained from the disjoint union of two copies of $\obs(F,k-1)$ by joining every vertex of $U_{k-1}$ of the first copy to every vertex of $V_{k-1}$ of the second copy, every vertex of $V_{k-1}$ of the first copy to every vertex of $W_{k-1}$ of the second copy, and adding an isolated vertex $v_{k}^\varepsilon$.
See \zcref{fig:Example_F} for illustrations.
Note that the vertex set $\{u_0^s\colon s\in \{0,1 \}^k\}\cup \{v_0^s\colon s\in \{0,1\}^k\}$ induces a half graph $\overline{K_{2^{k}}}\boxbslash \overline{K_{2^k}}$.

\begin{center}
\begin{figure}[t]
	\centering
	\begin{tikzpicture}
		\tikzstyle{v}=[circle, draw, solid, fill=black, inner sep=0pt, minimum width=3pt]
		\tikzstyle{w}=[solid, fill=white, inner sep=1pt]
\coordinate (aue) at (-7.5,2.4);
		\coordinate (ave) at (-7.5,0);
		\coordinate (awe) at (-7.5,-2.4);
		\draw (aue)--(ave);
		\draw (ave)--(awe);
		\node [v,label={[w]above:$u_{0}^\varepsilon$}] at (aue) {};
		\node [v,label={[w]above right:$v_{0}^\varepsilon$}] at (ave) {};
		\node [v,label={[w]below:$w_{0}^\varepsilon$}] at (awe) {};
\coordinate (bve) at (-5,0);
		\coordinate (bu0) at (-3.75,2.4);
		\coordinate (bv0) at (-3.75,0);
		\coordinate (bw0) at (-3.75,-2.4);
		\coordinate (bu1) at (-2.5,2.4);
		\coordinate (bv1) at (-2.5,0);
		\coordinate (bw1) at (-2.5,-2.4);
		\draw (bu0)--(bv0) (bu0)--(bv1);
		\draw (bu1)--(bv1);
		\draw (bv0)--(bw0) (bv0)--(bw1);
		\draw (bv1)--(bw1);
		\node [v,label={[w]above right:$v_{1}^\varepsilon$}] at (bve) {};
		\node [v,label={[w]above:$u_{0}^0$}] at (bu0) {};
		\node [v,label={[w]above right:$v_{0}^0$}] at (bv0) {};
		\node [v,label={[w]below:$w_{0}^0$}] at (bw0) {};
		\node [v,label={[w]above:$u_{0}^1$}] at (bu1) {};
		\node [v,label={[w]above right:$v_{0}^1$}] at (bv1) {};
		\node [v,label={[w]below:$w_{0}^1$}] at (bw1) {};
\coordinate (cve) at (0,0);
		\coordinate (cv0) at (1.25,0);
		\coordinate (cu00) at (2.5,2.4);
		\coordinate (cv00) at (2.5,0);
		\coordinate (cw00) at (2.5,-2.4);
		\coordinate (cu01) at (3.75,2.4);
		\coordinate (cv01) at (3.75,0);
		\coordinate (cw01) at (3.75,-2.4);
		\coordinate (cv1) at (5,0);
		\coordinate (cu10) at (6.25,2.4);
		\coordinate (cv10) at (6.25,0);
		\coordinate (cw10) at (6.25,-2.4);
		\coordinate (cu11) at (7.5,2.4);
		\coordinate (cv11) at (7.5,0);
		\coordinate (cw11) at (7.5,-2.4);
		\draw (cu00)--(cv00) (cu00)--(cv01) (cu00)--(cv1) (cu00)--(cv10) (cu00)--(cv11);
		\draw (cu01)--(cv01) (cu01)--(cv1) (cu01)--(cv10) (cu01)--(cv11);
		\draw (cu10)--(cv10) (cu10)--(cv11);
		\draw (cu11)--(cv11);
		\draw (cv0)--(cw10) (cv0)--(cw11);
		\draw (cv00)--(cw00) (cv00)--(cw01) (cv00)--(cw10) (cv00)--(cw11);
		\draw (cv01)--(cw01) (cv01)--(cw10) (cv01)--(cw11);
		\draw (cv10)--(cw10) (cv10)--(cw11);
		\draw (cv11)--(cw11);
		\node [v,label={[w]above right:$v_{2}^\varepsilon$}] at (cve) {};
		\node [v,label={[w]above right:$v_{1}^0$}] at (cv0) {};
		\node [v,label={[w]above:$u_{0}^{00}$}] at (cu00) {};
		\node [v,label={[w]above right:$v_{0}^{00}$}] at (cv00) {};
		\node [v,label={[w]below:$w_{0}^{00}$}] at (cw00) {};
		\node [v,label={[w]above:$u_{0}^{01}$}] at (cu01) {};
		\node [v,label={[w]above right:$v_{0}^{01}$}] at (cv01) {};
		\node [v,label={[w]below:$w_{0}^{01}$}] at (cw01) {};
		\node [v,label={[w]above right:$v_{1}^1$}] at (cv1) {};
		\node [v,label={[w]above:$u_{0}^{10}$}] at (cu10) {};
		\node [v,label={[w]above right:$v_{0}^{10}$}] at (cv10) {};
		\node [v,label={[w]below:$w_{0}^{10}$}] at (cw10) {};
		\node [v,label={[w]above:$u_{0}^{11}$}] at (cu11) {};
		\node [v,label={[w]above right:$v_{0}^{11}$}] at (cv11) {};
		\node [v,label={[w]below:$w_{0}^{11}$}] at (cw11) {};
	\end{tikzpicture}
\caption{$\obs(F,0)$ (left), $\obs(F,1)$ (center), and $\obs(F,2)$ (right).}
\label{fig:Example_F}
\end{figure}
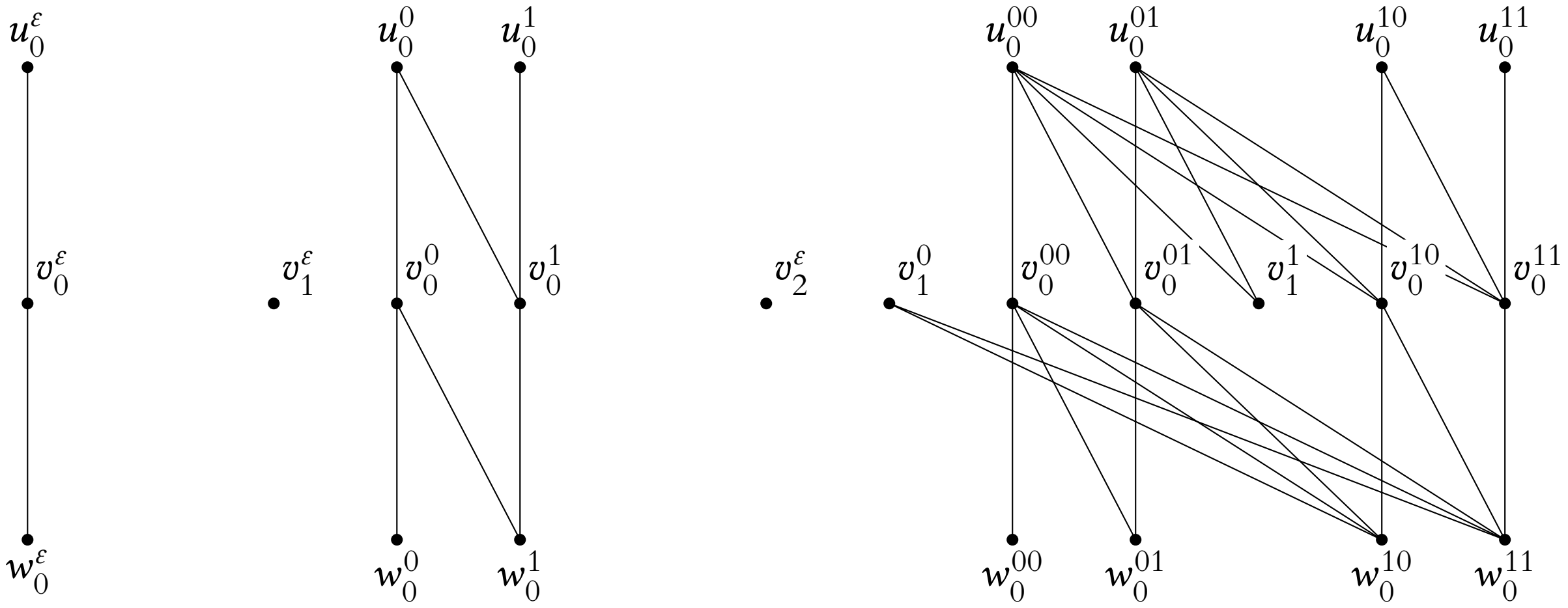
\end{center}

\paragraph{Type $\overline{F}$.}

For each integer $k\geq 0$, we recursively define a tripartite graph $\obs(\overline{F},k)$ with tripartition $V(\obs(\overline{F},k))=U_k\cup V_k\cup W_k$, where $U_k=\{u^r_{0}\colon r\in \{0,1\}^{k}\}$, $V_k=\{v^r_{k-|r|}\colon r\in \{0,1\}^{\leq k}\}$, and $W_k=\{w^r_{0}\colon r\in \{0,1\}^{k}\}$.

For the base case, let $\obs(\overline{F},0)$ be the complete graph of three vertices $u_0^\varepsilon$, $v_0^\varepsilon$, and $w_0^\varepsilon$.

Now suppose that the graph $\obs(\overline{F},k-1)$ with tripartition $V(\obs(\overline{F},k-1))=U_{k-1}\cup V_{k-1}\cup W_{k-1}$ has been defined.
Let $\obs(\overline{F},k)$ be the graph on $U_k\cup V_k\cup W_k$ such that two vertices $a$ and~$b$ are adjacent in $\obs(\overline{F},k)$ if and only if one of the following holds.

\begin{enumerate}
    \item $a=u^{ir}_{0}\in U_k$, $b=v^{is}_{k-1-|s|}\in V_k$, and $u^{r}_{0}$ is adjacent to $v^{s}_{k-1-|s|}$ in $\obs(\overline{F},k-1)$ for some $i\in \{0,1\}$, $r\in \{0,1\}^{k-1}$, and $s\in \{0,1\}^{\leq k-1}$.
    \item $a=u^{0r}_{0}\in U_k$ and $b=v^{1s}_{k-1-|s|}\in V_k$ for some $r\in \{0,1\}^{k-1}$ and $s\in \{0,1\}^{\leq k-1}$.
    \item $a=u^{ir}_{0}\in U_k$, $b=w^{is}_{0}\in W_k$, and $u^{r}_{0}$ is adjacent to $w^{s}_{0}$ in $\obs(\overline{F},k-1)$ for some $i\in \{0,1\}$ and $r,s\in \{0,1\}^{k-1}$.
    \item $a=u^{0r}_{0}\in U_k$ and $b=w^{1s}_{0}\in W_k$ for some $r,s\in \{0,1\}^{k-1}$.
    \item $a=v^{ir}_{k-1-|r|}\in V_k$, $b=w^{is}_{0}\in W_k$, and $v^{r}_{k-1-|r|}$ is adjacent to $w^{s}_{0}$ in $\obs(\overline{F},k-1)$ for some $i\in \{0,1\}$, $r\in \{0,1\}^{\leq k-1}$, and $s\in \{0,1\}^{k-1}$.
    \item $a=v^{0r}_{k-1-|r|}\in V_k$ and $b=w^{1s}_{0}\in W_k$ for some $r\in \{0,1\}^{\leq k-1}$ and $s\in \{0,1\}^{k-1}$.
\end{enumerate}
Let $\sub(\overline{F},k)=\emptyset$.

Note that conditions 3 and 4 are new conditions added to the recursive definition of $\obs(F,k)$.

We could state that $\obs(\overline{F},k)$ is obtained from the disjoint union of two copies of $\obs(\overline{F},k-1)$ by joining every vertex of $U_{k-1}$ of the first copy to all vertices of $V_{k-1}\cup W_{k-1}$ of the second copy, every vertex of $V_{k-1}$ of the first copy to all vertices of $W_{k-1}$ of the second copy, and adding an isolated vertex $v_{k}^\varepsilon$.
See \zcref{fig:Example_FF} for illustrations.
Note that the vertex set $\{u_0^s\colon s\in \{0,1 \}^k\}\cup \{v_0^s\colon s\in \{0,1\}^k\}$ induces a half graph $\overline{K_{2^{k}}}\boxbslash \overline{K_{2^k}}$.

\begin{center}
\begin{figure}[t]
	\centering
	\begin{tikzpicture}
		\tikzstyle{v}=[circle, draw, solid, fill=black, inner sep=0pt, minimum width=3pt]
		\tikzstyle{w}=[solid, fill=white, inner sep=1pt]
\coordinate (ave) at (-7.5,0);
		\coordinate (aue) at (-7.2,2.4);
		\coordinate (awe) at (-7.2,-2.4);
		\draw (aue)--(ave) (aue)--(awe);
		\draw (ave)--(awe);
		\node [v,label={[w]below left:$v_{0}^\varepsilon$}] at (ave) {};
		\node [v,label={[w]above:$u_{0}^\varepsilon$}] at (aue) {};
		\node [v,label={[w]below:$w_{0}^\varepsilon$}] at (awe) {};
\coordinate (bve) at (-5,0);
		\coordinate (bv0) at (-3.75,0);
		\coordinate (bu0) at (-3.45,2.4);
		\coordinate (bw0) at (-3.45,-2.4);
		\coordinate (bv1) at (-2.5,0);
		\coordinate (bu1) at (-2.2,2.4);
		\coordinate (bw1) at (-2.2,-2.4);
		\draw (bu0)--(bv0) (bu0)--(bv1) (bu0)--(bw0) (bu0)--(bw1);
		\draw (bu1)--(bv1) (bu1)--(bw1);
		\draw (bv0)--(bw0) (bv0)--(bw1);
		\draw (bv1)--(bw1);
		\node [v,label={[w]below left:$v_{1}^\varepsilon$}] at (bve) {};
		\node [v,label={[w]below left:$v_{0}^0$}] at (bv0) {};
		\node [v,label={[w]above:$u_{0}^0$}] at (bu0) {};
		\node [v,label={[w]below:$w_{0}^0$}] at (bw0) {};
		\node [v,label={[w]below left:$v_{0}^1$}] at (bv1) {};
		\node [v,label={[w]above:$u_{0}^1$}] at (bu1) {};
		\node [v,label={[w]below:$w_{0}^1$}] at (bw1) {};
\coordinate (cve) at (0,0);
		\coordinate (cv0) at (1.25,0);
		\coordinate (cv00) at (2.5,0);
		\coordinate (cu00) at (2.8,2.4);
		\coordinate (cw00) at (2.8,-2.4);
		\coordinate (cv01) at (3.75,0);
		\coordinate (cu01) at (4.05,2.4);
		\coordinate (cw01) at (4.05,-2.4);
		\coordinate (cv1) at (5,0);
		\coordinate (cv10) at (6.25,0);
		\coordinate (cu10) at (6.55,2.4);
		\coordinate (cw10) at (6.55,-2.4);
		\coordinate (cv11) at (7.5,0);
		\coordinate (cu11) at (7.8,2.4);
		\coordinate (cw11) at (7.8,-2.4);
		\draw (cu00)--(cv00) (cu00)--(cv01) (cu00)--(cv1) (cu00)--(cv10) (cu00)--(cv11) (cu00)--(cw00) (cu00)--(cw01) (cu00)--(cw10) (cu00)--(cw11);
		\draw (cu01)--(cv01) (cu01)--(cv1) (cu01)--(cv10) (cu01)--(cv11) (cu01)--(cw01) (cu01)--(cw10) (cu01)--(cw11);
		\draw (cu10)--(cv10) (cu10)--(cv11) (cu10)--(cw10) (cu10)--(cw11);
		\draw (cu11)--(cv11) (cu11)--(cw11);
		\draw (cv0)--(cw10) (cv0)--(cw11);
		\draw (cv00)--(cw00) (cv00)--(cw01) (cv00)--(cw10) (cv00)--(cw11);
		\draw (cv01)--(cw01) (cv01)--(cw10) (cv01)--(cw11);
		\draw (cv10)--(cw10) (cv10)--(cw11);
		\draw (cv11)--(cw11);
		\node [v,label={[w]below left:$v_{2}^\varepsilon$}] at (cve) {};
		\node [v,label={[w]below left:$v_{1}^0$}] at (cv0) {};
		\node [v,label={[w]below left:$v_{0}^{00}$}] at (cv00) {};
		\node [v,label={[w]above:$u_{0}^{00}$}] at (cu00) {};
		\node [v,label={[w]below:$w_{0}^{00}$}] at (cw00) {};
		\node [v,label={[w]below left:$v_{0}^{01}$}] at (cv01) {};
		\node [v,label={[w]above:$u_{0}^{01}$}] at (cu01) {};
		\node [v,label={[w]below:$w_{0}^{01}$}] at (cw01) {};
		\node [v,label={[w]below left:$v_{1}^1$}] at (cv1) {};
		\node [v,label={[w]below left:$v_{0}^{10}$}] at (cv10) {};
		\node [v,label={[w]above:$u_{0}^{10}$}] at (cu10) {};
		\node [v,label={[w]below:$w_{0}^{10}$}] at (cw10) {};
		\node [v,label={[w]below left:$v_{0}^{11}$}] at (cv11) {};
		\node [v,label={[w]above:$u_{0}^{11}$}] at (cu11) {};
		\node [v,label={[w]below:$w_{0}^{11}$}] at (cw11) {};
	\end{tikzpicture}
\caption{$\obs(\overline{F},0)$ (left), $\obs(\overline{F},1)$ (center), and $\obs(\overline{F},2)$ (right).}
\label{fig:Example_FF}
\end{figure}
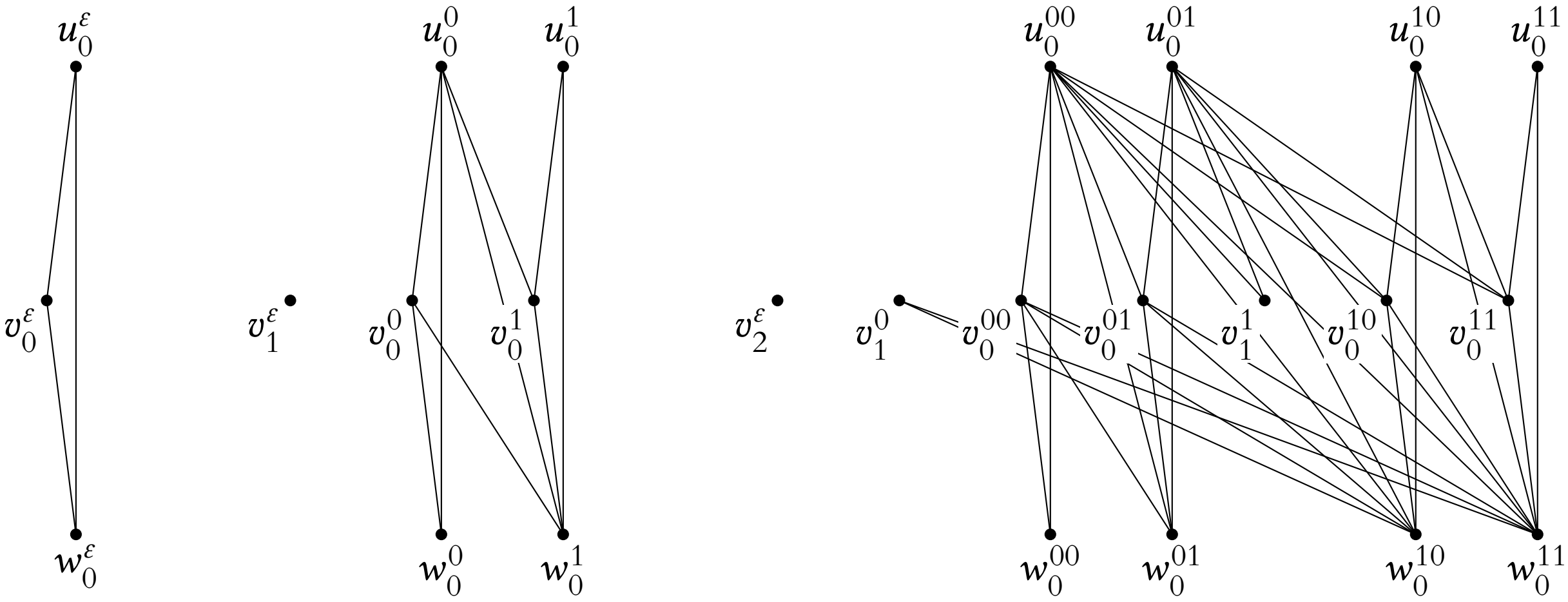
\end{center}

\paragraph{Type $G$.}

For each integer $k\geq 0$, we recursively define a $4$-partite graph $\obs(G,k)$ with $V(\obs(G,k))=U_k\cup V_k\cup W_k\cup X_k$, where $U_k=\{u^r_{k-|r|}\colon r\in \{0,1\}^{\leq k}\}$, $V_k=\{v^r_{0}\colon r\in \{0,1\}^{k}\}$, $W_k=\{w^r_{0}\colon r\in \{0,1\}^{k}\}$, and $X_k=\{x^r_{k-|r|}\colon r\in \{0,1\}^{\leq k}\}$.

For the base case, let $\obs(G,0)$ be the graph with two edges $u_0^\varepsilon v_0^\varepsilon$ and $w_0^\varepsilon x_0^\varepsilon$.
Thus, $\obs(G,0)$ is isomorphic to $2K_2$.

Now suppose that the graph $\obs(G,k-1)$ with $V(\obs(G,k-1))=U_{k-1}\cup V_{k-1}\cup W_{k-1}\cup X_{k-1}$ has been defined.
Let $\obs(G,k)$ be the graph on $U_{k}\cup V_k\cup W_k\cup X_k$ such that two vertices $a$ and~$b$ are adjacent in $\obs(G,k)$ if and only if one of the following holds.

\begin{enumerate}
    \item $a=u^{ir}_{k-1-|r|}\in U_k$, $b=v^{is}_{0}\in V_k$, and $u^{r}_{k-1-|r|}$ is adjacent to $v^{s}_{0}$ in $\obs(G,k-1)$ for some $i\in \{0,1\}$, $r\in \{0,1\}^{\leq k-1}$, and $s\in \{0,1\}^{k-1}$.
    \item $a=u^{0r}_{k-1-|r|}\in U_k$ and $b=v^{1s}_{0}\in V_k$ for some $r\in \{0,1\}^{\leq k-1}$ and $s\in \{0,1\}^{k-1}$.
    \item $a=w^{ir}_{0}\in W_k$, $b=x^{is}_{k-1-|s|}\in X_k$, and $w^{r}_{0}$ is adjacent to $x^{s}_{k-1-|s|}$ in $\obs(G,k-1)$ for some $i\in \{0,1\}$, $r\in \{0,1\}^{k-1}$, and $s\in \{0,1\}^{\leq k-1}$.
    \item $a=w^{0r}_{0}\in W_k$ and $b=x^{1s}_{k-1-|s|}\in X_k$ for some $r\in \{0,1\}^{k-1}$ and $s\in \{0,1\}^{\leq k-1}$.
    \item $a=u^{ir}_{k-1-|r|}\in U_k$, $b=x^{is}_{k-1-|s|}\in X_k$, and $u^{r}_{k-1-|r|}$ is adjacent to $x^{s}_{k-1-|s|}$ in $\obs(G,k-1)$ for some $i\in \{0,1\}$ and $r,s\in \{0,1\}^{\leq k-1}$.
    \item $a=u^\varepsilon_k$ and $b=x^\varepsilon_k$.
\end{enumerate}
Let 
\[\sub(G,k)=\{ u^r_{k-|r|}x^r_{k-|r|}\colon r\in \{0,1\}^{\leq k-1} \}.\]

In other words, $\obs(G,k)$ is obtained from the disjoint union of two copies of $\obs(G,k-1)$ by joining every vertex of $U_{k-1}$ of the first copy to every vertex of $V_{k-1}$ of the second copy, joining every vertex of $W_{k-1}$ of the first copy to every vertex of $X_{k-1}$ of the second copy, and adding an isolated edge $u_{k}^\varepsilon x_{k}^\varepsilon$.
See \zcref{fig:Example_G} for illustrations.
Note that each of the vertex sets $\{u_0^s\colon s\in \{0,1 \}^k\}\cup \{v_0^s\colon s\in \{0,1\}^k\}$ and $\{w_0^s\colon s\in \{0,1 \}^k\}\cup \{x_0^s\colon s\in \{0,1\}^k\}$ induces a half graph $\overline{K_{2^{k}}}\boxbslash \overline{K_{2^k}}$.

\begin{center}
\begin{figure}[t]
	\centering
	\begin{tikzpicture}
		\tikzstyle{v}=[circle, draw, solid, fill=black, inner sep=0pt, minimum width=3pt]
		\tikzstyle{w}=[solid, fill=white, inner sep=1pt]
\coordinate (aue) at (-7.5,2.7);
		\coordinate (ave) at (-7.5,0.9);
		\coordinate (awe) at (-7.5,-0.9);
		\coordinate (axe) at (-7.5,-2.7);
		\draw (aue)--(ave);
		\draw (awe)--(axe);
		\node [v,label={[w]above:$u_{0}^\varepsilon$}] at (aue) {};
		\node [v,label={[w]below:$v_{0}^\varepsilon$}] at (ave) {};
		\node [v,label={[w]above:$w_{0}^\varepsilon$}] at (awe) {};
		\node [v,label={[w]below:$x_{0}^\varepsilon$}] at (axe) {};
\coordinate (bu0) at (-5,2.7);
		\coordinate (bv0) at (-5,0.9);
		\coordinate (bw0) at (-5,-0.9);
		\coordinate (bx0) at (-5,-2.7);
		\coordinate (bu1) at (-3.75,2.7);
		\coordinate (bv1) at (-3.75,0.9);
		\coordinate (bw1) at (-3.75,-0.9);
		\coordinate (bx1) at (-3.75,-2.7);
		\coordinate (bue) at (-2.5,2.7);
		\coordinate (bxe) at (-2.5,-2.7);
		\draw (bue)--(bxe);
		\draw (bu0)--(bv0) (bu0)--(bv1);
		\draw (bu1)--(bv1);
		\draw (bw0)--(bx0) (bw0)--(bx1);
		\draw (bw1)--(bx1);
		\node [v,label={[w]above:$u_{0}^0$}] at (bu0) {};
		\node [v,label={[w]below:$v_{0}^0$}] at (bv0) {};
		\node [v,label={[w]above:$w_{0}^0$}] at (bw0) {};
		\node [v,label={[w]below:$x_{0}^0$}] at (bx0) {};
		\node [v,label={[w]above:$u_{0}^1$}] at (bu1) {};
		\node [v,label={[w]below:$v_{0}^1$}] at (bv1) {};
		\node [v,label={[w]above:$w_{0}^1$}] at (bw1) {};
		\node [v,label={[w]below:$x_{0}^1$}] at (bx1) {};
		\node [v,label={[w]above:$u_{1}^\varepsilon$}] at (bue) {};
		\node [v,label={[w]below:$x_{1}^\varepsilon$}] at (bxe) {};
\coordinate (cu00) at (0,2.7);
		\coordinate (cv00) at (0,0.9);
		\coordinate (cw00) at (0,-0.9);
		\coordinate (cx00) at (0,-2.7);
		\coordinate (cu01) at (1.25,2.7);
		\coordinate (cv01) at (1.25,0.9);
		\coordinate (cw01) at (1.25,-0.9);
		\coordinate (cx01) at (1.25,-2.7);
		\coordinate (cu0) at (2.5,2.7);
		\coordinate (cx0) at (2.5,-2.7);
		\coordinate (cu10) at (3.75,2.7);
		\coordinate (cv10) at (3.75,0.9);
		\coordinate (cw10) at (3.75,-0.9);
		\coordinate (cx10) at (3.75,-2.7);
		\coordinate (cu11) at (5,2.7);
		\coordinate (cv11) at (5,0.9);
		\coordinate (cw11) at (5,-0.9);
		\coordinate (cx11) at (5,-2.7);
		\coordinate (cu1) at (6.25,2.7);
		\coordinate (cx1) at (6.25,-2.7);
		\coordinate (cue) at (7.5,2.7);
		\coordinate (cxe) at (7.5,-2.7);
		\draw (cue)--(cxe);
		\draw (cu0)--(cv10) (cu0)--(cv11) (cu0)--(cx0);
		\draw (cu00)--(cv00) (cu00)--(cv01) (cu00)--(cv10) (cu00)--(cv11);
		\draw (cu01)--(cv01) (cu01)--(cv10) (cu01)--(cv11);
		\draw (cu1)--(cx1);
		\draw (cu10)--(cv10) (cu10)--(cv11);
		\draw (cu11)--(cv11);
		\draw (cw00)--(cx00) (cw00)--(cx01) (cw00)--(cx1) (cw00)--(cx10) (cw00)--(cx11);
		\draw (cw01)--(cx01) (cw01)--(cx1) (cw01)--(cx10) (cw01)--(cx11);
		\draw (cw10)--(cx10) (cw10)--(cx11);
		\draw (cw11)--(cx11);
		\node [v,label={[w]above:$u_{0}^{00}$}] at (cu00) {};
		\node [v,label={[w]below:$v_{0}^{00}$}] at (cv00) {};
		\node [v,label={[w]above:$w_{0}^{00}$}] at (cw00) {};
		\node [v,label={[w]below:$x_{0}^{00}$}] at (cx00) {};
		\node [v,label={[w]above:$u_{0}^{01}$}] at (cu01) {};
		\node [v,label={[w]below:$v_{0}^{01}$}] at (cv01) {};
		\node [v,label={[w]above:$w_{0}^{01}$}] at (cw01) {};
		\node [v,label={[w]below:$x_{0}^{01}$}] at (cx01) {};
		\node [v,label={[w]above:$u_{1}^0$}] at (cu0) {};
		\node [v,label={[w]below:$x_{1}^0$}] at (cx0) {};
		\node [v,label={[w]above:$u_{0}^{10}$}] at (cu10) {};
		\node [v,label={[w]below:$v_{0}^{10}$}] at (cv10) {};
		\node [v,label={[w]above:$w_{0}^{10}$}] at (cw10) {};
		\node [v,label={[w]below:$x_{0}^{10}$}] at (cx10) {};
		\node [v,label={[w]above:$u_{0}^{11}$}] at (cu11) {};
		\node [v,label={[w]below:$v_{0}^{11}$}] at (cv11) {};
		\node [v,label={[w]above:$w_{0}^{11}$}] at (cw11) {};
		\node [v,label={[w]below:$x_{0}^{11}$}] at (cx11) {};
		\node [v,label={[w]above:$u_{1}^1$}] at (cu1) {};
		\node [v,label={[w]below:$x_{1}^1$}] at (cx1) {};
		\node [v,label={[w]above:$u_{2}^\varepsilon$}] at (cue) {};
		\node [v,label={[w]below:$x_{2}^\varepsilon$}] at (cxe) {};
	\end{tikzpicture}
\caption{$\obs(G,0)$ (left), $\obs(G,1)$ (center), and $\obs(G,2)$ (right).}
\label{fig:Example_G}
\end{figure}
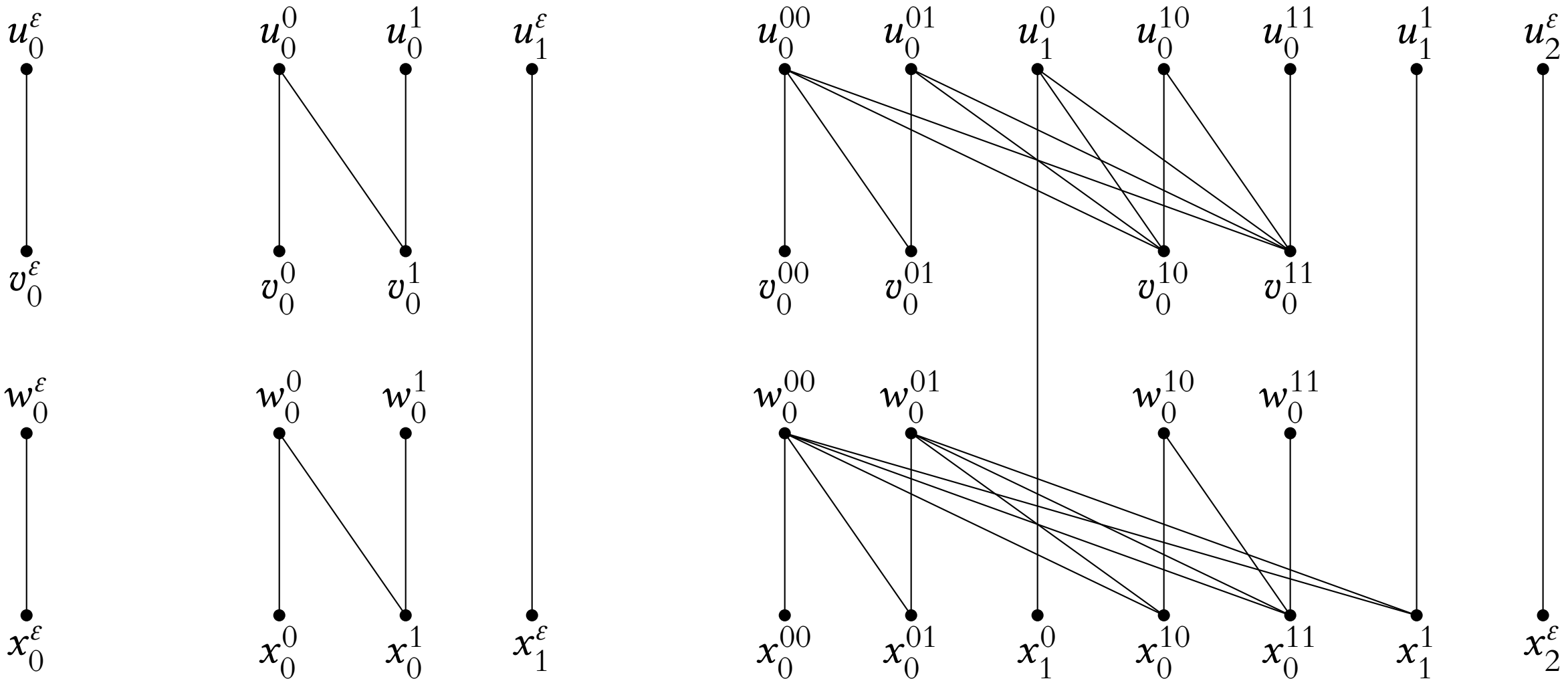
\end{center}

\paragraph{Type $\overline{G}$.}

For each integer $k\geq 0$, we recursively define a $4$-partite graph $\obs(\overline{G},k)$ with $V(\obs(\overline{G},k))=U_k\cup V_k\cup W_k\cup X_k$, where $U_k=\{u^r_{k-|r|}\colon r\in \{0,1\}^{\leq k}\}$, $V_k=\{v^r_{0}\colon r\in \{0,1\}^{k}\}$, $W_k=\{w^r_{0}\colon r\in \{0,1\}^{k}\}$, and $X_k=\{x^r_{k-|r|}\colon r\in \{0,1\}^{\leq k}\}$.

For the base case, let $\obs(\overline{G},0)$ be the graph with three edges $u^\varepsilon_0v^\varepsilon_0$, $v^\varepsilon_0w^\varepsilon_0$, and $w^\varepsilon_0x^\varepsilon_0$.
Thus, $\obs(\overline{G},0)$ is isomorphic to a path on four vertices.

Now suppose that the graph $\obs(\overline{G},k-1)$ with $V(\obs(\overline{G},k-1))=U_{k-1}\cup V_{k-1}\cup W_{k-1}\cup X_{k-1}$ has been defined.
Let $\obs(\overline{G},k)$ be the graph on $U_k\cup V_k\cup W_k\cup X_k$ such that two vertices $a$ and~$b$ are adjacent in $\obs(\overline{G},k)$ if and only if one of the following holds.

\begin{enumerate}
    \item $a=u^{ir}_{k-1-|r|}\in U_k$, $b=v^{is}_{0}\in V_k$, and $u^{r}_{k-1-|r|}$ is adjacent to $v^{s}_{0}$ in $\obs(\overline{G},k-1)$ for some $i\in \{0,1\}$, $r\in \{0,1\}^{\leq k-1}$, and $s\in \{0,1\}^{k-1}$.
    \item $a=u^{0r}_{k-1-|r|}\in U_k$ and $b=v^{1s}_{0}\in V_k$ for some $r\in \{0,1\}^{\leq k-1}$ and $s\in \{0,1\}^{k-1}$.
    \item $a=v^{ir}_{0}\in V_k$, $b=w^{is}_{0}\in W_k$, and $v^{r}_{0}$ is adjacent to $w^{s}_{0}$ in $\obs(\overline G,k-1)$ for some $i\in \{0,1\}$ and $r,s\in \{0,1\}^{k-1}$.
    \item $a=v^{0r}_{0}\in V_k$ and $b=w^{1s}_{0}\in W_k$ for some $r,s\in \{0,1\}^{k-1}$.
    \item $a=w^{ir}_{0}\in W_k$, $b=x^{is}_{k-1-|s|}\in X_k$, and $w^{r}_{0}$ is adjacent to $x^{s}_{k-1-|s|}$ in $\obs(\overline G,k-1)$ for some $i\in \{0,1\}$, $r\in \{0,1\}^{k-1}$, and $s\in \{0,1\}^{\leq k-1}$.
    \item $a=w^{0r}_{0}\in W_k$ and $b=x^{1s}_{k-1-|s|}\in X_k$ for some $r\in \{0,1\}^{k-1}$ and $s\in \{0,1\}^{\leq k-1}$.
    \item $a=u^{ir}_{k-1-|r|}\in U_k$, $b=x^{is}_{k-1-|s|}\in X_k$, and $u^{r}_{k-1-|r|}$ is adjacent to $x^{s}_{k-1-|s|}$ in $\obs(\overline G,k-1)$ for some $i\in \{0,1\}$ and $r,s\in \{0,1\}^{\leq k-1}$.
    \item $a=u^\varepsilon_k$ and $b=x^\varepsilon_k$.
\end{enumerate}
Let 
\[\sub(\overline{G},k)=\{ u^r_{k-|r|}x^r_{k-|r|}\colon r\in \{0,1\}^{\leq k-1} \}.\]

Note that conditions 3 and 4 are new conditions added to the recursive definition of $\obs(G,k)$.

One can see that $\obs(\overline{G},k)$ is obtained from the disjoint union of two copies of $\obs(\overline{G},k-1)$ by joining every vertex of $U_{k-1}$, $V_{k-1}$, $W_{k-1}$ of the first copy to every vertex of $V_{k-1}$, $W_{k-1}$, $X_{k-1}$ of the second copy, respectively, and adding an isolated edge $u_{k}^\varepsilon x_{k}^\varepsilon$.
See \zcref{fig:Example_GG} for illustrations.
Note that each of the vertex sets $\{u_0^s\colon s\in \{0,1 \}^k\}\cup \{v_0^s\colon s\in \{0,1\}^k\}$ and $\{w_0^s\colon s\in \{0,1 \}^k\}\cup \{x_0^s\colon s\in \{0,1\}^k\}$ induces a half graph $\overline{K_{2^{k}}}\boxbslash \overline{K_{2^k}}$.

\begin{center}
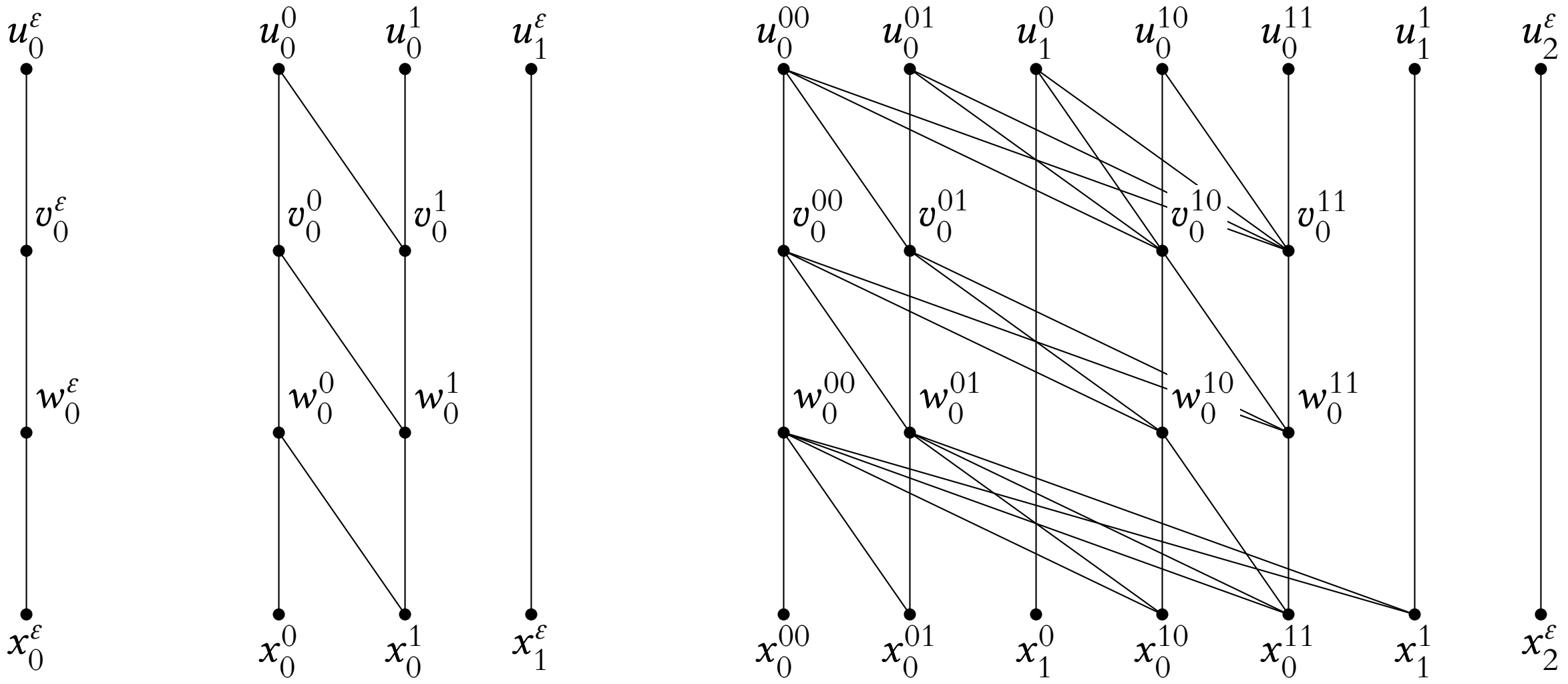
\begin{figure}[t]
	\centering
	\begin{tikzpicture}
		\tikzstyle{v}=[circle, draw, solid, fill=black, inner sep=0pt, minimum width=3pt]
		\tikzstyle{w}=[solid, fill=white, inner sep=1pt]
\coordinate (aue) at (-7.5,2.7);
		\coordinate (ave) at (-7.5,0.9);
		\coordinate (awe) at (-7.5,-0.9);
		\coordinate (axe) at (-7.5,-2.7);
		\draw (aue)--(ave);
		\draw (ave)--(awe);
		\draw (awe)--(axe);
		\node [v,label={[w]above:$u_{0}^\varepsilon$}] at (aue) {};
		\node [v,label={[w]above right:$v_{0}^\varepsilon$}] at (ave) {};
		\node [v,label={[w]above right:$w_{0}^\varepsilon$}] at (awe) {};
		\node [v,label={[w]below:$x_{0}^\varepsilon$}] at (axe) {};
\coordinate (bu0) at (-5,2.7);
		\coordinate (bv0) at (-5,0.9);
		\coordinate (bw0) at (-5,-0.9);
		\coordinate (bx0) at (-5,-2.7);
		\coordinate (bu1) at (-3.75,2.7);
		\coordinate (bv1) at (-3.75,0.9);
		\coordinate (bw1) at (-3.75,-0.9);
		\coordinate (bx1) at (-3.75,-2.7);
		\coordinate (bue) at (-2.5,2.7);
		\coordinate (bxe) at (-2.5,-2.7);
		\draw (bue)--(bxe);
		\draw (bu0)--(bv0) (bu0)--(bv1);
		\draw (bu1)--(bv1);
		\draw (bv0)--(bw0) (bv0)--(bw1);
		\draw (bv1)--(bw1);
		\draw (bw0)--(bx0) (bw0)--(bx1);
		\draw (bw1)--(bx1);
		\node [v,label={[w]above:$u_{0}^0$}] at (bu0) {};
		\node [v,label={[w]above right:$v_{0}^0$}] at (bv0) {};
		\node [v,label={[w]above right:$w_{0}^0$}] at (bw0) {};
		\node [v,label={[w]below:$x_{0}^0$}] at (bx0) {};
		\node [v,label={[w]above:$u_{0}^1$}] at (bu1) {};
		\node [v,label={[w]above right:$v_{0}^1$}] at (bv1) {};
		\node [v,label={[w]above right:$w_{0}^1$}] at (bw1) {};
		\node [v,label={[w]below:$x_{0}^1$}] at (bx1) {};
		\node [v,label={[w]above:$u_{1}^\varepsilon$}] at (bue) {};
		\node [v,label={[w]below:$x_{1}^\varepsilon$}] at (bxe) {};
\coordinate (cu00) at (0,2.7);
		\coordinate (cv00) at (0,0.9);
		\coordinate (cw00) at (0,-0.9);
		\coordinate (cx00) at (0,-2.7);
		\coordinate (cu01) at (1.25,2.7);
		\coordinate (cv01) at (1.25,0.9);
		\coordinate (cw01) at (1.25,-0.9);
		\coordinate (cx01) at (1.25,-2.7);
		\coordinate (cu0) at (2.5,2.7);
		\coordinate (cx0) at (2.5,-2.7);
		\coordinate (cu10) at (3.75,2.7);
		\coordinate (cv10) at (3.75,0.9);
		\coordinate (cw10) at (3.75,-0.9);
		\coordinate (cx10) at (3.75,-2.7);
		\coordinate (cu11) at (5,2.7);
		\coordinate (cv11) at (5,0.9);
		\coordinate (cw11) at (5,-0.9);
		\coordinate (cx11) at (5,-2.7);
		\coordinate (cu1) at (6.25,2.7);
		\coordinate (cx1) at (6.25,-2.7);
		\coordinate (cue) at (7.5,2.7);
		\coordinate (cxe) at (7.5,-2.7);
		\draw (cue)--(cxe);
		\draw (cu0)--(cv10) (cu0)--(cv11) (cu0)--(cx0);
		\draw (cu00)--(cv00) (cu00)--(cv01) (cu00)--(cv10) (cu00)--(cv11);
		\draw (cu01)--(cv01) (cu01)--(cv10) (cu01)--(cv11);
		\draw (cu1)--(cx1);
		\draw (cu10)--(cv10) (cu10)--(cv11);
		\draw (cu11)--(cv11);
		\draw (cv00)--(cw00) (cv00)--(cw01) (cv00)--(cw10) (cv00)--(cw11);
		\draw (cv01)--(cw01) (cv01)--(cw10) (cv01)--(cw11);
		\draw (cv10)--(cw10) (cv10)--(cw11);
		\draw (cv11)--(cw11);
		\draw (cw00)--(cx00) (cw00)--(cx01) (cw00)--(cx1) (cw00)--(cx10) (cw00)--(cx11);
		\draw (cw01)--(cx01) (cw01)--(cx1) (cw01)--(cx10) (cw01)--(cx11);
		\draw (cw10)--(cx10) (cw10)--(cx11);
		\draw (cw11)--(cx11);
		\node [v,label={[w]above:$u_{0}^{00}$}] at (cu00) {};
		\node [v,label={[w]above right:$v_{0}^{00}$}] at (cv00) {};
		\node [v,label={[w]above right:$w_{0}^{00}$}] at (cw00) {};
		\node [v,label={[w]below:$x_{0}^{00}$}] at (cx00) {};
		\node [v,label={[w]above:$u_{0}^{01}$}] at (cu01) {};
		\node [v,label={[w]above right:$v_{0}^{01}$}] at (cv01) {};
		\node [v,label={[w]above right:$w_{0}^{01}$}] at (cw01) {};
		\node [v,label={[w]below:$x_{0}^{01}$}] at (cx01) {};
		\node [v,label={[w]above:$u_{1}^0$}] at (cu0) {};
		\node [v,label={[w]below:$x_{1}^0$}] at (cx0) {};
		\node [v,label={[w]above:$u_{0}^{10}$}] at (cu10) {};
		\node [v,label={[w]above right:$v_{0}^{10}$}] at (cv10) {};
		\node [v,label={[w]above right:$w_{0}^{10}$}] at (cw10) {};
		\node [v,label={[w]below:$x_{0}^{10}$}] at (cx10) {};
		\node [v,label={[w]above:$u_{0}^{11}$}] at (cu11) {};
		\node [v,label={[w]above right:$v_{0}^{11}$}] at (cv11) {};
		\node [v,label={[w]above right:$w_{0}^{11}$}] at (cw11) {};
		\node [v,label={[w]below:$x_{0}^{11}$}] at (cx11) {};
		\node [v,label={[w]above:$u_{1}^1$}] at (cu1) {};
		\node [v,label={[w]below:$x_{1}^1$}] at (cx1) {};
		\node [v,label={[w]above:$u_{2}^\varepsilon$}] at (cue) {};
		\node [v,label={[w]below:$x_{2}^\varepsilon$}] at (cxe) {};
	\end{tikzpicture}
\caption{$\obs(\overline{G},0)$ (left), $\obs(\overline{G},1)$ (center), and $\obs(\overline{G},2)$ (right).}
\label{fig:Example_GG}
\end{figure}
\end{center}

\paragraph{Type $H$.}
For each integer $k\geq 0$, we recursively define a tripartite graph $\obs(H,k)$ with tripartition $V(\obs(H,k))=U_k\cup V_k\cup W_k$, where $U_k=\{u^r_{k-|r|}\colon r\in \{0,1\}^{\leq k}\}$, $V_k=\{v^r_{0}\colon r\in \{0,1\}^{k}\}$, and $W_k=\{w^r_{k-|r|}\colon r\in \{0,1\}^{\leq k}\}$.

For the base case, let $\obs(H,0)$ consist of two edges $u_0^\varepsilon v_0^\varepsilon$ and $v_0^\varepsilon w_0^\varepsilon$.
Thus, $\obs(H,0)$ is isomorphic to $K_{1,2}$.

Now suppose that the graph $\obs(H,k-1)$ with tripartition $V(\obs(H,k-1))=U_{k-1}\cup V_{k-1}\cup W_{k-1}$ has been defined.
Let $\obs(H,k)$ be the graph on $U_k\cup V_k\cup W_k$ such that two vertices $a$ and $b$ are adjacent in $\obs(H,k)$ if and only if one of the following holds.

\begin{enumerate}
    \item $a=u^{ir}_{k-1-|r|}\in U_k$, $b=v^{is}_{0}\in V_k$, and $u^{r}_{k-1-|r|}$ is adjacent to $v^{s}_{0}$ in $\obs(H,k-1)$ for some $i\in \{0,1\}$, $r\in \{0,1\}^{\leq k-1}$, and $s\in \{0,1\}^{k-1}$.
    \item $a=u^{0r}_{k-1-|r|}\in U_k$ and $b=v^{1s}_{0}\in V_k$ for some $r\in \{0,1\}^{\leq k-1}$ and $s\in \{0,1\}^{k-1}$.
    \item $a=v^{ir}_{0}\in V_k$, $b=w^{is}_{k-1-|s|}\in W_k$, and $v^{r}_{0}$ is adjacent to $w^{s}_{k-1-|s|}$ in $\obs(H,k-1)$ for some $i\in \{0,1\}$, $r\in \{0,1\}^{k-1}$, and $s\in \{0,1\}^{\leq k-1}$.
    \item $a=v^{0r}_{0}\in V_k$ and $b=w^{1s}_{k-1-|s|}\in W_k$ for some $r\in \{0,1\}^{k-1}$ and $s\in \{0,1\}^{\leq k-1}$.
    \item $a=u^{ir}_{k-1-|r|}\in U_k$, $b=w^{is}_{k-1-|s|}\in W_k$, and $u^{r}_{k-1-|r|}$ is adjacent to $w^{s}_{k-1-|s|}$ in $\obs(H,k-1)$ for some $i\in \{0,1\}$ and $r,s\in \{0,1\}^{\leq k-1}$.
    \item $a=u^\varepsilon_k$ and $b=w^\varepsilon_k$.
\end{enumerate}
Let 
\[\sub(H,k)=\{ u^r_{k-|r|}w^r_{k-|r|}\colon r\in \{0,1\}^{\leq k-1} \}.\]

In other words, $\obs(H,k)$ is obtained from the disjoint union of two copies of $\obs(H,k-1)$ by making $U_{k-1}$ of the first copy complete to $V_{k-1}$ of the second copy, making $V_{k-1}$ of the first copy complete to $W_{k-1}$ of the second copy, and adding an isolated edge $u_{k}^\varepsilon w_{k}^\varepsilon$.
See \zcref{fig:Example_H} for illustrations.
Note that the vertex set $\{u_0^s\colon s\in \{0,1 \}^k\}\cup \{v_0^s\colon s\in \{0,1\}^k\}$ induces a half graph $\overline{K_{2^{k}}}\boxbslash \overline{K_{2^k}}$.

\begin{center}
\begin{figure}[t]
	\centering
	\begin{tikzpicture}
		\tikzstyle{v}=[circle, draw, solid, fill=black, inner sep=0pt, minimum width=3pt]
		\tikzstyle{w}=[solid, fill=white, inner sep=1pt]
\coordinate (aue) at (-7.5,2.4);
		\coordinate (ave) at (-7.5,0);
		\coordinate (awe) at (-7.5,-2.4);
		\draw (aue)--(ave);
		\draw (ave)--(awe);
		\node [v,label={[w]above:$u_{0}^\varepsilon$}] at (aue) {};
		\node [v,label={[w]above right:$v_{0}^\varepsilon$}] at (ave) {};
		\node [v,label={[w]below:$w_{0}^\varepsilon$}] at (awe) {};
\coordinate (bu0) at (-5,2.4);
		\coordinate (bv0) at (-5,0);
		\coordinate (bw0) at (-5,-2.4);
		\coordinate (bu1) at (-3.75,2.4);
		\coordinate (bv1) at (-3.75,0);
		\coordinate (bw1) at (-3.75,-2.4);
		\coordinate (bue) at (-2.5,2.4);
		\coordinate (bwe) at (-2.5,-2.4);
		\draw (bue)--(bwe);
		\draw (bu0)--(bv0) (bu0)--(bv1);
		\draw (bu1)--(bv1);
		\draw (bv0)--(bw0) (bv0)--(bw1);
		\draw (bv1)--(bw1);
		\node [v,label={[w]above:$u_{0}^0$}] at (bu0) {};
		\node [v,label={[w]above right:$v_{0}^0$}] at (bv0) {};
		\node [v,label={[w]below:$w_{0}^0$}] at (bw0) {};
		\node [v,label={[w]above:$u_{0}^1$}] at (bu1) {};
		\node [v,label={[w]above right:$v_{0}^1$}] at (bv1) {};
		\node [v,label={[w]below:$w_{0}^1$}] at (bw1) {};
		\node [v,label={[w]above:$u_{1}^\varepsilon$}] at (bue) {};
		\node [v,label={[w]below:$w_{1}^\varepsilon$}] at (bwe) {};
\coordinate (cu00) at (0,2.4);
		\coordinate (cv00) at (0,0);
		\coordinate (cw00) at (0,-2.4);
		\coordinate (cu01) at (1.25,2.4);
		\coordinate (cv01) at (1.25,0);
		\coordinate (cw01) at (1.25,-2.4);
		\coordinate (cu0) at (2.5,2.4);
		\coordinate (cw0) at (2.5,-2.4);
		\coordinate (cu10) at (3.75,2.4);
		\coordinate (cv10) at (3.75,0);
		\coordinate (cw10) at (3.75,-2.4);
		\coordinate (cu11) at (5,2.4);
		\coordinate (cv11) at (5,0);
		\coordinate (cw11) at (5,-2.4);
		\coordinate (cu1) at (6.25,2.4);
		\coordinate (cw1) at (6.25,-2.4);
		\coordinate (cue) at (7.5,2.4);
		\coordinate (cwe) at (7.5,-2.4);
		\draw (cue)--(cwe);
		\draw (cu0)--(cv10) (cu0)--(cv11) (cu0)--(cw0);
		\draw (cu00)--(cv00) (cu00)--(cv01) (cu00)--(cv10) (cu00)--(cv11);
		\draw (cu01)--(cv01) (cu01)--(cv10) (cu01)--(cv11);
		\draw (cu1)--(cw1);
		\draw (cu10)--(cv10) (cu10)--(cv11);
		\draw (cu11)--(cv11);
		\draw (cv00)--(cw00) (cv00)--(cw01) (cv00)--(cw1) (cv00)--(cw10) (cv00)--(cw11);
		\draw (cv01)--(cw01) (cv01)--(cw1) (cv01)--(cw10) (cv01)--(cw11);
		\draw (cv10)--(cw10) (cv10)--(cw11);
		\draw (cv11)--(cw11);
		\node [v,label={[w]above:$u_{0}^{00}$}] at (cu00) {};
		\node [v,label={[w]above right:$v_{0}^{00}$}] at (cv00) {};
		\node [v,label={[w]below:$w_{0}^{00}$}] at (cw00) {};
		\node [v,label={[w]above:$u_{0}^{01}$}] at (cu01) {};
		\node [v,label={[w]above right:$v_{0}^{01}$}] at (cv01) {};
		\node [v,label={[w]below:$w_{0}^{01}$}] at (cw01) {};
		\node [v,label={[w]above:$u_{1}^0$}] at (cu0) {};
		\node [v,label={[w]below:$w_{1}^0$}] at (cw0) {};
		\node [v,label={[w]above:$u_{0}^{10}$}] at (cu10) {};
		\node [v,label={[w]above right:$v_{0}^{10}$}] at (cv10) {};
		\node [v,label={[w]below:$w_{0}^{10}$}] at (cw10) {};
		\node [v,label={[w]above:$u_{0}^{11}$}] at (cu11) {};
		\node [v,label={[w]above right:$v_{0}^{11}$}] at (cv11) {};
		\node [v,label={[w]below:$w_{0}^{11}$}] at (cw11) {};
		\node [v,label={[w]above:$u_{1}^1$}] at (cu1) {};
		\node [v,label={[w]below:$w_{1}^1$}] at (cw1) {};
		\node [v,label={[w]above:$u_{2}^\varepsilon$}] at (cue) {};
		\node [v,label={[w]below:$w_{2}^\varepsilon$}] at (cwe) {};
	\end{tikzpicture}
\caption{$\obs(H,0)$ (left), $\obs(H,1)$ (center), and $\obs(H,2)$ (right).}
\label{fig:Example_H}
\end{figure}
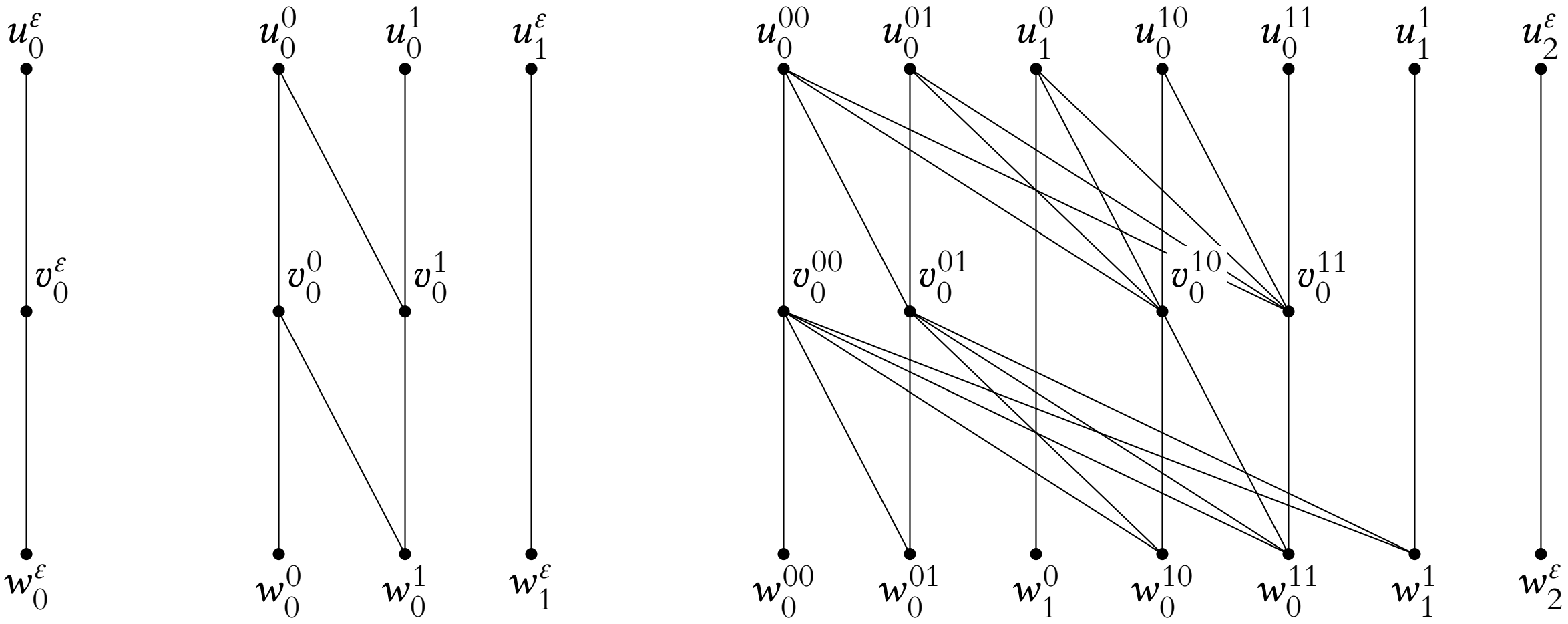
\end{center}

\paragraph{Type $I$.}

For each integer $k\geq 0$, we recursively define a graph $\obs(I,k)$ with $V(\obs(I,k))=U_k\cup V_k\cup W_k$, where $U_k=\{u^r_{k-|r|}\colon r\in \{0,1\}^{\leq k}\}$, $V_k=\{v^r_0\colon r\in \{0,1\}^k\}$, and $W_k=\{w^r_{k-|r|}\colon r\in \{0,1\}^{\leq k-1}\}$.
Note that $W_0=\emptyset$.

For the base case, let $\obs(I,0)$ consist of the single edge $u_0^\varepsilon v_0^\varepsilon$.
Thus, $\obs(I,0)$ is isomorphic to $K_2$.

Now suppose that the graph $\obs(I,k-1)$ with $V(\obs(I,k-1))=U_{k-1}\cup V_{k-1}\cup W_{k-1}$ has been defined.
Let $\obs(I,k)$ be the graph on $U_k\cup V_k\cup W_k$ such that two vertices $a$ and $b$ are adjacent in $\obs(I,k)$ if and only if one of the following holds.

\begin{enumerate}
    \item $a=u^{ir}_{k-1-|r|}\in U_k$, $b=v^{is}_{0}\in V_k$, and $u^{r}_{k-1-|r|}$ is adjacent to $v^{s}_{0}$ in $\obs(I,k-1)$ for some $i\in \{0,1\}$, $r\in \{0,1\}^{\leq k-1}$, and $s\in \{0,1\}^{k-1}$.
    \item $a=u^{0r}_{k-1-|r|}\in U_k$ and $b=v^{1s}_{0}\in V_k$ for some $r\in \{0,1\}^{\leq k-1}$ and $s\in \{0,1\}^{k-1}$.
    \item $a=v^{ir}_{0}\in V_k$, $b=w^{is}_{k-1-|s|}\in W_k$, and $v^{r}_{0}$ is adjacent to $w^{s}_{k-1-|s|}$ in $\obs(I,k-1)$ for some $i\in \{0,1\}$, $r\in \{0,1\}^{k-1}$, and $s\in \{0,1\}^{\leq k-2}$.
    \item $a=v^{1r}_{0}\in V_k$ and $b=w^{0s}_{k-1-|s|}\in W_k$ for some $r\in \{0,1\}^{k-1}$ and $s\in \{0,1\}^{\leq k-2}$.
    \item $a=u^{ir}_{k-1-|r|}\in U_k$, $b=w^{is}_{k-1-|s|}\in W_k$, and $u^r_{k-1-|r|}$ is adjacent to $w^s_{k-1-|s|}$ in $\obs(I,k-1)$ for some $i\in \{0,1\}$ and $r,s\in \{0,1\}^{\leq k-2}$.
    \item $a=u_k^\varepsilon$ and $b\in \{w_k^\varepsilon\}\cup V_k$.
\end{enumerate}
Let 
\[\sub(I,k)=\{ u^r_{k-|r|}w^r_{k-|r|}\colon r\in \{0,1\}^{\leq k-1} \}.\]

It is easy to see that $\obs(I,k)$ is obtained from the disjoint union of two copies of $\obs(I,k-1)$ by joining every vertex of $U_{k-1}\cup W_{k-1}$ in the first copy to every vertex of~$V_{k-1}$ in the second copy, adding a vertex $u_k^\varepsilon$ that is adjacent to all vertices of $V_{k-1}$ in both copies, and adding a vertex~$w_{k}^\varepsilon$ that is only adjacent to $u_k^\varepsilon$.
See \zcref{fig:Example_I} for illustrations.
Note that the vertex set $\{u_0^s\colon s\in \{0,1 \}^k\}\cup \{v_0^s\colon s\in \{0,1\}^k\}$ induces a half graph $\overline{K_{2^{k}}}\boxbslash \overline{K_{2^k}}$.

\begin{center}
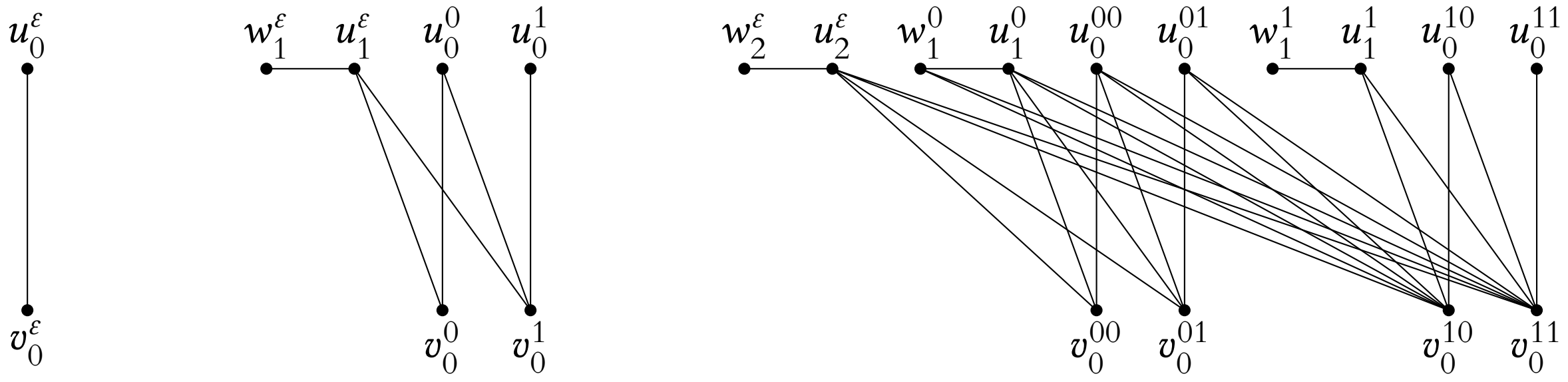
\begin{figure}[t]
	\centering
	\begin{tikzpicture}
		\tikzstyle{v}=[circle, draw, solid, fill=black, inner sep=0pt, minimum width=3pt]
		\tikzstyle{w}=[solid, fill=white, inner sep=1pt]
\coordinate (aue) at (-7.5,1.2);
		\coordinate (ave) at (-7.5,-1.2);
		\draw (aue)--(ave);
		\node [v,label={[w]above:$u_{0}^\varepsilon$}] at (aue) {};
		\node [v,label={[w]below:$v_{0}^\varepsilon$}] at (ave) {};
\coordinate (bwe) at (-5.125,1.2);
		\coordinate (bue) at (-4.25,1.2);
		\coordinate (bu0) at (-3.375,1.2);
		\coordinate (bv0) at (-3.375,-1.2);
		\coordinate (bu1) at (-2.5,1.2);
		\coordinate (bv1) at (-2.5,-1.2);
		\draw (bue)--(bv0) (bue)--(bv1) (bue)--(bwe);
		\draw (bu0)--(bv0) (bu0)--(bv1);
		\draw (bu1)--(bv1);
		\node [v,label={[w]above:$w_{1}^\varepsilon$}] at (bwe) {};
		\node [v,label={[w]above:$u_{1}^\varepsilon$}] at (bue) {};
		\node [v,label={[w]above:$u_{0}^0$}] at (bu0) {};
		\node [v,label={[w]below:$v_{0}^0$}] at (bv0) {};
		\node [v,label={[w]above:$u_{0}^1$}] at (bu1) {};
		\node [v,label={[w]below:$v_{0}^1$}] at (bv1) {};
\coordinate (cwe) at (-0.375,1.2);
		\coordinate (cue) at (0.5,1.2);
		\coordinate (cw0) at (1.375,1.2);
		\coordinate (cu0) at (2.25,1.2);
		\coordinate (cu00) at (3.125,1.2);
		\coordinate (cv00) at (3.125,-1.2);
		\coordinate (cu01) at (4,1.2);
		\coordinate (cv01) at (4,-1.2);
		\coordinate (cw1) at (4.875,1.2);
		\coordinate (cu1) at (5.75,1.2);
		\coordinate (cu10) at (6.625,1.2);
		\coordinate (cv10) at (6.625,-1.2);
		\coordinate (cu11) at (7.5,1.2);
		\coordinate (cv11) at (7.5,-1.2);
		\draw (cue)--(cv00) (cue)--(cv01) (cue)--(cv10) (cue)--(cv11) (cue)--(cwe);
		\draw (cu0)--(cv00) (cu0)--(cv01) (cu0)--(cv10) (cu0)--(cv11) (cu0)--(cw0);
		\draw (cu00)--(cv00) (cu00)--(cv01) (cu00)--(cv10) (cu00)--(cv11);
		\draw (cu01)--(cv01) (cu01)--(cv10) (cu01)--(cv11);
		\draw (cu1)--(cv10) (cu1)--(cv11) (cu1)--(cw1);
		\draw (cu10)--(cv10) (cu10)--(cv11);
		\draw (cu11)--(cv11);
		\draw (cv10)--(cw0);
		\draw (cv11)--(cw0);
		\node [v,label={[w]above:$w_{2}^\varepsilon$}] at (cwe) {};
		\node [v,label={[w]above:$u_{2}^\varepsilon$}] at (cue) {};
		\node [v,label={[w]above:$w_{1}^0$}] at (cw0) {};
		\node [v,label={[w]above:$u_{1}^0$}] at (cu0) {};
		\node [v,label={[w]above:$u_{0}^{00}$}] at (cu00) {};
		\node [v,label={[w]below:$v_{0}^{00}$}] at (cv00) {};
		\node [v,label={[w]above:$u_{0}^{01}$}] at (cu01) {};
		\node [v,label={[w]below:$v_{0}^{01}$}] at (cv01) {};
		\node [v,label={[w]above:$w_{1}^1$}] at (cw1) {};
		\node [v,label={[w]above:$u_{1}^1$}] at (cu1) {};
		\node [v,label={[w]above:$u_{0}^{10}$}] at (cu10) {};
		\node [v,label={[w]below:$v_{0}^{10}$}] at (cv10) {};
		\node [v,label={[w]above:$u_{0}^{11}$}] at (cu11) {};
		\node [v,label={[w]below:$v_{0}^{11}$}] at (cv11) {};
	\end{tikzpicture}
\caption{$\obs(I,0)$ (left), $\obs(I,1)$ (center), and $\obs(I,2)$ (right).}
\label{fig:Example_I}
\end{figure}
\end{center}

\section{Undoing $t$-flip}\label{sec:kflip}

\zcref{thm:The_blackbox} by Boja\'nczyk and Ohlmann guarantees that every graph of sufficiently large linear rank-width and small rank-width must contain a $t$-flipped graph of a subdivision of one of the obstructions as an induced subgraph.
Our goal is to find a fixed tree as a vertex-minor in each of these $t$-flipped graphs, but this could be difficult, because there are lots of $t$-flips to consider.
We present a method to avoid this technical difficulty by showing that it is enough to show that each of the obstructions contains the complete binary tree as a vertex-minor.

We say that a graph $G$ is a \emph{$t$-perturbation} of a graph $H$ if they have the same vertex set and there exists a graph with $|V(G)|+t$ vertices that contains both $G$ and $H$ as vertex-minors.
We can regard a $t$-flipped graph of $G$ as a perturbation of $G$ by the following lemma.

Campbell et al.~\cite{Campbell2025} proved that if a graph $G$ has a vertex-minor isomorphic to the disjoint union of many copies of a graph $H$, then its perturbation also has a vertex-minor isomorphic to $H$.

\begin{lemma}[label=lem:vmsequence,note={Campbell et al.~{\cite[Proposition 1.2]{Campbell2025}}}]
Let $H$ be a graph and $t$ be a non-negative integer.
If a graph $G$ has a $(t+1)H$ as a vertex-minor, then every $t$-perturbation of $G$ has a vertex-minor isomorphic to~$H$.
\end{lemma}

A graph $G$ is called a \emph{rank $t$-perturbation} of $H$ if $A_G$ can be obtained from $A_H$ by adding a matrix of rank at most $t$ and then changing all diagonal entries to $0$.

\begin{lemma}[label=lem:flip_perturbation, note={Campbell et al.~{\cite[Lemma 7.1]{Campbell2025}}}]
Every rank $t$-perturbation of a graph $G$ is a $t$-perturbation of $G$.
\end{lemma}

Clearly, every $t$-flipped graph of a graph $G$ is a rank $t$-perturbation of $G$, and therefore, by \zcref{lem:flip_perturbation}, it is a $t$-perturbation of $G$.
Since a large complete binary tree contains the disjoint union of many copies of a smaller complete binary tree, we obtain the following corollary.

\begin{corollary}\label{Cor:undoingkflip}
    Let $m$, $n$, and $t$ be non-negative integers where $n\geq m+\log_2(t+1)$.
    If a graph~$G$ has a vertex-minor isomorphic to $\mathsf{Bin}_n$, then every $t$-flipped graph of $G$ has a vertex-minor isomorphic to $\mathsf{Bin}_m$.
\end{corollary}
\begin{proof}
    Since $n\geq m+\log_2(t+1)$, there are at least $t+1$ vertices of distance exactly $\lceil \log_2(t+1) \rceil$ from the root in $\mathsf{Bin}_n$.
    By taking each of them as a root of a copy of $\mathsf{Bin}_m$, we deduce that $\mathsf{Bin}_n$ contains $(t+1)\mathsf{Bin}_m$ as an induced subgraph.
    Then the conclusion follows from \zcref{lem:flip_perturbation,lem:vmsequence}, because $G$ has a vertex-minor isomorphic to $(t+1)\mathsf{Bin}_m$.
\end{proof}

\section{Finding a complete binary tree -- Part 1}\label{sec:findingtree}
We show that the graphs $\obs(A,k)$, $\obs(C,k)$, and $\obs(D,k)$ have a pivot-minor isomorphic to a complete binary tree $\mathsf{Bin}_{k'}$ and $\obs(B,k)$ has a vertex-minor isomorphic to a complete binary tree $\bin_{k'}$ if $k$ is sufficiently larger than $k'$.

If $H$ is a pivot-minor of $G$, then $H=G\wedge Z-Y$ for some sets $Z,Y\subseteq V(G)$.
We say that an edge $e\in E(G)$ is \emph{protected} in $H$ if $Z$ has no ends of $e$ and either $e$ is incident with a vertex in $Y$ or $e\in E(H)$.
We say that a pivot-minor $H$ of $G$ \emph{protects} a set $F\subseteq E(G)$ if all edges in $F$ are protected in $H$.
It is easy to see that if $H$ is a pivot-minor of $G$ protecting $F$ and $H'$ is an induced subgraph of $H$, then $H'$ is a pivot-minor of $G$ protecting $F$.

In fact, for our theorem on vertex-minors, we do not need the concept of protection.
We introduce this because it will be useful for our upcoming paper on pivot-minors.

\medskip

First and foremost, $\obs(A,k)=\mathsf{Bin}_k$, so we trivially have the following proposition.

\begin{proposition}\label{prop:tree_in_A}
    $\obs(A,k)$ has a pivot-minor isomorphic to $\mathsf{Bin}_k$, protecting $\sub(A,k)$.
\end{proposition}

Next, it is easy to see that for each $k\geq 0$, $\obs(B,k)$ has a vertex-minor isomorphic to~$\mathsf{Bin}_k$.

\begin{proposition}\label{prop:tree_in_B}
    $\obs(B,k)$ has a vertex-minor isomorphic to $\mathsf{Bin}_k$.
\end{proposition}
\begin{proof}
    If $k=0$, there is nothing to prove, so we may assume that $k\geq 1$.
    Let $a$ be the unique vertex of $\obs(B,k)$ with degree $2$.
    For each triple of vertices $u,v,w$ in $\obs(B,k)$ that are adjacent to each other, choose a unique vertex nearest to $a$.
    Let $F$ be the set of all such vertices.
    Then $\obs(B,k)*F-(F\setminus \{a\})$ is a subdivision of $\mathsf{Bin}_k$.
    Therefore, $\obs(B,k)$ has a vertex-minor isomorphic to $\mathsf{Bin}_k$.
\end{proof}

Next, we define several graphs that will be used as intermediate steps from $\obs(C,k)$ toward the complete binary tree.
For non-negative integers $k$ and $i\leq k$, let $T_{k,i}$ be a rooted tree such that every leaf has distance exactly $k$ to the root, every node of distance less than~$i$ to the root has exactly three children, and every node of distance at least~$i$ and less than~$k$ to the root has exactly two children.
Let $T'_{k,i}$ be a `partial transitive closure', which is a graph obtained from~$T_{k,i}$ by adding an edge to any of its ancestors from every vertex that has distance at most $i$ from the root in $T_{k,i}$.

\begin{lemma}\label{lem:C1}
    Let $k$ and $i$ be positive integers.
    Then $T'_{k,i}$ contains a pivot-minor isomorphic to $T'_{k,i-1}$.
\end{lemma}
\begin{proof}
    Let $v_1,\ldots,v_{3^{i-1}}$ be the nodes of $T_{k,i}$ whose distance to the root is exactly $i-1$.
    For each $j\in [3^{i-1}]$, choose a child $w_j$ of $v_j$.
    Then $T'_{k,i}\wedge v_1w_1\wedge \cdots \wedge v_{3^{i-1}}w_{3^{i-1}}$ contains an induced subgraph isomorphic to $T'_{k,i-1}$.
\end{proof}

\begin{proposition}\label{prop:tree_in_C}
    For each $k\geq 1$, $\obs(C,k)$ has a pivot-minor isomorphic to $\bin_{\lfloor \frac{k}{2}\rfloor}$.
\end{proposition}
\begin{proof}
    Let $k'=\lfloor \frac{k}{2} \rfloor$.
    Observe that $\obs(C,2k')$ contains $T'_{k',k'}$ as an induced subgraph.
    By applying \zcref{lem:C1} repeatedly, we obtain that $T'_{k',k'}$ has a pivot-minor isomorphic to $T'_{k',0}=\bin_{k'}$.
    Therefore, $\obs(C,2k')$ contains a pivot-minor isomorphic to $\bin_{k'}$.
\end{proof}

Similarly, we define several graphs that will be used as intermediate steps from $\obs(D,k)$ toward the complete binary tree.
For non-negative integers $k$ and $i$, let $S_{k,i}$ be a rooted tree such that
\begin{itemize}
    \item every leaf has distance exactly $k+2i+1$ to the root,
    \item every node of distance less than $k$ to the root has exactly three children,
    \item every node of distance $k+2j$ for some $j\in [i]\cup \{0\}$ to the root has exactly one child, and
    \item every node of distance $k+2j-1$ for some $j\in [i]$ to the root has exactly two children.
\end{itemize}
Let $S'_{k,i}$ be a graph on $V(S_{k,i})$ such that two vertices $u$ and $v$ are adjacent if and only if
\begin{itemize}
    \item $v$ is an ancestor of $u$ in $S_{k,i}$ and the distance from $u$ to the root in $S_{k,i}$ is exactly $k$, or
    \item $v$ is a parent of $u$ in $S_{k,i}$ and the distance from $v$ to the root in $S_{k,i}$ is at least $k$.
\end{itemize}

\begin{lemma}\label{lem:D1}
    Let $k\geq 1$ and $i\geq 0$ be integers.
    Then $S'_{k,i}$ contains a pivot-minor isomorphic to~$S'_{k-1,i+1}$.
\end{lemma}
\begin{proof}
    Let $v_1,\ldots,v_{3^{k-1}}$ be the nodes of $S_{k,i}$ whose distance to the root is exactly $k-1$.
    For each $j\in [3^{k-1}]$, choose a child $w_j$ of $v_j$ in $S_{k,i}$.
    Note that $v_jw_j$ is an edge of $S'_{k,i}$.
    Then $S'_{k,i}\wedge v_1w_1\wedge \cdots \wedge v_{3^{k-1}}w_{3^{k-1}}$ contains an induced subgraph isomorphic to $S'_{k-1,i+1}$.
\end{proof}

\begin{proposition}\label{prop:tree_in_D}
    For each $k\geq 1$, $\obs(D,k)$ has a pivot-minor isomorphic to $I(\bin_{\lfloor \frac{k-1}{2}\rfloor})$.
\end{proposition}
\begin{proof}
    Let $k'=\lfloor \frac{k-1}{2}\rfloor$.
    Observe that $\obs(D,2k'+1)$ contains $S'_{k',0}$ as an induced subgraph.
    By applying \zcref{lem:D1} repeatedly, we obtain that $S_{k',0}'$ contains a pivot-minor isomorphic to~$S'_{0,k'}$.
    Then $I(\bin_{k'})$ is obtained from $S'_{0,k'}$ by removing the root.
    Therefore, $\obs(D,2k'+1)$ contains a pivot-minor isomorphic to $I(\bin_{k'})$.
\end{proof}

\section{Finding a complete binary tree -- Part 2}\label{sec:halfgraph}
We show that $\obs(E,k)$, $\obs(F,k)$, $\obs(G,k)$, $\obs(\overline{G},k)$, $\obs(H,k)$, and $\obs(I,k)$ have a pivot-minor isomorphic to a subdivision of $\bin_{k'}$ and $\obs(\overline{F},k)$ has a pivot-minor isomorphic to $\obs(B,k')$ when $k$ is sufficiently larger than $k'$.
For each obstruction, we will choose some induced half graph and look at the graph obtained by pivoting edges so that the chosen half graph becomes a path.
We start by proving a lemma describing a graph obtained by applying the sequence of pivots along the edges in an induced half graph.

\begin{lemma}\label{lem:twohalfpivot}
    Let $k$ be a positive integer and let $\lambda,\mu\in\{0,1\}$ such that $\lambda\geq\mu$.
    Let $G$ be a graph and let $U=\{u_1,\ldots,u_k\}$, $V=\{v_1,\ldots,v_k\}$, $W=\{w_1,\ldots,w_k\}$, and $X=\{x_1,\ldots,x_k\}$ be pairwise disjoint subsets of $V(G)$, and let $Z=U\cup V\cup W\cup X$.
    Suppose that
    \begin{itemize}
        \item $G[Z]$ is a bipartite graph with a bipartition $(U\cup W,V\cup X)$,
        \item for all $i,j\in[k]$, $u_iv_j\in E(G)$ if and only if $i\leq j$,
        \item for all $i,j\in[k]$, $w_ix_j\in E(G)$ if and only if $i\leq j$,
        \item $U$ is anticomplete to $X$, and
        \item for all $i,j\in[k]$, $v_iw_j\in E(G)$ if and only if $(\lambda-\mu)(j-i)+\lambda> 0$.
    \end{itemize}
    For each $i\in[k]$, let
    \[
    A_i=N_G(u_i)\setminus Z,\quad B_i=N_G(v_i)\setminus Z,\quad C_i=N_G(w_i)\setminus Z,\quad\text{and}\quad D_i=N_G(x_i)\setminus Z,
    \]
    and let $A_{k+1}=C_{k+1}=B_0=D_0=\emptyset$.
    For each $i\in[k]$, let
    \[
    \widetilde{A}_i= \begin{cases}
    A_{i+1}\triangle A_{i+2} & \text{if }(\lambda,\mu)=(1,0)\text{ and }i<k,\\
    A_1 & \text{if }\lambda=1\text{ and }i=k,\\
    \emptyset & \text{otherwise,}
    \end{cases} \qquad
    \widetilde{D}_i= \begin{cases}
    D_{i-2}\triangle D_{i-1} & \text{if }(\lambda,\mu)=(1,0)\text{ and }i>1,\\
    D_k & \text{if }\lambda=1\text{ and }i=1,\\
    \emptyset & \text{otherwise.}
    \end{cases}
    \]
    For each $y\in V(G)\setminus Z$, let
    \begin{align*}
    \alpha(y)&=\{v_i: i\in[k],\ y\in A_i\triangle A_{i+1}\}\cup\{x_i: i\in[k],\ y\in C_i\triangle C_{i+1}\triangle\widetilde{A}_i\}\quad\text{and}\\
    \beta(y)&=N_G(y)\cap(V\cup X).
    \end{align*}
    Then $G'=G\wedge Z$ satisfies the following.
    \begin{enumerate}[label=(\roman*)]
        \item $G'[Z]$ is a bipartite graph with a bipartition $(U\cup W,V\cup X)$ consisting of two induced paths $u_1v_1u_2v_2\cdots u_kv_k$ and $w_1x_1w_2x_2\cdots w_kx_k$ together with
        \begin{itemize}
            \item no other edges if $(\lambda,\mu)=(0,0)$,
            \item the edge $x_ku_1$ and an induced path $u_2x_1u_3x_2\cdots u_kx_{k-1} $ if $(\lambda,\mu)=(1,0)$, and
            \item the edge $x_ku_1$ if $(\lambda,\mu)=(1,1)$; in this case, $G'[Z]$ is an induced path $w_1x_1\cdots w_kx_ku_1v_1\cdots u_kv_k$.
        \end{itemize}
        In particular, $V$ is anticomplete to $W$ in $G'$.
        \item For each $i\in[k]$,
        $N_{G'}(v_i)\setminus Z=A_i\triangle A_{i+1}$ and
        $N_{G'}(w_i)\setminus Z=D_{i-1}\triangle D_i$.
        \item For each $i\in[k]$,
        $N_{G'}(u_i)\setminus Z=B_{i-1}\triangle B_i\triangle\widetilde{D}_i$.
        \item For each $i\in[k]$, $N_{G'}(x_i)\setminus Z=C_i\triangle C_{i+1}\triangle\widetilde{A}_i$.
        \item For distinct vertices $y,y'\in V(G)\setminus Z$, the adjacency between $y$ and $y'$ in $G'$ is different from that in $G$ if and only if
        \[
        |\alpha(y)\cap\beta(y')|+|\alpha(y')\cap\beta(y)|
        \]
      is odd.
    \end{enumerate}
\end{lemma}
\begin{proof}
    Throughout the proof, all matrices are over the binary field.
    For a finite set $I$ and $S\subseteq I$, let $\mathbf{1}_S\in\{0,1\}^I$ be the characteristic vector of $S$, and for $a,b\in\{0,1\}^I$, let $\langle a,b\rangle=\sum_{i\in I}a_ib_i$, so that $\langle\mathbf{1}_S,\mathbf{1}_T\rangle\equiv|S\cap T|\pmod 2$.
    Let $N$ be the $k\times k$ matrix with $N(i,j)=1$ if $i\le j$ and $N(i,j)=0$ otherwise, and let $J$ be the $k\times k$ all-$1$ matrix.
    Then $N^{-1}(i,j)=1$ if and only if $j\in\{i,i+1\}$.
    Hence for every $a\in\{0,1\}^k$ and $i\in[k]$,
    \[
        (N^{-1}a)_i=\sum_{j\in[k]\cap\{i,i+1\}}a_j
        \quad\text{and}\quad
        ((N^{-1})^{\top}a)_i=\sum_{j\in[k]\cap\{i-1,i\}}a_j.
    \]

    Let $M$ be the adjacency matrix of $G$, where the vertices of $V(G)$ are ordered by an ordering $u_1,\ldots, u_k,w_1,\ldots,w_k,v_1,\ldots,v_k,x_1,\ldots,x_k$, followed by all vertices in $V(G)\setminus Z$.
Let $R=M[U\cup W,V\cup X]$.
    By the assumptions,
    \[
        R=\bordermatrix{& V & X\cr 
        U & N & 0 \cr
        W & K & N },
    \]
    where $K=M[W,V]$ satisfies $K(i,j)=1$ if and only if $(\lambda-\mu)(i-j)+\lambda>0$.
    Let $J$ be all-$1$ matrix and let $L$ be the upper subdiagonal matrix, whose $(i,j)$-entry is $1$ if and only if $j=i+1$.
    Then $K=\lambda J+(\lambda-\mu)(L+L^2+\cdots +L^{k-1})$.
    In other words, $K=0$ if $(\lambda,\mu)=(0,0)$, $K=N^{\top}$ if $(\lambda,\mu)=(1,0)$, and $K=J$ if $(\lambda,\mu)=(1,1)$.
    Then the matrix $R$ is non-singular and
    \[
        R^{-1}=\bordermatrix{& U & W\cr 
        V & N^{-1} & 0 \cr
        X & N^{-1}KN^{-1} & N^{-1} }.
    \]
    Let $F=N^{-1}KN^{-1}$.
    Then $F=(I+L)(\lambda J+(\lambda-\mu)(L+L^2+\cdots +L^{k-1}))(I+L)=\lambda(I+L)J(I+L)+(\lambda-\mu)L(I+L)=\lambda(I+L)J(I+L)+(\lambda-\mu)(L+L^2)$.
    Observe that $(I+L)J(I+L)$ is a matrix such that the $(k,1)$-entry is the unique non-zero entry.

    Observe that
    \[
        M[Z]=\bordermatrix{ & U\cup W & V\cup X \cr U\cup W & 0 & R \cr V\cup X & R^\top & 0}\quad \text{and}\quad
        M[Z]^{-1}=\bordermatrix{ & U\cup W & V\cup X \cr U\cup W & 0 & (R^{-1})^\top \cr V\cup X & R^{-1} & 0}.
    \]
    By \zcref{cor:Matrixpivot}, $A_{G'}=M*Z$.
    Let $P=M[U\cup W,V(G)\setminus Z]$ and $Q=M[V\cup X,V(G)\setminus Z]$.
    Then we obtain
    \[
        M*Z=\bordermatrix{ & U\cup W & V\cup X & V(G)\setminus Z \cr U\cup W & 0 & (R^{-1})^\top & (R^{-1})^\top Q \cr V\cup X & R^{-1} & 0 & R^{-1}P \cr V(G)\setminus Z & Q^\top R^{-1} & P^\top (R^{-1})^\top & M[V(G)\setminus Z]+P^{\top}(R^{-1})^{\top}Q+Q^{\top}R^{-1}P }.
    \]

    The two zero blocks show that $U\cup W$ and $V\cup X$ are independent in $G'$.
    By considering $M*Z[V\cup X,U\cup W]=R^{-1}$, we deduce (i).

    Let $A=M[U,V(G)\setminus Z]$, $B=M[V,V(G)\setminus Z]$, $C=M[W,V(G)\setminus Z]$, and $D=M[X,V(G)\setminus Z]$.    
    Then
    \begin{align*}
        R^{-1}P&=\begin{pmatrix}N^{-1} & 0 \\
        F & N^{-1} \end{pmatrix} \begin{pmatrix}A\\C\end{pmatrix}=
        \begin{pmatrix}N^{-1}A\\ FA+N^{-1}C\end{pmatrix},\\
        (R^{-1})^{\top}Q&= \begin{pmatrix}(N^{-1})^\top & F^\top \\
        0 & (N^{-1})^\top \end{pmatrix} \begin{pmatrix}B\\D\end{pmatrix} =\begin{pmatrix}(N^{-1})^{\top}B+F^{\top}D\\ (N^{-1})^{\top}D\end{pmatrix}.
    \end{align*}
     
Let $e_i$ be the vector of length $k$ where $i$-th entry is the unique non-zero entry.

    For (ii), we need to find $N_{G'}(v_i)\setminus Z$ and $N_{G'}(w_i)\setminus Z$.
    We can find $N_{G'}(v_i)\setminus Z$ from the $i$-th row of $N^{-1}A$.
    The $i$-th row of $N^{-1}$ is $e_i+e_{i+1}$ if $i\leq k-1$ and $e_k$ if $i=k$.
    Hence the $i$-th row of $N^{-1}A$ is the sum of the $i$-th row and $(i+1)$-th row of $A$ if $i\leq k-1$ and the $k$-th row of $A$ if $i=k$.
    Therefore, we deduce that $N_{G'}(v_i)\setminus Z= A_i\triangle A_{i+1}$.

    Similarly, we can find $N_{G'}(w_i)\setminus Z$ from the $i$-th row of $(N^{-1})^\top D$.
    The $i$-th row of $(N^{-1})^\top$ is $e_1$ if $i=1$ and $e_{i-1}+e_{i}$ if $i\geq 2$.
    Hence the $i$-th row of $(N^{-1})^{\top}D$ is the first row of~$D$ if $i=1$ and the sum of the $(i-1)$-th row and the $i$-th row of $D$ if $i\geq 2$.
    Therefore, we deduce that $N_{G'}(w_i)\setminus Z= D_{i-1}\triangle D_i$.

    For (iii), we need to find $N_{G'}(u_i)\setminus Z$, so we need to find the $i$-th row of $(N^{-1})^\top B+F^\top D$.
The $i$-th row of $(N^{-1})^\top B$ is the first row of $B$ if $i=1$ and the sum of the $(i-1)$-th row and the $i$-th row of $B$ if $i\geq 2$.
    Since $F^\top=\lambda(I+L^\top)J(I+L^\top)+(\lambda-\mu)(L^\top+(L^\top)^2)$, the $i$-th row of~$F^\top$ is $\lambda e_k$ if $i=1$, $(\lambda-\mu)e_{1}$ if $i=2$, and $(\lambda-\mu)(e_{i-2}+e_{i-1})$ if $i\geq 3$.
    Hence the $i$-th row of $F^\top D$ is the $k$-th row of $D$ if $\lambda=1$ and $i=1$, the first row of $D$ if $(\lambda,\mu)=(1,0)$ and $i=2$, the sum of the $(i-2)$-th row and the $(i-1)$-th row of $D$ if $(\lambda,\mu)=(1,0)$ and $i\geq 3$, and $0$ otherwise. 
    Therefore, we deduce that $N_{G'}(u_i)\setminus Z= B_{i-1}\triangle B_i\triangle \widetilde{D}_i$, which proves (iii).
    
    For (iv), we need to find $N_{G'}(x_i)\setminus Z$, so we need to see the $i$-th row of $FA+N^{-1}C$.
    The~$i$-th row of $N^{-1}C$ is the sum of the $i$-th row and the $(i+1)$-th row of $C$ if $i\leq k-1$ and the $k$-th row of $C$ if $i=k$.
    Since $F=\lambda(I+L)J(I+L)+(\lambda-\mu)(L+L^2)$, the $i$-th row of $F$ is $(\lambda-\mu)(e_{i+1}+e_{i+2})$ if $i\leq k-2$, $(\lambda-\mu)e_k$ if $i=k-1$, and $\lambda e_1$ if $i=k$.
    Hence the $i$-th row of~$FA$ is sum of the $(i+1)$-th row and the $(i+2)$-th row of $A$ if $(\lambda,\mu)=(1,0)$ and $i\leq k-2$, the $k$-th row of $A$ if $(\lambda,\mu)=(1,0)$ and $i=k-1$, the first row of $A$ if $\lambda=1$ and $i=k$, and $0$ otherwise.
    Therefore, we deduce that $N_{G'}(x_i)\setminus Z=C_i\triangle C_{i+1}\triangle \widetilde{A}_i$, which proves (iv).
    
    To prove (v), first observe that for each $y\in V(G)\setminus Z$, $\alpha(y)=N_{G'}(y)\cap (V\cup X)$ by (ii) and (iv).
    If $y$ is the $i$-th vertex of $V(G)\setminus Z$, then~$\mathbf{1}_{\alpha(y)}$ is the $i$-th column vector of $R^{-1}P$ and~$\mathbf{1}_{\beta(y)}$ is the $i$-th column vector of $Q$.
    Therefore, for distinct vertices $y$ and $y'$ in $V(G)\setminus Z$, the $(y,y')$-entry of $(R^{-1}P)^\top Q$ is equal to the inner product of $\mathbf{1}_{\alpha(y)}$ and $\mathbf{1}_{\beta(y')}$.
    Similarly, the $(y,y')$-entry of $Q^\top R^{-1} P$ is equal to the inner product of $\mathbf{1}_{\beta(y)}$ and $\mathbf{1}_{\alpha(y')}$.
    Therefore, we have
    \[
        (M*Z)(y,y')+M(y,y')\equiv|\alpha(y)\cap\beta(y')|+|\alpha(y')\cap\beta(y)|\pmod 2,
    \]
    which proves (v).
\end{proof}

Next, we adjust \zcref{lem:twohalfpivot} so that it is easier to use for our purpose.
In fact, the following lemma holds for $2k+1$ instead of $2k$, but since we already have \zcref{lem:twohalfpivot}, it is convenient for us to use $2k$.

\begin{lemma}\label{lem:newpivot}
    Let $G$ be a graph having an induced subgraph $G[Z]$ which is a half graph with a bipartition $\{u_1,\ldots,u_{2k}\}$, $\{v_1,\ldots,v_{2k}\}$, where $u_iv_j\in E(G)$ if and only if $i\le j$.
    Let $G'=G\wedge Z$.
    Then we have
    \[N_{G'}[u_i]=\begin{cases} N_{G}[v_1] & \text{ if } i=1 \\ N_G[v_{i-1}]\triangle N_G[v_i] & \text{ if }i\geq 2. \end{cases}\]

    Moreover, suppose that $N_G(u_j)\setminus Z\subseteq N_G(u_i)\setminus Z$ for each $i\leq j$.
    Then for distinct vertices $x,y\in V(G)\setminus Z$, the adjacency between $x$ and $y$ in $G'$ is different from that in $G$ if and only if exactly one of the following holds:
    \begin{itemize}
        \item There exists $i\in [2k]$ such that $v_i\in N_G(x)$, $u_i\in N_G(y)$, and $u_j\notin N_G(y)$ for each $j>i$.
        \item There exists $i\in [2k]$ such that $v_i\in N_G(y)$, $u_i\in N_G(x)$, and $u_j\notin N_G(x)$ for each $j>i$.
    \end{itemize}
\end{lemma}
\begin{proof}
    Consider the case where $\lambda=\mu=1$, $U=\{u_{k+1},\ldots,u_{2k}\}$, $V=\{v_{k+1},\ldots, v_{2k}\}$, $W=\{u_{1},\ldots,u_k\}$, and $X=\{v_1,\ldots,v_k\}$ in \zcref{lem:twohalfpivot}.
    Then 
    \[N_{G'}(u_i)\setminus Z=\begin{cases} N_{G}(v_1)\setminus Z &\text{if }i=1 \\ (N_G(v_{i-1})\setminus Z)\triangle (N_G(v_i)\setminus Z) &\text{if }i\geq 2  \end{cases}\]
    and $G'[Z]$ is an induced path $u_1v_1u_2v_2\cdots u_{2k}v_{2k}$.
    The conclusion on $N_{G'}[u_i]$ follows easily.

    Next, let $\alpha$ and $\beta$ be defined as in \zcref{lem:twohalfpivot}.
    We want to look at when is the parity of $|\alpha(x)\cap \beta(y)|+|\alpha(y)\cap \beta(x)|$ odd.

    First, observe that $\alpha(x)=\{v_i\}$ where $i$ is the maximum integer such that $u_i$ is adjacent to~$x$, and $\alpha(x)=\emptyset$ if $x$ is non-adjacent to each $u_i$, because for each $i\leq j$, $N_G(u_j)\setminus Z\subseteq N_G(u_i)\setminus Z$.
  
    Hence $|\alpha(x)\cap \beta(y)|=1$ if and only if $\alpha(x)$ is non-empty and contained in $\beta(y)$.
    In this case, there exists $i\in [2k]$ such that $y\in N_G(v_i)$, $x\in N_G(u_i)$, and $x\notin N_G(u_j)$ for each $j>i$.
    For the same reason, $|\alpha(y)\cap \beta(x)|=1$ if and only if there exists $i\in [2k]$ such that $x\in N_G(v_i)$, $y\in N_G(u_i)$, and $y\notin N_G(u_j)$ for each $j>i$.
    This completes the proof.
\end{proof}

\subsection{$\obs(E,k)$}

We use the same labeling of vertices of $\obs(E,k)$ given as in the definition of $\obs(E,k)$.
To use \zcref{lem:newpivot}, we list the neighborhood of each vertex of $\obs(E,k)$.

\begin{lemma}\label{lem:nbdE}
    Let $G=\obs(E,k)$.
    For each $s\in \{0,1\}^{\leq k}$, we have
    \begin{align*}
    N_{G}(u_{k-|s|}^s)=\{ v^s_{k-|s|} \}\cup \{v_{k-|r|}^{r}\colon &\text {there exists some } i\leq \min \{|s|,|r|\}\\
    &\text{ such that }s_i=0, r_i=1, \text{ and } s_j=r_j\text{ for all } j<i \},\text{ and}\\
    N_{G}(v_{k-|s|}^s)=\{ u^s_{k-|s|} \}\cup \{u_{k-|r|}^{r}\colon &\text {there exists some } i\leq \min \{|s|,|r|\}\\
    &\text{ such that }s_i=1, r_i=0, \text{ and } s_j=r_j\text{ for all } j<i \}.
    \end{align*}
    Thus for $s,s'\in \{0,1\}^k $ with $s\prec s'$, we have $N_G(u^s_0)\supseteq N_G(u^{s'}_0)$ and $N_G(v^s_0)\subseteq N_G(v^{s'}_0)$.
\end{lemma}
\begin{proof}
    We use an induction on $k$.
    If $k=0$, then the statement is trivial.
    Now suppose that $k\geq 1$ and let $G'=\obs(E,k-1)$.
    Let $s\in \{0,1\}^{\leq k}$.
    If $s=\varepsilon$, then it is easy to check the statement holds, so suppose that $|s|\geq 1$.    
    Let $s'=s_2\cdots s_{|s|}\in \{0,1\}^{\leq k-1}$.
    By the induction hypothesis, $N_{G'}(u^{s'}_{k-1-|s'|})=\{v^{s'}_{k-1-|s'|}\}\cup \{ v^{r'}_{k-1-|r'|}\colon \text {there is some } i\in [|r'|]\text{ such that }s'_i=0, r'_i=1, \text{ and } s'_j=r'_j\text{ for all } j<i \}$.
    By the definition of $\obs(E,k)$, if $s_1=0$,
    \[N_G(u^s_{k-|s|})=\{v^{s_1r'}_{k-1-|r'|}\colon v^{r'}_{k-1-|r'|}\in N_{G'}(u^{s'}_{k-1-|s'|})\} \cup \{v^{1r'}_{k-1-|r'|}\colon r'\in \{0,1\}^{\leq k-1}\},\]
    and if $s_1=1$, 
    \[N_G(u^s_{k-|s|})= \{v^{s_1r'}_{k-1-|r'|}\colon v^{r'}_{k-1-|r'|}\in N_{G'}(u^{s'}_{k-1-|s'|})\}.\]
    Now the conclusion for $N_G(u^s_{k-|s|})$ follows easily, and we can proceed similarly for $N_G(v^s_{k-|s|})$ to obtain the desired conclusion.
\end{proof}

\begin{proposition}\label{prop:Epivotgraph}
    For each non-negative integer $k$, let $Z_k=\bigcup_{s\in \{0,1\}^k}\{u_0^s,v_0^s\}$ and let $H_k=\obs(E,k)\wedge Z_k-Z_k$.
    For each $i\in \{0,1\}$, let $Y_i=\{u^{ir}_{k-1-|r|}\colon r\in \{0,1\}^{\leq k-1}\}\cup \{v^{ir}_{k-1-|r|}\colon r\in \{0,1\}^{\leq k-1}\}$.
    Then~$H_1$ is an edge $u^\varepsilon_1v^\varepsilon_1$. 
    If $k\geq 2$, let $\phi_i\colon V(\obs(E,k-1))\rightarrow V(\obs(E,k))$ be a function such that $\phi_i(u^s_{k-1-|s|})=u^{is}_{k-1-|s|}$ and $\phi_i(v^s_{k-1-|s|})=v^{is}_{k-1-|s|}$.
    Then the following hold:
    \begin{enumerate}[label=(\roman*)]
      \item\label{item:e1} $\phi_i$, restricted to $V(H_{k-1})$, is an isomorphism from $H_{k-1}$ to $H_k[Y_i\setminus Z_k]$.
      \item\label{item:e2} $a\in Y_0\setminus Z_k$ and $b\in Y_1\setminus Z_k$ are adjacent in $H_k$ if and only if $a=u^{01^{j}}_{k-1-j}$ and $b=v^{10^{j'}}_{k-1-j'}$ for some $j,j'\leq k-2$.
      \item\label{item:e3} $u^\varepsilon_kv^\varepsilon_k$ is an isolated edge of $H_k$.
      \item\label{item:e4} $H_k$ protects $\sub(E,k)$.
    \end{enumerate}
\end{proposition}
\begin{proof}
    Let $k\geq 2$ and $G=\obs(E,k)$.
    For each $i\in \{0,1\}$, let $Z_k^i=Z_k\cap Y_i$.
    By \zcref{cor:Matrixpivot}, $H_k=(G\wedge Z_k^1)\wedge Z_k^0-Z_k$.
    Observe that $G$ is bipartite and by \zcref{lem:nbdE}, $(Y_0\cap V_k)\cap N_G(Z_k^1)=\emptyset$.
    Therefore, by \zcref{lem:newpivot}, pivoting $Z_k^1$ does not affect the adjacency between the vertices in~$Y_0$. Hence $(G\wedge Z_k^1)[Y_0]=G[Y_0]$.
    Note that $\phi_0$ is an isomorphism from $\obs(E,k-1)$ to $G[Y_0]$, where $Z_{k-1}$ is mapped to $Z_k^0$.
    Hence, $\phi_0$, restricted to $V(H_{k-1})$, is an isomorphism from $H_{k-1}$ to $H_k[Y_0\setminus Z_k]$.
    Similarly, $\phi_1$, restricted to $V(H_{k-1})$, is an isomorphism from $H_{k-1}$ to $H_k[Y_1\setminus Z_k]$.

    Now let us prove \ref{item:e2}.
    Suppose that $a\in Y_0\setminus Z_k$ and $b\in Y_1\setminus Z_k$.
    First, assume that $a=v^{0r}_{k-1-|r|}$.
    Since $G$ is bipartite and pivoting $Z_k$ does not change the bipartition of $G-Z_k$, we may assume that $b=u^{1r'}_{k-1-|r'|}$.
    Then $a$ and $b$ are non-adjacent in $G$ by \zcref{lem:nbdE}.
    
    To show $a$ and $b$ are non-adjacent in $H_k$, by \zcref{lem:newpivot}, it is enough to show that there is no $s\in \{0,1\}^k$ such that $v^{s}_0\in N_G(b)$, $u^{s}_0\in N_G(a)$ and $u^{s'}_0\notin N_G(a)$ for each $s'\succ s$.
    If $r=0^{|r|}$, then there is no $s\in \{0,1\}^k$ such that $u^s_0\in N_G(a)$ and therefore $a$ and $b$ are non-adjacent in~$H_k$.
    Therefore, we may assume that $r\neq 0^{|r|}$.
    By \zcref{lem:nbdE}, $a\in N_G(u^{0^k}_0)$, $a\notin N_G(u^{10^{k-1}}_0)$, and $N_G(u^s_0)\supseteq N_G(u^{s'}_0)$ for each $s\prec s'$.
    Hence there is a unique $s\prec 10^{k-1}$ such that $u^{s}_0\in N_G(a)$ and $u^{s'}_0\notin N_G(a)$ for each $s'\succ s$.
    However, $s\prec 10^{k-1}$, so $v^{S^-(s)}_0\notin N_G(b)$.
Therefore, $a$ and $b$ are non-adjacent in $H_k$.
    
    Next, assume that $a=u^{0r}_{k-1-|r|}$.
    As before, we may assume that $b=v^{1r'}_{k-1-|r'|}$.
    Then $a$ and $b$ are adjacent in $G$ by \zcref{lem:nbdE}.
    Then by \zcref{lem:newpivot}, the adjacency between $a$ and $b$ changes if and only if there exists $s\in \{0,1\}^k$ such that $v^s_0\in N_G(a)$, $u^s_0\in N_G(b)$, and $u^{s'}_0\notin N_G(b)$ for each $s'\succ s$.
    
    By \zcref{lem:nbdE}, $a$ is complete to $\{v^{1s}_{k-1-|s|}\colon s\in \{0,1\}^{\leq k-1}\}$.
    If $r\notin \{ 1^j\colon j\leq k-1\}$, then $a\in N_G(v^{01^{k-1}}_0)$ and $b\in N_G(u^{01^{k-1}}_0)$.
    By \zcref{lem:nbdE}, $N_G(u^s_0)\supseteq N_G(u^{s'}_0)$ for each $s\prec s'$.
    Hence there exists a unique element $s\succcurlyeq 01^{k-1}$ such that $u^s_0\in N_G(b)$ and $u^{s'}_0\notin N_G(b)$ for each $s'\succ s$.
    Moreover, $a\in N_G(v^{s}_0)$, so by \zcref{lem:newpivot}, $a$ and $b$ are non-adjacent in $H_k$.

    Now we may assume that $r\in \{ 1^j\colon j\leq k-1\}$.
    If $r'\notin \{ 0^{j'}\colon j'\leq k-1\}$, then $a\in N_G(v^{10^{k-1}}_0)$ and $b\in N_G(u^{10^{k-1}}_0)$.
    Again by \zcref{lem:nbdE}, there exists a unique element $s\succcurlyeq 10^{k-1}$ such that $u^s_0\in N_G(b)$ and $u^{s'}_0\notin N_G(b)$ for each $s'\succ s$.
    Moreover, $a\in N_G(v^{s}_0)$, so by \zcref{lem:newpivot},~$a$ and~$b$ are non-adjacent in $H_k$.

    Finally, we may assume that $r'\in \{ 0^{j'}\colon j'\leq k-1\}$.
    By \zcref{lem:nbdE}, $s=01^{k-1}$ is the unique element such that $u^{s}_0\in N_G(b)$ and $u_0^{s'}\notin N_G(b)$ for each $s'\succ s$. 
    However, $v^{01^{k-1}}_0\notin N_G(a)$, so  by \zcref{lem:newpivot}, $a$ and $b$ are adjacent in $H_k$.

    Lastly, $u^\varepsilon_kv^\varepsilon_k$ is an isolated edge of $G$ and $u^\varepsilon_k,v^\varepsilon_k\notin Z_k$, so $u^\varepsilon_kv^\varepsilon_k$ is an isolated edge of $H_k$.
    This proves \ref{item:e3}.

    To prove \ref{item:e4}, we use induction on $k$.
    If $k=1$, it is easy to see that $H_k$ protects $\sub(E,k)$.
    Now suppose that $k\geq 2$.
    Observe that each edge in $\sub(E,k)$ is not incident with $Z_k$.
    For each $r\in \{0,1\}^{\leq k-2}$, we have $u^r_{k-1-|r|}v^r_{k-1-|r|}\in E(H_{k-1})$ since $H_{k-1}$ protects $\sub(E,k-1)$.
    Then~$\phi_0$ and $\phi_1$ are isomorphisms by \ref{item:e1}, so we have $u^{ir}_{k-1-|r|}v^{ir}_{k-1-|r|}\in E(H_k)$ for each $i\in \{0,1\}$.
    With \ref{item:e3}, this completes the proof.
\end{proof}

A \emph{rooted square tree} $T_k$ of height $k$ with a \emph{root edge} $e$, is defined as follows:
$T_0$ is a graph with a single edge $e$, which is the root edge.
Let $T_k$ be a graph such that
\begin{itemize}
    \item contains a unique $C_4$ that contains $e$ and two vertices $u$ and $v$ that are not incident with~$e$,
    \item if we delete the $C_4$ containing $e$, then there are exactly two components, each isomorphic to the rooted square tree of height $k-1$ with a root edge $e_1$ and $e_2$,
    \item $u$ and $v$ both have degree $3$, where $u$ is adjacent to one end of $e_1$ and $v$ is adjacent to one end of $e_2$, and
    \item both ends of $e$ have degree $2$.
\end{itemize}
It is easy to see that for each $k\geq 1$, $T_k$ contains an induced subdivision of $\bin_{k}$.

\begin{proposition}\label{prop:tree_in_E}
    For each $k\geq 2$, $\obs(E,k)$ has a pivot-minor isomorphic to a subdivision of $\bin_{k-2}$, protecting $\sub(E,k)$.
\end{proposition}
\begin{proof}
    Let $H_k$ be as in \zcref{prop:Epivotgraph}.
    We claim that for each $k\geq 2$, $H_k-(\{u^{1^i}_{k-i}\colon i\leq k\}\cup \{v^{0^i}_{k-i}\colon i\leq k\})$ contains $T_{k-2}$ as an induced subgraph, where $u^0_{k-1}v^1_{k-1}$ is the root edge.
    If $k=2$, it is trivial from \zcref{prop:Epivotgraph}.

    Now suppose that $k\geq 3$.
    Then by \zcref{prop:Epivotgraph} and the induction hypothesis, $H_k$ contains two disjoint induced copies $H_k[X]$ and $H_k[Y]$ of $T_{k-3}$ with root edges $u^{00}_{k-2}v^{01}_{k-2}$ and $u^{10}_{k-2}v^{11}_{k-2}$, respectively.
    Moreover, $X\cup Y$ is disjoint from $\{u^{1^i}_{k-|i|}\colon i\leq k\}\cup \{v^{0^i}_{k-|i|}\colon i\leq k\}$.
    Then $H_k[X\cup Y\cup \{u^0_{k-1},v^1_{k-1},u^{01}_{k-2},v^{10}_{k-2}\}]$ is isomorphic to $T_{k-2}$ with a root edge $u^0_{k-1}v^1_{k-1}$ that does not contain vertices in $\{u^{1^i}_{k-|i|}\colon i\leq k\}\cup \{v^{0^i}_{k-|i|}:i\leq k\}$.
    See \zcref{fig:Find_Tree_E} for an illustration.

    Since $T_{k-2}$ contains an induced subdivision of $\bin_{k-2}$, we conclude that $\obs(E,k)$ has a pivot-minor isomorphic to a subdivision of $\bin_{k-2}$ protecting $\sub(E,k)$. 
\end{proof}

\begin{center}
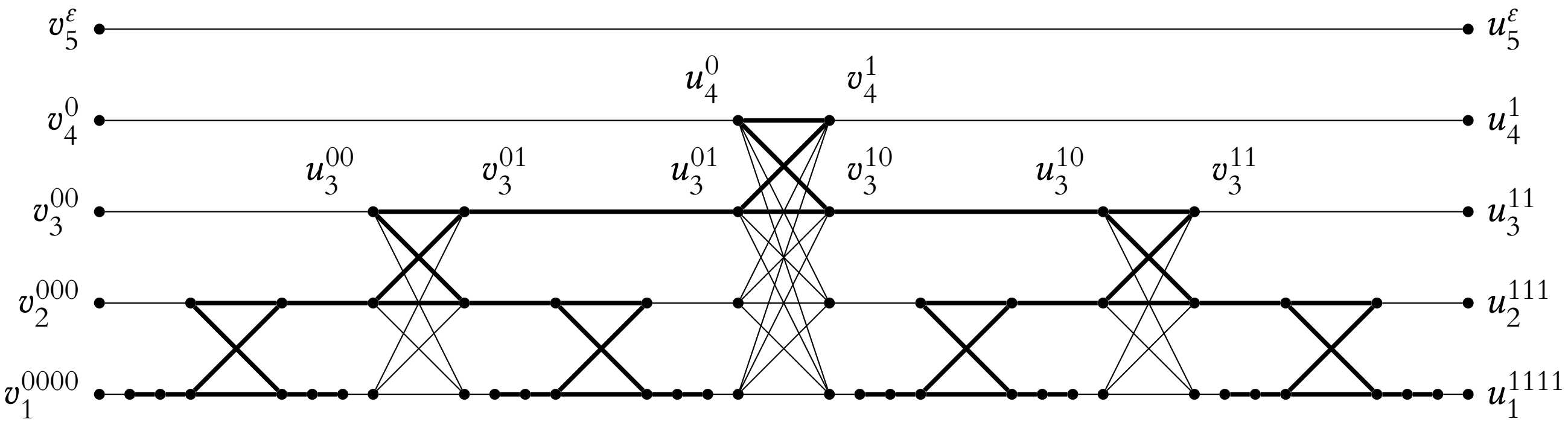
\begin{figure}[t]
	\centering
	\begin{tikzpicture}
		\tikzstyle{v}=[circle, draw, solid, fill=black, inner sep=0pt, minimum width=3pt]
		\node [v,label=left:$v_{5}^\varepsilon$] (ve) at (-7.5,2) {};
		\node [v,label=right:$u_{5}^\varepsilon$] (ue) at (7.5,2) {};
		\node [v,label=left:$v_{4}^0$] (v0) at (-7.5,1) {};
		\node [v,label=above left:$u_{4}^0$] (u0) at (-0.5,1) {};
		\node [v,label=above right:$v_{4}^1$] (v1) at (0.5,1) {};
		\node [v,label=right:$u_{4}^1$] (u1) at (7.5,1) {};
		\node [v,label=left:$v_{3}^{00}$] (v00) at (-7.5,0) {};
		\node [v,label=above left:$u_{3}^{00}$] (u00) at (-4.5,0) {};
		\node [v,label=above right:$v_{3}^{01}$] (v01) at (-3.5,0) {};
		\node [v,label=above left:$u_{3}^{01}$] (u01) at (-0.5,0) {};
		\node [v,label=above right:$v_{3}^{10}$] (v10) at (0.5,0) {};
		\node [v,label=above left:$u_{3}^{10}$] (u10) at (3.5,0) {};
		\node [v,label=above right:$v_{3}^{11}$] (v11) at (4.5,0) {};
		\node [v,label=right:$u_{3}^{11}$] (u11) at (7.5,0) {};
		\node [v,label=left:$v_{2}^{000}$] (v000) at (-7.5,-1) {};
		\node [v] (u000) at (-6.5,-1) {};
		\node [v] (v001) at (-5.5,-1) {};
		\node [v] (u001) at (-4.5,-1) {};
		\node [v] (v010) at (-3.5,-1) {};
		\node [v] (u010) at (-2.5,-1) {};
		\node [v] (v011) at (-1.5,-1) {};
		\node [v] (u011) at (-0.5,-1) {};
		\node [v] (v100) at (0.5,-1) {};
		\node [v] (u100) at (1.5,-1) {};
		\node [v] (v101) at (2.5,-1) {};
		\node [v] (u101) at (3.5,-1) {};
		\node [v] (v110) at (4.5,-1) {};
		\node [v] (u110) at (5.5,-1) {};
		\node [v] (v111) at (6.5,-1) {};
		\node [v,label=right:$u_{2}^{111}$] (u111) at (7.5,-1) {};
		\node [v,label=left:$v_{1}^{0000}$] (v0000) at (-7.5,-2) {};
		\node [v] (u0000) at (-7.167,-2) {};
		\node [v] (v0001) at (-6.833,-2) {};
		\node [v] (u0001) at (-6.5,-2) {};
		\node [v] (v0010) at (-5.5,-2) {};
		\node [v] (u0010) at (-5.167,-2) {};
		\node [v] (v0011) at (-4.833,-2) {};
		\node [v] (u0011) at (-4.5,-2) {};
		\node [v] (v0100) at (-3.5,-2) {};
		\node [v] (u0100) at (-3.167,-2) {};
		\node [v] (v0101) at (-2.833,-2) {};
		\node [v] (u0101) at (-2.5,-2) {};
		\node [v] (v0110) at (-1.5,-2) {};
		\node [v] (u0110) at (-1.167,-2) {};
		\node [v] (v0111) at (-0.833,-2) {};
		\node [v] (u0111) at (-0.5,-2) {};
		\node [v] (v1000) at (0.5,-2) {};
		\node [v] (u1000) at (0.833,-2) {};
		\node [v] (v1001) at (1.167,-2) {};
		\node [v] (u1001) at (1.5,-2) {};
		\node [v] (v1010) at (2.5,-2) {};
		\node [v] (u1010) at (2.833,-2) {};
		\node [v] (v1011) at (3.167,-2) {};
		\node [v] (u1011) at (3.5,-2) {};
		\node [v] (v1100) at (4.5,-2) {};
		\node [v] (u1100) at (4.833,-2) {};
		\node [v] (v1101) at (5.167,-2) {};
		\node [v] (u1101) at (5.5,-2) {};
		\node [v] (v1110) at (6.5,-2) {};
		\node [v] (u1110) at (6.833,-2) {};
		\node [v] (v1111) at (7.167,-2) {};
		\node [v,label=right:$u_{1}^{1111}$] (u1111) at (7.5,-2) {};
\draw (ue)--(ve);
		\draw (u0)--(v0) (u0)--(v100) (u0)--(v1000);
		\draw (u00)--(v00) (u00)--(v0100);
		\draw (u000)--(v000);
		\draw (u0000)--(v0000);
		\draw (u001)--(v0100);
		\draw (u0011)--(v0011) (u0011)--(v01) (u0011)--(v010) (u0011)--(v0100);
		\draw (u01)--(v100) (u01)--(v1000);
		\draw (u0100)--(v0100);
		\draw (u011)--(v011) (u011)--(v1) (u011)--(v10) (u011)--(v100) (u011)--(v1000);
		\draw (u0111)--(v0111) (u0111)--(v1) (u0111)--(v10) (u0111)--(v100) (u0111)--(v1000);
		\draw (u1)--(v1);
		\draw (u10)--(v1100);
		\draw (u100)--(v100);
		\draw (u1000)--(v1000);
		\draw (u101)--(v1100);
		\draw (u1011)--(v1011) (u1011)--(v11) (u1011)--(v110) (u1011)--(v1100);
		\draw (u11)--(v11);
		\draw (u1100)--(v1100);
		\draw (u111)--(v111);
		\draw (u1111)--(v1111);
\draw [line width=1.4pt] (u0)--(v1) (u0)--(v10);
		\draw [line width=1.4pt] (u00)--(v01) (u00)--(v010);
		\draw [line width=1.4pt] (u000)--(v001) (u000)--(v0010);
		\draw [line width=1.4pt] (u0000)--(v0001);
		\draw [line width=1.4pt] (u0001)--(v0001) (u0001)--(v001) (u0001)--(v0010);
		\draw [line width=1.4pt] (u001)--(v001) (u001)--(v01) (u001)--(v010);
		\draw [line width=1.4pt] (u0010)--(v0010) (u0010)--(v0011);
		\draw [line width=1.4pt] (u01)--(v01) (u01)--(v1) (u01)--(v10);
		\draw [line width=1.4pt] (u010)--(v010) (u010)--(v011) (u010)--(v0110);
		\draw [line width=1.4pt] (u0100)--(v0101);
		\draw [line width=1.4pt] (u0101)--(v0101) (u0101)--(v011) (u0101)--(v0110);
		\draw [line width=1.4pt] (u0110)--(v0110) (u0110)--(v0111);
		\draw [line width=1.4pt] (u10)--(v10) (u10)--(v11) (u10)--(v110);
		\draw [line width=1.4pt] (u100)--(v101) (u100)--(v1010);
		\draw [line width=1.4pt] (u1000)--(v1001);
		\draw [line width=1.4pt] (u1001)--(v1001) (u1001)--(v101) (u1001)--(v1010);
		\draw [line width=1.4pt] (u101)--(v101) (u101)--(v11) (u101)--(v110);
		\draw [line width=1.4pt] (u1010)--(v1010) (u1010)--(v1011);
		\draw [line width=1.4pt] (u110)--(v110) (u110)--(v111) (u110)--(v1110);
		\draw [line width=1.4pt] (u1100)--(v1101);
		\draw [line width=1.4pt] (u1101)--(v1101) (u1101)--(v111) (u1101)--(v1110);
		\draw [line width=1.4pt] (u1110)--(v1110) (u1110)--(v1111);
	\end{tikzpicture}
\caption{$\obs(E,5)\wedge Z_5-Z_5$ contains a rooted square tree $T_{3}$ as an induced subgraph, which is indicated by bold edges.}
\label{fig:Find_Tree_E}
\end{figure}
\end{center}

\subsection{$\obs(F,k)$}

We use the same labeling of vertices of $\obs(F,k)$ given as in the definition of $\obs(F,k)$.
First, we list the neighborhood of each vertex of $\obs(F,k)$.

\begin{lemma}\label{lem:nbdF}
    Let $k\geq 0$ and $G=\obs(F,k)$.
    For each $s\in \{0,1\}^{k}$ and $r\in \{0,1\}^{\leq k}$, we have
    \begin{align*}
        N_G(u^{s}_0)&=\{ v^q_{k-|q|}\colon s=q \text{ or for some } i\in [|q|], s_i=0, q_i=1, \text{ and } s_j=q_j\text{ for all }j<i \},\\
        N_G(v^{r}_{k-|r|})&= \{ u^q_{0}\colon r=q \text{ or for some } i\in [|r|], q_i=0, r_i=1, \text{ and } q_j=r_j\text{ for all }j<i \}\\
        &\quad\cup \{ w^q_{0}\colon r=q \text{ or for some } i\in[|r|], q_i=1, r_i=0, \text{ and } q_j=r_j\text{ for all }j<i \}, \text{ and}\\
        N_G(w^{s}_0)&= \{ v^q_{k-|q|}\colon s=q \text{ or for some } i\in[|q|], s_i=1, q_i=0, \text{ and } s_j=q_j\text{ for all }j<i \}.
    \end{align*}
    Thus, for $s,s'\in \{0,1\}^k$ with $s\prec s'$, we have $N_G(u^s_0)\supseteq N_G(u^{s'}_0)$.
\end{lemma}
\begin{proof}
    We proceed by induction on $k$.
    If $k=0$, then the statement is trivial.
    Now suppose that $k\geq 1$ and let $G'=\obs(F,k-1)$.
    Let $s\in \{0,1\}^{k}$ and let $s'=s_2\cdots s_{k}\in \{0,1\}^{k-1}$.
    By the induction hypothesis, $N_{G'}(u^{s'}_{0})=\{v^{q'}_{k-1-|q'|}\colon s'=q' \text { or for some } i\in[|q'|], s'_i=0, q'_i=1, \text{ and } s'_j=q'_j\text{ for all } j<i \}$.
    By the definition of $\obs(F,k)$, if $s_1=0$,
    \[N_G(u^s_{0})=\{v^{s_1q'}_{k-1-|q'|}\colon v^{q'}_{k-1-|q'|}\in N_{G'}(u^{s'}_{0})\} \cup \{v^{1q'}_{k-1-|q'|}\colon q'\in \{0,1\}^{\leq k-1}\},\]
    and if $s_1=1$, 
    \[N_G(u^s_{0})= \{v^{s_1q'}_{k-1-|q'|}\colon v^{q'}_{k-1-|q'|}\in N_{G'}(u^{s'}_{0})\}.\]
    Now the conclusion for $N_G(u^s_{0})$ follows easily.
    Similarly, we can obtain the desired conclusion for $N_G(w^s_0)$.

    By the construction of $\obs(F,k)$, neighbors of $v^{r}_{k-|r|}$ are contained in $U_k\cup W_k$.
    Therefore, the conclusion for $N_G(v^{r}_{k-|r|})$ follows from the results on $N_G(u^s_{0})$ and $N_G(w^s_{0})$.
\end{proof}

\begin{proposition}\label{prop:Fpivot}
    Let $k\geq 2$ and let $G=\obs(F,k)$.
    Let $X=\{w^{1r0}_0\colon r\in \{0,1\}^{k-2}\}$ and let $Y=\{v^{1s}_{k-1-|s|}\colon s\in \{0,1\}^{\leq k-3}\}$.
    Let $Z=\bigcup_{s\in \{0,1\}^k}\{u^s_0,v^s_0\}$ and let $H=(G\wedge Z)[X\cup Y]$.
    Then $H$ is isomorphic to $\obs(D,k-2)$.
\end{proposition}
\begin{proof}
    First, $G$ is bipartite with a bipartition $(U_k\cup W_k, V_k)$.
    Hence $G\wedge Z-Z$ is bipartite with a bipartition $((U_k\cup W_k)\setminus Z, V_k\setminus Z)$.
    Therefore, $H$ is bipartite with a bipartition $(X,Y)$.

    We claim that $N_{H}(v^{1s}_{k-1-|s|})= \{w^{1sp0}_0\colon p\in \{0,1\}^{k-2-|s|} \} $ for each $s\in \{0,1\}^{\leq k-3}$.
    If this claim holds, then for each $s\in \{0,1\}^{k-3}$, $N_H(v^{1s}_{2})=\{w^{1s00}_0,w^{1s10}_0\}$, and for each $s'\in \{0,1\}^{\leq k-4}$, $N_H(v^{1s'}_{k-1-|s'|})$ is the disjoint union of $N_H(v^{1s'0}_{k-2-|s'|})$ and $N_H(v^{1s'1}_{k-2-|s'|})$, and therefore, $H$ is isomorphic to $\obs(D,k-2)$.

    Let $b=v^{1s}_{k-1-|s|}\in Y$.
    Let $a= w^{1r0}_0\in X$ for  $r\in \{0,1\}^{k-2}$.
    Let $q=S^-(1s0^{k-1-|s|})$.
    Then by \zcref{lem:nbdF}, $q$ is the $\preccurlyeq$-maximal element of $\{0,1\}^k$ such that $u^{q}_0\in N_G(b)$.

    First, suppose that $r=sp$ where $p\in \{0,1\}^{k-2-|s|}$.
    Then by \zcref{lem:nbdF}, $a$ and $b$ are non-adjacent in $G$ and $v^{q}_0\in N_G(a)$.
    Therefore, by \zcref{lem:newpivot}, $a$ and $b$ are adjacent in $H$.

    Next, suppose that $r\prec s0^{k-2-|s|}$.
    Then by \zcref{lem:nbdF}, $a$ and $b$ are adjacent in $G$ and $v^{q}_0\in N_G(a)$.
    Therefore, by \zcref{lem:newpivot}, $a$ and $b$ are non-adjacent in $H$.

    Lastly, suppose that $s1^{k-2-|s|}\prec r$.
    Then by \zcref{lem:nbdF}, $a$ and $b$ are non-adjacent in $G$ and $v^{q}_0\notin N_G(a)$.
    Therefore, by \zcref{lem:newpivot}, $a$ and $b$ are non-adjacent in $H$.
    This proves the claim.
\end{proof}

\begin{proposition}\label{prop:tree_in_F}
    For each non-negative integer $k\geq 3$, $\obs(F,k)$ has a pivot-minor isomorphic to $I(\bin_{\lfloor \frac{k-3}{2}\rfloor})$.
\end{proposition}
\begin{proof}
    By \zcref{prop:Fpivot}, $\obs(F,k)$ has a pivot-minor isomorphic to $\obs(D,k-2)$, which contains a pivot-minor isomorphic to $I(\bin_{\lfloor \frac{k-3}{2}\rfloor})$ by \zcref{prop:tree_in_D}.
\end{proof}

\subsection{$\obs(\overline{F},k)$}
We use the same labeling of vertices of $\obs(\overline{F},k)$ given as in the definition of $\obs(\overline{F},k)$.
First, we list the neighborhood of each vertex of $\obs(\overline{F},k)$.

\begin{lemma}\label{lem:nbdFF}
    Let $k\geq 0$ and $G=\obs(\overline{F},k)$.
    For each $s\in \{0,1\}^{k}$ and $r\in \{0,1\}^{\leq k}$, we have
    \begin{align*}
        N_G(u^{s}_0)&=\{ v^q_{k-|q|}\colon s=q \text{ or for some } i\in [|q|], s_i=0, q_i=1, \text{ and } s_j=q_j\text{ for all }j<i \}\\
        &\quad \cup \{ w^q_0\colon s\preccurlyeq q \},\\
        N_G(v^{r}_{k-|r|})&= \{ u^q_{0}\colon r=q \text{ or for some } i\in [|r|], q_i=0, r_i=1, \text{ and } q_j=r_j\text{ for all }j<i \}\\
        &\quad \cup \{ w^q_{0}\colon r=q \text{ or for some } i\in[|r|], q_i=1, r_i=0, \text{ and } q_j=r_j\text{ for all }j<i \}, \text{ and}\\
        N_G(w^{s}_0)&= \{u^q_0\colon s\succcurlyeq q\}\\
        &\quad \cup \{ v^q_{k-|q|}\colon s=q \text{ or for some } i\in[|q|], s_i=1, q_i=0, \text{ and } s_j=q_j\text{ for all }j<i \}.
    \end{align*}
    Thus, for $s,s'\in \{0,1\}^k$ with $s\prec s'$, we have $N_G(u^s_0)\supseteq N_G(u^{s'}_0)$.
\end{lemma}
\begin{proof}
    We proceed by induction on $k$.
    If $k=0$, then the statement is trivial.
    Now suppose that $k\geq 1$ and let $G'=\obs(\overline{F},k-1)$.
    Let $s\in \{0,1\}^{k}$ and let $s'=s_2\cdots s_{k}\in \{0,1\}^{k-1}$.
    By the induction hypothesis, $N_{G'}(u^{s'}_{0})=\{v^{q'}_{k-1-|q'|}\colon s'=q' \text { or for some } i\in[|q'|], s'_i=0, q'_i=1, \text{ and } s'_j=q'_j\text{ for all } j<i \}\cup \{w^{q'}_0:s'\preccurlyeq q'\}$.
    By the definition of $\obs(\overline{F},k)$, if $s_1=0$,
    \begin{align*}
    N_G(u^s_{0})&= \{v^{s_1q'}_{k-1-|q'|}\colon v^{q'}_{k-1-|q'|}\in N_{G'}(u^{s'}_{0})\} \cup \{w^{s_1q'}_{0}\colon w^{q'}_{0}\in N_{G'}(u^{s'}_{0})\}\\
    &\quad \cup \{v^{1q'}_{k-1-|q'|}\colon q'\in \{0,1\}^{\leq k-1}\} \cup \{w^{1q'}_{0}\colon q'\in \{0,1\}^{k-1}\},
    \end{align*}
    and if $s_1=1$, 
    \[N_G(u^s_{0})= \{v^{s_1q'}_{k-1-|q'|}\colon v^{q'}_{k-1-|q'|}\in N_{G'}(u^{s'}_{0})\}\cup \{w^{s_1q'}_{0}\colon w^{q'}_{0}\in N_{G'}(u^{s'}_{0})\}.\]
    Now the conclusion for $N_G(u^s_{0})$ follows easily.
    Similarly, we can obtain the desired conclusion for $N_G(w^s_0)$.

    By the construction of $\obs(\overline{F},k)$, neighbors of $v^{r}_{k-|r|}$ are contained in $U_k\cup W_k$.
    Therefore, the conclusion for $N_G(v^{r}_{k-|r|})$ follows from the results on $N_G(u^s_{0})$ and $N_G(w^s_{0})$.
\end{proof}

Next, we define several graphs that will be used as intermediate steps.
For each non-negative integer $k$, let $\overline{D}_k$ be a graph obtained from $\obs(D,k)$ by turning $\{ v_k^i\colon i\in[2^k] \}$ into a clique, and let $\overline{B}_k$ be a graph obtained from $\bin_k$ by adding an edge between all pairs of vertices that have the same parent.
It is easy to see that $\overline{B}_{2k}$ contains $\obs(B,k)$ as an induced subgraph.

Recall from \zcref{sec:findingtree} that for non-negative integers $i\leq k$, $T_{k,i}$ is a rooted tree such that every leaf has distance exactly $k$ to the root, every node of distance less than $i$ to the root has exactly three children, and every node of distance at least $i$ and less than $k$ to the root has exactly two children.
Let $R_{k,i}$ be a graph on $V(T_{k,i})$ such that two vertices $u$ and $v$ are adjacent if and only if
\begin{itemize}
    \item $u$ is an ancestor of $v$ in $T_{k,i}$ and the distance from $v$ to the root in $T_{k,i}$ is exactly $i$,
    \item $u$ and $v$ are distinct vertices such that both $u$ and $v$ have distance exactly $i$ to the root in~$T_{k,i}$,
    \item $v$ is a parent of $u$ in $T_{k,i}$ and the distance from $v$ to the root in $T_{k,i}$ is at least $i$, or
    \item $u$ and $v$ have the same parent in $T_{k,i}$ and the distance from $u$ to the root in $T_{k,i}$ is at least $i+1$.
\end{itemize}

\begin{lemma}\label{lem:FFDD}
    Let $k$ and $i$ be positive integers.
    Then $R_{k,i}$ contains a pivot-minor isomorphic to~$R_{k,i-1}$.
\end{lemma}
\begin{proof}
    Let $v_1,\ldots,v_{3^{i-1}}$ be the nodes of $T_{k,i}$ whose distance to the root is exactly $i-1$.
    For each $j\in [3^{i-1}]$, choose a child $w_j$ of $v_j$.
    Then $R_{k,i}\wedge v_1w_1\wedge\cdots \wedge v_{3^{i-1}}w_{3^{i-1}}$ contains an induced subgraph isomorphic to $R_{k,i-1}$.
\end{proof}

\begin{proposition}\label{prop:DDpivot}
    For each non-negative integer $k$, $\overline{D}_{2k}$ has a pivot-minor isomorphic to $\overline{B}_k$.
\end{proposition}
\begin{proof}
    Observe that $\overline{D}_{2k}$ contains $R_{k,k}$ as an induced subgraph.
    By applying \zcref{lem:FFDD} repeatedly, we deduce that $R_{k,k}$ has a pivot-minor isomorphic to $R_{k,0}=\overline{B}_k$.
\end{proof}

\begin{proposition}\label{prop:FFpivot}
    Let $k\geq 2$ and let $G=\obs(\overline{F},k)$.
    Let $X=\{w^{1r0}_0\colon r\in \{0,1\}^{k-2}\}$ and let $Y=\{v^{1s}_{k-1-|s|}\colon s\in \{0,1\}^{\leq k-3}\}$.
    Let $Z=\bigcup_{s\in \{0,1\}^k}\{u^s_0,v^s_0\}$ and let $H=(G\wedge Z)[X\cup Y]$.
    Then $H$ is isomorphic to $\overline{D}_{k-2}$.
\end{proposition}
\begin{proof}
    First, since $N_G(Y)\cap (Z\cap V_k)=\emptyset$, by \zcref{lem:newpivot}, the adjacency between two vertices in $Y$ does not change by pivoting $Z$.
    Hence $Y$ is an independent set in $H$.
    We claim that $N_H(v^{1s}_{k-1-|s|})=\{w^{1sp0}_0\colon p\in \{0,1\}^{k-2-|s|}\}$ and $X$ is a clique in $H$.

    If this claim holds, then
    \begin{itemize}
        \item for each $s\in \{0,1\}^{k-3}$, $N_H(v^{1s}_{2})=\{w^{1s00}_0,w^{1s10}_0\}$ and
        \item for each $s'\in \{0,1\}^{\leq k-4}$, $N_H(v^{1s'}_{k-1-|s'|})$ is the disjoint union of $N_H(v^{1s'0}_{k-2-|s'|})$ and $N_H(v^{1s'1}_{k-2-|s'|})$.
    \end{itemize}
    Therefore, $H$ is isomorphic to $\overline{D}_{k-2}$.

    Let $b=v^{1s}_{k-1-|s|}\in Y$.
    Let $a=w^{1r0}_0\in X$ for $r\in \{0,1\}^{k-2}$.
    Let $q=S^-(1s0^{k-1-|s|})$.
    Then by \zcref{lem:nbdFF}, $q$ is the $\preccurlyeq$-maximal element of $\{0,1\}^k$ such that $u^{q}_0\in N_G(b)$.

    First, suppose that $r=sp$ where $p\in \{0,1\}^{k-2-|s|}$.
    Then by \zcref{lem:nbdFF}, $a$ and $b$ are non-adjacent in $G$ and $v^{q}_0\in N_G(a)$.
    Therefore, by \zcref{lem:newpivot}, $a$ and $b$ are adjacent in $H$.

    Next, suppose that $r\prec s0^{k-2-|s|}$.
    Then by \zcref{lem:nbdFF}, $a$ and $b$ are adjacent in $G$ and $v^{q}_0\in N_G(a)$.
    Therefore, by \zcref{lem:newpivot}, $a$ and $b$ are non-adjacent in $H$.

    Now suppose that $s1^{k-2-|s|}\prec r$.
    Then by \zcref{lem:nbdFF}, $a$ and $b$ are non-adjacent in $G$ and $v^{q}_0\notin N_G(a)$.
    Therefore, by \zcref{lem:newpivot}, $a$ and $b$ are non-adjacent in $H$.
    This proves $N_H(v^{1s}_{k-1-|s|})=\{w^{1sp0}_0\colon p\in \{0,1\}^{k-2-|s|}\}$. 

    Lastly, let $a'=w^{1r'0}_0\in X$ for $r'\in \{0,1\}^{k-2}$ such that $r'\prec r$.
    Then by \zcref{lem:nbdFF}, $a$ and~$a'$ are non-adjacent in $G$.
    Furthermore, $u^{1r'0}_0\in N_G(a)$, $u^{1r0}_0\notin N_G(a')$ and $1r0$ and $1r'0$ are the $\preccurlyeq$-maximal elements of $\{0,1\}^k$ such that $u^{r}_0\in N_G(a)$ and $u^{r'}_0\in N_G(a')$, respectively.
    Therefore, by \zcref{lem:newpivot}, $a$ and $a'$ are adjacent in $H$.
    This proves the claim.
\end{proof}

\begin{proposition}\label{prop:tree_in_FF}
    For each integer $k\geq 4$, $\obs(\overline{F},k)$ has a pivot-minor isomorphic to $\obs(B,\lfloor\frac{k-4}{4}\rfloor)$.
\end{proposition}
\begin{proof}
    By \zcref{prop:FFpivot}, $\obs(\overline{F},k)$ has a pivot-minor isomorphic to $\overline{D}_{k-2}$, which has a pivot-minor isomorphic to $\overline{B}_{\lfloor \frac{k-2}{2}\rfloor}$ by \zcref{prop:DDpivot}.
    Since $\overline{B}_{\lfloor \frac{k-2}{2}\rfloor}$ has an induced subgraph isomorphic to $\obs(B,\lfloor\frac{k-4}{4}\rfloor)$, we deduce the desired result.
\end{proof}

\subsection{$\obs(G,k)$}
We use the same labeling of vertices of $\obs(G,k)$ given as in the definition of $\obs(G,k)$.
To use \zcref{lem:twohalfpivot}, we list the neighborhood of each vertex of $\obs(G,k)$.

\begin{lemma}\label{lem:nbdG}
    Let $k\geq 0$ and $G=\obs(G,k)$.
    For each $s\in \{0,1\}^k$, we have
    \begin{align*}
        N_G(u^s_0)&=\{v^q_0\colon s\preccurlyeq q\},\\
        N_G(v^s_0)&=\{u^q_{k-|q|}\colon s=q\text{ or for some }i\in [|q|], s_i=1,q_i=0,\text{ and }s_j=q_j\text{ for all }j<i\},\\
        N_G(w^s_0)&=\{x^q_{k-|q|}\colon s=q\text{ or for some }i\in [|q|], s_i=0,q_i=1,\text{ and }s_j=q_j\text{ for all }j<i\},\text{ and}\\
        N_G(x^s_0)&=\{w^q_0\colon s\succcurlyeq q\}.
    \end{align*}
    Also, for each $s\in \{0,1\}^{\leq k-1}$,
    \begin{align*}
        N_G(u^s_{k-|s|})&=\{x^s_{k-|s|}\}\cup \{v^q_0\colon \text{ for some }i\in [|s|], s_i=0,q_i=1,\text{ and }s_j=q_j\text{ for all }j<i \}\text{ and }\\
        N_G(x^s_{k-|s|})&=\{u^s_{k-|s|}\}\cup \{w^q_0\colon \text{ for some }i\in [|s|], s_i=1,q_i=0,\text{ and }s_j=q_j\text{ for all }j<i \}.
    \end{align*}
    Thus, for $s,s'\in \{0,1\}^k$ with $s\prec s'$, we have $N_G(u^s_0)\supseteq N_G(u^{s'}_0)$.
\end{lemma}
\begin{proof}
    We proceed by induction on $k$.
    If $k=0$, then the statement is trivial.
    Now suppose that $k\geq 1$ and let $G'=\obs(G,k-1)$.
    Let $s\in \{0,1\}^{\leq k}$.
    If $s=\varepsilon$, then it is easy to check the statement holds, so suppose that $|s|\geq1$.
    Let $s'=s_2\cdots s_{|s|}\in \{0,1\}^{\leq k-1}$.
    By the induction hypothesis, if $|s|=k$, then $N_{G'}(u^{s'}_0)=\{v^{q'}_0\colon s'\preccurlyeq q'\}$, and if $|s|\leq k-1$, then $N_{G'}(u^{s'}_{k-1-|s'|})=\{x^{s'}_{k-1-|s'|}\}\cup \{v^{q'}_0\colon \text{ for some }i\in [|s'|], s'_i=0,q'_i=1,\text{ and }s'_j=q'_j\text{ for all }j<i \}$.
    By the definition of $\obs(G,k)$, if $s_1=0$, then
    \begin{align*}
        N_G(u^s_{k-|s|})&=\{v^{s_1q'}_{0}\colon v^{q'}_{0}\in N_{G'}(u^{s'}_{k-1-|s'|})\}\cup \{x^{s_1q'}_{k-1-|q'|}\colon x^{q'}_{k-1-|q'|}\in N_{G'}(u^{s'}_{k-1-|s'|})\}\\
        &\quad \cup \{v^{1q'}_{0}\colon q'\in \{0,1\}^{k-1}\},
    \end{align*}
    and if $s_1=1$, then
    \[N_G(u^s_{k-|s|})= \{v^{s_1q'}_{0}\colon v^{q'}_{0}\in N_{G'}(u^{s'}_{k-1-|s'|})\}\cup \{x^{s_1q'}_{k-1-|q'|}\colon x^{q'}_{k-1-|q'|}\in N_{G'}(u^{s'}_{k-1-|s'|})\}.\]
    Now the conclusion for $N_G(u^s_{k-|s|})$ follows easily.

    Next, by the induction hypothesis, if $|s|=k$, then $N_{G'}(v^{s'}_0)=\{u^{q'}_{k-1-|q'|}\colon s'=q'\text{ or for some }i\in [|q'|],s'_i=1,q'_i=0,\text{ and }s'_j=q'_j\text{ for all }j<i\}$.
    Again by the definition of $\obs(G,k)$, if $s_1=0$, then
    \[
     N_G(v^s_{0})=\{u^{s_1q'}_{k-1-|q'|}\colon u^{q'}_{k-1-|q'|}\in N_{G'}(v^{s'}_0)\}
    \]
    and if $s_1=1$, then
    \[
     N_G(v^s_{0})=\{u^{s_1q'}_{k-1-|q'|}\colon u^{q'}_{k-1-|q'|}\in N_{G'}(v^{s'}_0)\}\cup \{u^{0q'}_{k-1-|q'|}\colon q'\in \{0,1\}^{\leq k-1}\}.
    \]
    The conclusion for $N_G(v^s_0)$ follows easily.

    By symmetry, the above argument can be modified to prove the result for $N_G(w^s_{0})$ and $N_{G}(x^s_{k-|s|})$.
\end{proof}

\begin{proposition}\label{prop:Gpivotgraph}
    Let $k\geq 1$ and $G=\obs(G,3k)$.
    Let $Z_k=\bigcup_{s\in \{0,1\}^{3k}}\{u^s_0,v^s_0,w^s_0,x^s_0\}$ and let
    \[H_k=(G\wedge Z_k)[U_{3k}\cup X_{3k}].\]
    Then the following hold:
    \begin{enumerate}[label=(\roman*)]
        \item\label{item:1G} For each $s\in \{0,1\}^{3k}$, let $i=\max(\{j\colon s_j=1\}\cup \{0\})$.
        Then we have
            \begin{align*}
                N_{H_k}(u^s_0)=\{ u^{q}_{3k-|q|}\colon& |q|\leq 3k-1, i\geq 1, \text{ and for each } j\in [|q|], q_j=s_j \text{ if }j<i,\\& q_i=0\text{ if }j=i,\text{ and }q_{j}=1\text{ if }j>i \}.
            \end{align*}
        \item\label{item:2G} For each $s\in \{0,1\}^{3k}$, let $i=\max(\{j\colon s_j=0\}\cup \{0\})$.
        Then we have
            \begin{align*}
                N_{H_k}(x^s_0)=\{ x^{q}_{3k-|q|}\colon& |q|\leq 3k-1, i\geq 1, \text{ and for each } j\in [|q|], q_{j}=s_{j} \text{ if }j<i,\\
                &q_{i}=1\text{ if }j=i, \text{ and }q_{j}=0\text{ if }j>i \}.
            \end{align*}
        \item\label{item:3G} For each $q\in \{0,1\}^{\leq 3k-1}$, let $i=\max(\{j\colon q_j=0\}\cup \{0\})$.
        Let $q^+\in \{0,1\}^{3k}$ be a word such that for each $j\in[3k]$, $q^+_j=q_j$ if $j<i$, $q^+_j=1$ if $j=i$, and $q^+_j=0$ if $j>i$.
        Then we have 
        \[N_{H_k}(u^{q}_{3k-|q|})=\begin{cases}\{u^{q^+}_0, x^{q}_{3k-|q|}\}&\text{ if }q\neq 1^{|q|} \\ \{ x^{q}_{3k-|q|} \} &\text{ if }q=1^{|q|}.\end{cases}\]
        \item\label{item:4G} For each $q\in \{0,1\}^{\leq 3k-1}$, let $i=\max(\{j\colon q_j=1\}\cup \{0\})$.
        Let $q^-\in \{0,1\}^{3k}$ be a word such that for each $j\in[3k]$, $q^-_j=q_j$ if $j<i$, $q^-_j=0$ if $j=i$, and $q^-_j=1$ if $j>i$.
        Then we have 
        \[N_{H_k}(x^{q}_{3k-|q|})=\begin{cases}\{u^{q}_{3k-|q|},x^{q^-}_0\}&\text{ if }q\neq0^{|q|}\\\{u^q_{3k-|q|}\}&\text{ if }q=0^{|q|}.\end{cases}\]
        \item\label{item:5G} $H_k$ protects $\sub(G,3k)$.
    \end{enumerate}
\end{proposition}
\begin{proof}
    We apply \zcref{lem:twohalfpivot} with $\lambda=\mu=0$.
    By \zcref{lem:twohalfpivot}(i), $Z_k\cap (U_{3k}\cup X_{3k})$ is an independent set in $H_k$.
    Then by \zcref{lem:twohalfpivot}(iii) and \zcref{lem:nbdG}, if $s=0^{3k}$, then $N_{H_k}(u^s_0)=N_{G}(v_0^{s})\setminus Z_k=\emptyset$.

    Now let $s\in \{0,1\}^{3k}\setminus \{0^{3k}\}$ and let $i^*=\max\{j\colon s_j=1\}$.
    We claim that
    \begin{align*}
         N_{H_k}(u^s_0)&=\{ u^{q}_{3k-|q|}\colon |q|\leq 3k-1, i^*\geq 1, \text{ and for each } j\in [|q|], q_j=s_j \text{ if }j<i^*,\\
         &\qquad \qquad \quad q_j=0\text{ if }j=i^*,\text{ and }q_{j}=1\text{ if }j>i^* \}.
    \end{align*}
  
    Then by \zcref{lem:twohalfpivot}(iii), $N_{H_k}(u^s_0)= \big(N_{G}(v^{S^-(s)}_0)\setminus Z_k\big)\triangle \big(N_{G}(v^{s}_0)\setminus Z_k\big)$.
    Note that by \zcref{lem:nbdG}, $\big(N_{G}(v^{S^-(s)}_0)\setminus Z_k\big)\subseteq \big(N_{G}(v^{s}_0)\setminus Z_k\big)$.

    Suppose that $u^{q}_{3k-|q|}\in \big(N_{G}(v^{s}_0)\setminus Z_k\big)\setminus \big( N_{G}(v^{S^-(s)}_0)\setminus Z_k \big)$.
    Then $|q|\leq 3k-1$ because $u^{q}_{3k-|q|}\notin Z_k$, and by \zcref{lem:nbdG}, there is some $i\in [|q|]$ such that $s_i=1$, $q_i=0$, and $s_j=q_j$ for all $j<i$.
    Now suppose that there is some $i'\in [3k]$ such that $i'>i$ and $s_{i'}=1$.
    Then $S^-(s)_i=1$, $q_i=0$, and $S^-(s)_j=q_j$ for all $j<i$, so $u^{q}_{3k-|q|}\in N_{G}(v^{S^-(s)}_0)\setminus Z_k$, which contradicts the assumption that $u^q_{3k-|q|}\in \big(N_{G}(v^{s}_0)\setminus Z_k\big)\setminus \big( N_{G}(v^{S^-(s)}_0)\setminus Z_k \big)$.
    Hence $i=\max\{j\colon s_j=1\}$ and $S^-(s)_j=1$ for all $j>i$.
    Suppose that there is some $i''\in [|q|]$ such that $i''>i$ and $q_{i''}=0$.
    Let $\ell$ be minimum among such $i''$.
    Then $S^-(s)_\ell=1$, $q_\ell=0$, and $S^-(s)_j=q_j$ for all $j<\ell$, so $u^{q}_{3k-|q|}\in N_{G}(v^{S^-(s)}_0)\setminus Z_k$, which contradicts the assumption that $u^q_{3k-|q|}\in \big(N_{G}(v^{s}_0)\setminus Z_k\big)\setminus \big( N_{G}(v^{S^-(s)}_0)\setminus Z_k \big)$.
    Thus $q_j=1$ for each $j\in [|q|]$ such that $j>i$.

    On the other hand, let $a=u^{q}_{3k-|q|}$ for some $q$ such that $|q|\leq 3k-1$ and for each $j\in [|q|]$, $q_j=s_j$ if $j<i^*$, $q_{i^*}=0$ if $j=i^*$, and $q_j=1$ if $j>i^*$.
    Then by \zcref{lem:nbdG}, $a\in N_G(v^s_0)\setminus Z_k$ and $a\notin N_G(v^{S^-(s)}_0)\setminus Z_k$.
    
    By symmetry, we deduce the result for $N_{H_k}(x^s_0)$ for each $s\in \{0,1\}^{3k}$.
    
    \medskip
    To prove \ref{item:3G} and \ref{item:4G}, it is enough to show that two vertices $a,b\in \bigcup_{q\in \{0,1\}^{\leq 3k-1}}\{u^{q}_{3k-|q|},x^{q}_{3k-|q|}\}$ are adjacent if and only if $\{a,b\}=\{u^{q}_{3k-|q|},x^{q}_{3k-|q|}\}$ for some $q\in \{0,1\}^{\leq 3k-1}$.

    First, if $a=u^{q}_{3k-|q|}$ and $b=u^{q'}_{3k-|q'|}$ for some distinct $q,q'\in \{0,1\}^{\leq 3k-1}$, then by \zcref{lem:nbdG},~$a$ and $b$ are non-adjacent in $G$ and $N_G((U_{3k}\cup W_{3k})\cap Z_k)\cap \{a,b\}=\emptyset$.
    Hence by \zcref{lem:twohalfpivot}(v),~$a$ and $b$ are non-adjacent in $H_k$.
    Similarly, if $a=x^{q}_{3k-|q|}$ and $b=x^{q'}_{3k-|q'|}$ for some distinct $q,q'\in \{0,1\}^{\leq 3k-1}$, then $a$ and $b$ are non-adjacent in $H_k$.

    Suppose that $a=u^{q}_{3k-|q|}$ and $b=x^{q'}_{3k-|q'|}$ for some $q,q'\in \{0,1\}^{\leq 3k-1}$.
    Then by \zcref{lem:nbdG},~$a$ and $b$ are adjacent if and only if $q=q'$.
    Since $N_G(a)\cap Z_k\subseteq V_{3k}$ and $N_G(b)\cap Z_k\subseteq W_{3k}$, by \zcref{lem:twohalfpivot}(v), the adjacency between $a$ and $b$ in $H_k$ is the same as in $G$.

    Lastly, \ref{item:5G} follows from \ref{item:3G} and \ref{item:4G}.
    This completes the proof.
\end{proof}

\begin{proposition}\label{prop:tree_in_G}
    For each integer $k\geq 1$, $\obs(G,3k)$ has a pivot-minor isomorphic to a subdivision of $\mathsf{Bin}_{k-1}$ protecting $\sub(G,3k)$.
\end{proposition}
\begin{proof}
    Let $H_{k}$ be the same as in \zcref{prop:Gpivotgraph}.
    Then $\obs(G,3k)$ has a pivot-minor isomorphic to $H_k$ protecting $\sub(G,3k)$.
    We will show that $H_k$ contains an induced subdivision of $\bin_{k-1}$.

    We claim that there is a set $Y_k\subseteq V(H_k)$ such that
    \begin{enumerate}
        \item $H_k[Y_k]$ is isomorphic to a subdivision of $\bin_{k-1}$ rooted at $x^{001^{3k-2}}_0$,
        \item All vertices in $Y_k\setminus Z_k$ have degree $2$ in $H_k[Y_k]$, and 
        \item $Y_k\subseteq \{ u^{01s}_{3k-2-|s|}\colon s\in \{0,1\}^{\leq 3k-2}\}\cup \{x^{01s}_{3k-2-|s|}\colon s\in \{0,1\}^{\leq 3k-2}\}\cup \{ u^{10^{3k-1}}_0,x^{001^{3k-2}}_0 \}$.
    \end{enumerate}

    We use induction on $k$.
    If $k=1$, then $Y_1=\{x^{001}_0\}$ satisfies the statement.
    Now suppose that $k\geq 2$.
    For $i\in \{0,1\}$, let $\phi_i:Y_{k-1}\rightarrow V(H_k)$ be a function defined by
    \[
     \phi_i(a)=\begin{cases}
     u^{01i10s}_{3k-5-|s|} &\text{ if }a=u^{01s}_{3k-5-|s|}\text{ for some }s\in \{0,1\}^{\leq 3k-5},\\
     x^{01i10s}_{3k-5-|s|} &\text{ if }a=x^{01s}_{3k-5-|s|}\text{ for some }s\in \{0,1\}^{\leq 3k-5},\\
     u^{01i110^{3k-5}}_0 &\text{ if }a=u^{10^{3k-4}}_0,\\
     x^{01i01^{3k-4}}_0 &\text{ if }a=x^{001^{3k-5}}_0.
    \end{cases}
    \]
    Observe that $\phi_i$ is injective.

    \begin{claim}\label{claim:G}
        $N_{H_k}(\phi_i(a))=\phi_i(N_{H_{k-1}}(a))$ for each $a\in Y_{k-1}\setminus Z_{k-1}$.
    \end{claim}
    \begin{subproof}
    Let $a\in Y_{k-1}\setminus Z_{k-1}$.
    Suppose that $a=u^{01s}_{3k-5-|s|}$ for some $s\in \{0,1\}^{\leq 3k-6}$.
    Then $a$ has degree~$2$ in $H_{k-1}$ by \zcref{prop:Gpivotgraph}, $N_{H_{k-1}}(a)\subseteq Y_{k-1}$ by induction hypothesis, and $\phi_i(a)=u^{01i10s}_{3k-5-|s|}$.
    
    Let $q=01s$ and $p=01i10s$.
    Let $\ell=\max\{j:q_j=0\}$.
    Let $q^+\in\{0,1\}^{3k-3}$ be a word such that for each $j\in [3k-3]$, $q_j^+=q_j$ if $j<\ell$, $q_j^+=1$ if $j=\ell$, and $q_j^+=0$ if $j>\ell$.
    Then by \zcref{prop:Gpivotgraph}, $N_{H_{k-1}}(a)=\{u_0^{q^+},x^{01s}_{3k-5-|s|} \}$.
    
    If $s=1^{|s|}$, then $q^+=10^{3k-4}$.
    Hence $\phi_i(u_0^{q^+})=u_0^{01i110^{3k-5}}$.
Therefore, by \zcref{prop:Gpivotgraph}, $\phi_i(u^{q^+}_0)\in N_{H_k}(u^p_{3k-|p|})$.
    If $s\neq 1^{|s|}$, then $q^+=01s'$ for some $s'\in \{0,1\}^{3k-5}$ and $\phi_i(u_0^{q^+})=u_0^{01i10s'}$.
By \zcref{prop:Gpivotgraph}, we have $\phi_i(u^{q^+}_0)\in N_{H_k}(\phi_i(a))=N_{H_k}(u^p_{3k-|p|})$.
    This proves $\phi_i(u^{q^+}_0)\in N_{H_k}(u^p_{3k-|p|})=N_{H_k}(\phi_i(a))$.

Lastly, by \zcref{prop:Gpivotgraph}, $\phi_i(x^{01s}_{3k-5-|s|})=x^{01i10s}_{3k-5-|s|}\in N_{H_k}(\phi_i(a))$ and the degree of $\phi_i(a)$ is~$2$ in $H_k$, so we have $N_{H_k}(\phi_i(a))=\phi_i(N_{H_{k-1}}(a))$.
    Similarly, if $a=x^{01s}_{3k-5-|s|}$, we have $N_{H_k}(\phi_i(a))=\phi_i(N_{H_{k-1}}(a))$.
    This proves our claim.
    \end{subproof}

    Especially, \zcref{claim:G} implies that for each $a\in Y_{k-1}\setminus Z_{k-1}$, we have $N_{H_{k-1}}(a)\subseteq Y_{k-1}$, so $N_{H_k}(\phi_i(a))\subseteq \phi_i(Y_{k-1})$.
    As a consequence, $\phi_0(Y_{k-1}\setminus Z_{k-1})$ is anticomplete to $\phi_1(Y_{k-1})$ in $H_k$.
    Similarly, $\phi_1(Y_{k-1}\setminus Z_{k-1})$ is anticomplete to $\phi_0(Y_{k-1})$ in $H_k$.
    Moreover, $\phi_0(Y_{k-1}\cap Z_{k-1})\cup \phi_1(Y_{k-1}\cap Z_{k-1})$ is an independent set in $H_k$ by \zcref{prop:Gpivotgraph}.
    Therefore, $\phi_0(Y_{k-1})$ is anticomplete to $\phi_1(Y_{k-1})$ in $H_k$.

    Observe that $\phi_i$ maps the vertices in $U_{3k-3}\cap Z_{k-1}$, $U_{3k-3}\setminus Z_{k-1}$, $X_{3k-3}\cap Z_{k-1}$, and $X_{3k-3}\setminus Z_{k-1}$ to the vertices in $U_{3k}\cap Z_k$, $U_{3k}\setminus Z_k$, $X_{3k}\cap Z_k$, and $X_{3k}\setminus Z_k$, respectively.
    Since $Z_k\cap (U_{3k}\cup X_{3k})$ is an independent set in $H_k$, by \zcref{claim:G}, we deduce that $\phi_i$ is an isomorphism from $H_{k-1}[Y_{k-1}]$ to $H_k[\phi_i(Y_{k-1})]$.
    
    Lastly, by \zcref{prop:Gpivotgraph}, 
    \[P_k=x_0^{01001^{3k-4}} x_{3k-4}^{0101} u_{3k-4}^{0101} u_0^{0110^{3k-3}} u_{3k-3}^{010} x_{3k-3}^{010} x_0^{001^{3k-2}} x_{3k-2}^{01} u_{3k-2}^{01} u_0^{10^{3k-1}} u_{3k-4}^{0111} x_{3k-4}^{0111} x_0^{01101^{3k-4}}\]
    is an induced path in $H_k$.
    Moreover, the internal vertices of $P_k$ are not in $\phi_0(Y_{k-1})\cup \phi_1(Y_{k-1})$.
    Since $Z_k\cap (U_{3k}\cup X_{3k})$ is an independent set in $H_k$, the internal vertices of $P_k$ are anticomplete to $\phi_0(Y_{k-1})\cup \phi_1(Y_{k-1})\setminus \{x_0^{01001^{3k-4}}, x_0^{01101^{3k-4}}\}$ in $H_k$ by \zcref{claim:G}.

    Let $Y_k=\phi_0(Y_{k-1})\cup \phi_1(Y_{k-1})\cup V(P_k)$.
    Since $H_k[\phi_0(Y_{k-1})]$ and $H_k[\phi_1(Y_{k-1})]$ are isomorphic to a subdivision of $\bin_{k-2}$ rooted at $x_0^{01001^{3k-4}}$ and $x_0^{01101^{3k-4}}$, respectively, we deduce that $H_k[Y_k]$ is isomorphic to a subdivision of $\bin_{k-1}$ rooted at $x_0^{001^{3k-2}}$.
    Therefore, $Y_k$ satisfies the desired conditions.
\end{proof}

\subsection{$\obs(\overline{G},k)$}
We use the same labeling of $\obs(\overline{G},k)$ given as in the definition of $\obs(\overline{G},k)$.
To use \zcref{lem:twohalfpivot}, we list the neighborhood of each vertex of $\obs(\overline{G},k)$.

\begin{lemma}\label{lem:nbdGG}
    Let $k\geq 0$ and $G=\obs(\overline{G},k)$.
    For each $s\in \{0,1\}^k$, we have
    \begin{align*}
        N_G(u^s_0)&=\{v^q_0\colon s\preccurlyeq q\},\\
        N_G(v^s_0)&=\{u^q_{k-|q|}\colon s=q\text{ or for some }i\in [|q|], s_i=1,q_i=0,\text{ and }s_j=q_j\text{ for all }j<i\}\\
        &\quad \cup \{ w^q_0\colon s\preccurlyeq q \},\\
        N_G(w^s_0)&=\{v^q_0\colon s\succcurlyeq q\}\\
        &\quad \cup \{x^q_{k-|q|}\colon s=q\text{ or for some }i\in [|q|], s_i=0,q_i=1,\text{ and }s_j=q_j\text{ for all }j<i\},\text{ and}\\
        N_G(x^s_0)&=\{w^q_0\colon s\succcurlyeq q\}.
    \end{align*}
    Also, for each $s\in \{0,1\}^{\leq k-1}$,
    \begin{align*}
        N_G(u^s_{k-|s|})&=\{x^s_{k-|s|}\}\cup \{v^q_0\colon \text{ for some }i\in [|s|], s_i=0,q_i=1,\text{ and }s_j=q_j\text{ for all }j<i \}\text{ and }\\
        N_G(x^s_{k-|s|})&=\{u^s_{k-|s|}\}\cup \{w^q_0\colon \text{ for some }i\in [|s|], s_i=1,q_i=0,\text{ and }s_j=q_j\text{ for all }j<i \}.
    \end{align*}
    Thus, for $s,s'\in \{0,1\}^k$ with $s\prec s'$, we have $N_G(u^s_0)\supseteq N_G(u^{s'}_0)$.
\end{lemma}
\begin{proof}
    We proceed by induction on $k$.
    If $k=0$, then the statement is trivial.
    Now suppose that $k\geq 1$ and let $G'=\obs(\overline{G},k-1)$.
    Let $s\in \{0,1\}^{\leq k}$.
    If $s=\varepsilon$, then it is easy to check the statement holds, so suppose that $|s|\geq1$.
    Let $s'=s_2\cdots s_{|s|}\in \{0,1\}^{\leq k-1}$.
    By the induction hypothesis, if $|s|=k$, then $N_{G'}(u^{s'}_0)=\{v^{q'}_0\colon s'\preccurlyeq q'\}$, and if $|s|\leq k-1$, then $N_{G'}(u^{s'}_{k-1-|s'|})=\{x^{s'}_{k-1-|s'|}\}\cup \{v^{q'}_0\colon \text{ for some }i\in [|s'|], s'_i=0,q'_i=1,\text{ and }s'_j=q'_j\text{ for all }j<i \}$.
    By the definition of $\obs(\overline{G},k)$, if $s_1=0$, then
    \begin{align*}
        N_G(u^s_{k-|s|})&=\{v^{s_1q'}_{0}\colon v^{q'}_{0}\in N_{G'}(u^{s'}_{k-1-|s'|})\}\cup \{x^{s_1q'}_{k-1-|q'|}\colon x^{q'}_{k-1-|q'|}\in N_{G'}(u^{s'}_{k-1-|s'|})\}\\
        &\quad \cup \{v^{1q'}_{0}\colon q'\in \{0,1\}^{k-1}\},
    \end{align*}
    and if $s_1=1$, then
    \[N_G(u^s_{k-|s|})= \{v^{s_1q'}_{0}\colon v^{q'}_{0}\in N_{G'}(u^{s'}_{k-1-|s'|})\}\cup \{x^{s_1q'}_{k-1-|q'|}\colon x^{q'}_{k-1-|q'|}\in N_{G'}(u^{s'}_{k-1-|s'|})\}.\]
    Now the conclusion for $N_G(u^s_{k-|s|})$ follows easily.

    Next, by the induction hypothesis, if $|s|=k$, then $N_{G'}(v^{s'}_0)=\{u^{q'}_{k-1-|q'|}\colon s'=q'\text{ or for some }i\in [|q'|],s'_i=1,q'_i=0,\text{ and }s'_j=q'_j\text{ for all }j<i\}\cup \{w^{q'}_0\colon s'\preccurlyeq q'\}$.
    Again by the definition of $\obs(\overline{G},k)$, if $s_1=0$, then
    \begin{align*}
        N_G(v^s_{0})&=\{u^{s_1q'}_{k-1-|q'|}\colon u^{q'}_{k-1-|q'|}\in N_{G'}(v^{s'}_0)\}\\
        &\quad\cup \{ w^{s_1q'}_0\colon w^{q'}_0\in N_{G'}(v^{s'}_0) \}\cup \{  w^{1q'}_0\colon q'\in \{0,1\}^{k-1} \},
    \end{align*}
    and if $s_1=1$, then
    \begin{align*}
        N_G(v^s_{0})&=\{u^{s_1q'}_{k-1-|q'|}\colon u^{q'}_{k-1-|q'|}\in N_{G'}(v^{s'}_0)\}\cup \{u^{0q'}_{k-1-|q'|}\colon q'\in \{0,1\}^{\leq k-1}\}\\
        &\quad \cup \{w^{s_1q'}_0\colon w^{q'}_0\in N_{G'}(v^{s'}_0)\}.
    \end{align*}
    Now the conclusion for $N_G(v^s_{0})$ follows.

    By symmetry, the above argument can be modified to prove the results for $N_G(w^s_{0})$ and $N_{G}(x^s_{k-|s|})$.
    This is because swapping $0$ and $1$ from each superscript and mapping $u,v,w,x$ to $x,w,v,u$, respectively, is an automorphism.
\end{proof}

\begin{proposition}\label{prop:GGpivotgraph}
    Let $k\geq 1$ and $G=\obs(\overline{G},3k)$.
    Let $Z_k=\bigcup_{s\in \{0,1\}^{3k}}\{u^s_0,v^s_0,w^s_0,x^s_0\}$ and let
    \[H_k=(G\wedge Z_k)[U_{3k}\cup X_{3k}\setminus \{u_0^{0^{3k}},x_0^{1^{3k}}\}].\]
    Then the following hold:
    \begin{enumerate}[label=(\roman*)]
        \item\label{item:1GG} For each $s\in \{0,1\}^{3k}\setminus \{0^{3k}\}$, let $i=\max\{j\colon s_j=1\}$.
        Then we have
            \begin{align*}
                N_{H_k}(u^s_0)\setminus X_{3k}&=\{ u^{q}_{3k-|q|}\colon |q|\leq 3k-1, \text{ and for each } j\in [|q|], q_j=s_j \text{ if }j<i,\\&\qquad \qquad \quad q_i=0\text{ if }j=i,\text{ and }q_{j}=1\text{ if }j>i \}\text{ and }\\
                N_{H_k}(u^s_0)\cap X_{3k}&=\begin{cases}
                \{x^{S^-(s)}_0\} &\text{ if } s=0^{3k-1}1\\
                \{x^{S^-(s)}_0, x^{S^-(S^-(s))}_0\} &\text{ if } s\neq 0^{3k-1}1.
                \end{cases}
            \end{align*}
        \item\label{item:2GG} For each $s\in \{0,1\}^{3k}\setminus \{1^{3k}\}$, let $i=\max\{j\colon s_j=0\}$.
        Then we have
            \begin{align*}
                N_{H_k}(x^s_0)\setminus U_{3k}&=\{ x^{q}_{3k-|q|}\colon |q|\leq 3k-1, \text{ and for each } j\in [|q|], q_{j}=s_{j} \text{ if }j<i,\\
                &\qquad \qquad \quad q_{i}=1\text{ if }j=i, \text{ and }q_{j}=0\text{ if }j>i \}\text{ and }\\
                N_{H_k}(x^s_0)\cap U_{3k}&=\begin{cases}
                \{u^{S(s)}_0\} &\text{ if } s=1^{3k-1}0\\
                \{u^{S(s)}_0, u^{S(S(s))}_0\} &\text{ if } s\neq 1^{3k-1}0.
                \end{cases}
            \end{align*}
        \item\label{item:3GG} For each $q\in \{0,1\}^{\leq 3k-1}$, let $i=\max(\{j\colon q_j=0\}\cup \{0\})$.
        Let $q^+\in \{0,1\}^{3k}$ be a word such that for each $j\in[3k]$, $q^+_j=q_j$ if $j<i$, $q^+_j=1$ if $j=i$, and $q^+_j=0$ if $j>i$.
        Then we have 
        \[N_{H_k}(u^{q}_{3k-|q|})=\begin{cases}\{u^{q^+}_0, x^{q}_{3k-|q|}\}&\text{ if }q\neq 1^{|q|} \\ \{ x^{q}_{3k-|q|} \} &\text{ if }q=1^{|q|}.\end{cases}\]
        \item\label{item:4GG} For each $q\in \{0,1\}^{\leq 3k-1}$, let $i=\max(\{j\colon q_j=1\}\cup \{0\})$.
        Let $q^-\in \{0,1\}^{3k}$ be a word such that for each $j\in[3k]$, $q^-_j=q_j$ if $j<i$, $q^-_j=0$ if $j=i$, and $q^-_j=1$ if $j>i$.
        Then we have 
        \[N_{H_k}(x^{q}_{3k-|q|})=\begin{cases}\{u^{q}_{3k-|q|},x^{q^-}_0\}&\text{ if }q\neq0^{|q|}\\\{u^q_{3k-|q|}\}&\text{ if }q=0^{|q|}.\end{cases}\]
        \item\label{item:5GG} $H_k$ protects $\sub(\overline{G},3k)$.
    \end{enumerate}
\end{proposition}
\begin{proof}
    We apply \zcref{lem:twohalfpivot} with $\lambda=1$ and $\mu=0$.
    By \zcref{lem:twohalfpivot}(i), $Z_k\cap (U_{3k}\cup X_{3k}\setminus \{ u_0^{0^{3k}},x_0^{1^{3k}} \})$ is an induced path $u_0^{0^{3k-1}1}x_0^{0^{3k}}u_0^{0^{3k-2}10}x_0^{0^{3k-1}1}\cdots u_0^{1^{3k}} x_0^{1^{3k-1}0}$.
    
    Let $s\in \{0,1\}^{3k}\setminus \{0^{3k}\}$.
    Then if $ s=0^{3k-1}1$, then $N_{H_k}(u^s_0)\cap X_{3k}=\{x^{S^-(s)}_0\}$ and if $s\neq 0^{3k-1}1$, then $N_{H_k}(u^s_0)\cap X_{3k}=\{x^{S^-(s)}_0, x^{S^-(S^-(s))}_0\}$.
    Let $i^*=\max\{j\colon s_j=1\}$.
    We claim that
    \begin{align*}
         N_{H_k}(u^s_0)\setminus Z_k&=\{ u^{q}_{3k-|q|}\colon |q|\leq 3k-1 \text{ and for each } j\in [|q|], q_j=s_j \text{ if }j<i^*,\\
         &\qquad \qquad \quad q_j=0\text{ if }j=i^*,\text{ and }q_{j}=1\text{ if }j>i^* \}.
    \end{align*}
  
    By \zcref{lem:twohalfpivot}(iii), $N_{H_k}(u^s_0)\setminus Z_k= \big(N_{G}(v^{S^-(s)}_0)\setminus Z_k\big)\triangle \big(N_{G}(v^{s}_0)\setminus Z_k\big)\cap V(H_k)$.
    Note that by \zcref{lem:nbdGG}, $N_{G}(v^{S^-(s)}_0)\setminus Z_k\subseteq U_{3k}$, $N_{G}(v^{s}_0)\setminus Z_k\subseteq U_{3k}$, and $N_{G}(v^{S^-(s)}_0)\cap U_{3k}\subseteq N_{G}(v^{s}_0)\cap U_{3k}$.

    Suppose that $u^{q}_{3k-|q|}\in \big(N_{G}(v^{s}_0)\setminus Z_k\big)\setminus \big( N_{G}(v^{S^-(s)}_0)\setminus Z_k \big)$.
    Then $|q|\leq 3k-1$ because $u^{q}_{3k-|q|}\notin Z_k$, and by \zcref{lem:nbdGG}, there is some $i\in [|q|]$ such that $s_i=1$, $q_i=0$, and $s_j=q_j$ for all $j<i$.
    Now suppose that there is some $i'\in [3k]$ such that $i'>i$ and $s_{i'}=1$.
    Then $S^-(s)_i=1$, $q_i=0$, and $S^-(s)_j=q_j$ for all $j<i$, so $u^{q}_{3k-|q|}\in N_{G}(v^{S^-(s)}_0)\setminus Z_k$, which contradicts the assumption that $u^q_{3k-|q|}\in \big(N_{G}(v^{s}_0)\setminus Z_k\big)\setminus \big( N_{G}(v^{S^-(s)}_0)\setminus Z_k \big)$.
    Hence $i=\max\{j\colon s_j=1\}$ and $S^-(s)_j=1$ for all $j>i$.
    Suppose that there is some $i''\in [|q|]$ such that $i''>i$ and $q_{i''}=0$.
    Let $\ell$ be minimum among such $i''$.
    Then $S^-(s)_\ell=1$, $q_\ell=0$, and $S^-(s)_j=q_j$ for all $j<\ell$, so $u^{q}_{3k-|q|}\in N_{G}(v^{S^-(s)}_0)\setminus Z_k$, which contradicts the assumption that $u^q_{3k-|q|}\in \big(N_{G}(v^{s}_0)\setminus Z_k\big)\setminus \big( N_{G}(v^{S^-(s)}_0)\setminus Z_k \big)$.
    Thus $q_j=1$ for each $j\in [|q|]$ with $j>i$.

    On the other hand, let $a=u^{q}_{3k-|q|}$ for some $q$ with $|q|\leq 3k-1$ and for each $j\in [|q|]$, $q_j=s_j$ if $j<i^*$, $q_{i^*}=0$ if $j=i^*$, and $q_j=1$ if $j>i^*$.
    Then by \zcref{lem:nbdGG}, $a\in N_G(v^s_0)\setminus Z_k$ and $a\notin N_G(v^{S^-(s)}_0)\setminus Z_k$.
    This proves the claim.
    
    By symmetry, we also deduce the result for $N_{H_k}(x^s_0)$ for each $s\in \{0,1\}^{3k}\setminus \{1^{3k}\}$.
    
    \medskip
    To prove \ref{item:3GG} and \ref{item:4GG}, it is enough to show that two vertices $a,b\in \bigcup_{q\in \{0,1\}^{\leq 3k-1}}\{u^{q}_{3k-|q|},x^{q}_{3k-|q|}\}$ are adjacent in $H_k$ if and only if $\{a,b\}=\{u^{q}_{3k-|q|},x^{q}_{3k-|q|}\}$ for some $q\in \{0,1\}^{\leq 3k-1}$.

    First, if $a=u^{q}_{3k-|q|}$ and $b=u^{q'}_{3k-|q'|}$ for some distinct $q,q'\in \{0,1\}^{\leq 3k-1}$, then by \zcref{lem:nbdGG},~$a$ and $b$ are non-adjacent in $G$ and $N_G((U_{3k}\cup W_{3k})\cap Z_k)\cap \{a,b\}=\emptyset$.
    Hence by \zcref{lem:twohalfpivot}(v),~$a$ and $b$ are non-adjacent in $H_k$.
    Similarly, if $a=x^{q}_{3k-|q|}$ and $b=x^{q'}_{3k-|q'|}$ for some distinct $q,q'\in \{0,1\}^{\leq 3k-1}$, then $a$ and $b$ are non-adjacent in $H_k$.

    Suppose that $a=u^{q}_{3k-|q|}$ and $b=x^{q'}_{3k-|q'|}$ for some $q,q'\in \{0,1\}^{\leq 3k-1}$.
    Then by \zcref{lem:nbdGG},~$a$ and $b$ are adjacent if and only if $q=q'$.
    Since $N_G(a)\cap Z_k\subseteq V_{3k}$ and $N_G(b)\cap Z_k\subseteq W_{3k}$, by \zcref{lem:twohalfpivot}(v), the adjacency between $a$ and $b$ in $H_k$ is the same as in $G$.

    Lastly, \ref{item:5GG} follows from \ref{item:3GG} and \ref{item:4GG}.
    This completes the proof.
\end{proof}

\begin{proposition}\label{prop:tree_in_GG}
    For each integer $k\geq 1$, $\obs(\overline{G},3k)$ has a pivot-minor isomorphic to a subdivision of $\mathsf{Bin}_{k-1}$ protecting $\sub(\overline{G},3k)$.
\end{proposition}
\begin{proof}
    Let $H_{k}$ be the same as in \zcref{prop:GGpivotgraph}.
    Then $\obs(\overline{G},3k)$ has a pivot-minor isomorphic to $H_k$ protecting $\sub(\overline{G},3k)$.
    We will show that $H_k$ contains an induced subdivision of $\bin_{k-1}$.

    We claim that there is a set $Y_k\subseteq V(H_k)$ such that
    \begin{enumerate}
        \item $H_k[Y_k]$ is isomorphic to a subdivision of $\bin_{k-1}$ rooted at $x^{001^{3k-2}}_0$,
        \item All vertices in $Y_k\setminus Z_k$ have degree $2$ in $H_k[Y_k]$, and 
        \item $Y_k\subseteq \{ u^{01s}_{3k-2-|s|}\colon s\in \{0,1\}^{\leq 3k-2}\}\cup \{x^{01s}_{3k-2-|s|}\colon s\in \{0,1\}^{\leq 3k-2}\}\cup \{ u^{10^{3k-1}}_0,x^{001^{3k-2}}_0 \}$.
    \end{enumerate}

    We use induction on $k$.
    If $k=1$, then $Y_1=\{x^{001}_0\}$ satisfies the statement.
    Now suppose that $k\geq 2$.
    For $i\in \{0,1\}$, we define a function $\phi_i:Y_{k-1}\rightarrow V(H_k)$ as follows:
    \[
     \phi_i(a)=\begin{cases}
     u^{01i10s}_{3k-5-|s|} &\text{ if }a=u^{01s}_{3k-5-|s|}\text{ for some }s\in \{0,1\}^{\leq 3k-5},\\
     x^{01i10s}_{3k-5-|s|} &\text{ if }a=x^{01s}_{3k-5-|s|}\text{ for some }s\in \{0,1\}^{\leq 3k-5},\\
     u^{01i110^{3k-5}}_0 &\text{ if }a=u^{10^{3k-4}}_0,\\
     x^{01i01^{3k-4}}_0 &\text{ if }a=x^{001^{3k-5}}_0.
    \end{cases}
    \]
    Observe that $\phi_i$ is injective.

    \begin{claim}\label{claim:GG}
        $N_{H_k}(\phi_i(a))=\phi_i(N_{H_{k-1}}(a))$ for each $a\in Y_{k-1}\setminus Z_{k-1}$.
    \end{claim}
    \begin{subproof}
    Let $a\in Y_{k-1}\setminus Z_{k-1}$.
    Suppose that $a=u^{01s}_{3k-5-|s|}$ for some $s\in \{0,1\}^{\leq 3k-6}$.
    Then $a$ has degree~$2$ in $H_{k-1}$ by \zcref{prop:GGpivotgraph}, $N_{H_{k-1}}(a)\subseteq Y_{k-1}$ by induction hypothesis, and $\phi_i(a)=u^{01i10s}_{3k-5-|s|}$.
    
    Let $q=01s$ and $p=01i10s$.
    Let $\ell=\max\{j:q_j=0\}$.
    Let $q^+\in\{0,1\}^{3k-3}$ be a word such that for each $j\in [3k-3]$, $q_j^+=q_j$ if $j<\ell$, $q_j^+=1$ if $j=\ell$, and $q_j^+=0$ if $j>\ell$.
    Then by \zcref{prop:GGpivotgraph}(iii), $N_{H_{k-1}}(a)=\{u_0^{q^+},x^{01s}_{3k-5-|s|} \}$.
    
    If $s\neq 1^{|s|}$, then $q^+=01s'$ for some $s'\in \{0,1\}^{3k-5}$ and $\phi_i(u_0^{q^+})=u_0^{01i10s'}$.
By \zcref{prop:GGpivotgraph}, we have $\phi_i(u^{q^+}_0)\in N_{H_k}(\phi_i(a))=N_{H_k}(u^p_{3k-|p|})$.
    If $s=1^{|s|}$, then $q^+=10^{3k-4}$ and $\phi_i(u_0^{q^+})=u_0^{01i110^{3k-5}}$.
Then by \zcref{prop:GGpivotgraph}(iii), $\phi_i(u^{q^+}_0)\in N_{H_k}(u^p_{3k-|p|})$.
    This proves $\phi_i(u^{q^+}_0)\in N_{H_k}(u^p_{3k-|p|})=N_{H_k}(\phi_i(a))$.

Lastly, by \zcref{prop:GGpivotgraph}, $\phi_i(x^{01s}_{3k-5-|s|})=x^{01i10s}_{3k-5-|s|}\in N_{H_k}(\phi_i(a))$ and the degree of $\phi_i(a)$ is~$2$ in $H_k$, so we have $N_{H_k}(\phi_i(a))=\phi_i(N_{H_{k-1}}(a))$.
    Similarly, if $a=x^{01s}_{3k-5-|s|}$, we have $N_{H_k}(\phi_i(a))=\phi_i(N_{H_{k-1}}(a))$.
    This proves our claim.
    \end{subproof}

    Especially, \zcref{claim:GG} implies that for each $a\in Y_{k-1}\setminus Z_{k-1}$, we have $N_{H_{k-1}}(a)\subseteq Y_{k-1}$, so $N_{H_k}(\phi_i(a))\subseteq \phi_i(Y_{k-1})$.

    Observe that
    \begin{align*}
        \phi_i(Y_{k-1}\cap Z_{k-1})&\subseteq \{u^{01i10r}_0\colon r\in \{0,1\}^{3k-5}\}\cup \{x^{01i10r}_0\colon r\in \{0,1\}^{3k-5}\}\cup \{u_0^{01i110^{3k-5}},x_0^{01i01^{3k-4}}\}.
    \end{align*}
    Hence by \zcref{prop:GGpivotgraph}, $\phi_0(Y_{k-1}\cap Z_{k-1})$ is anticomplete to $\phi_1(Y_{k-1}\cap Z_{k-1})$ in $H_k$.
    Moreover, by \zcref{claim:GG}, $\phi_0(Y_{k-1}\setminus Z_{k-1})$ is anticomplete to $\phi_1(Y_{k-1})$ in $H_k$.
    Similarly, $\phi_1(Y_{k-1}\setminus Z_{k-1})$ is anticomplete to $\phi_0(Y_{k-1})$ in $H_k$.
    Therefore, $\phi_0(Y_{k-1})$ is anticomplete to $\phi_1(Y_{k-1})$ in $H_k$.

    \begin{claim}\label{claim:GGG}
        Let $a,b\in Y_{k-1}\cap Z_{k-1}$ be distinct vertices.
        Then $a$ and $b$ are adjacent in $H_{k-1}$ if and only if $\phi_i(a)$ and $\phi_i(b)$ are adjacent in $H_k$.
    \end{claim}
    \begin{subproof}
        Observe that $\phi_i(a),\phi_i(b)\in Y_k\cap Z_k$.

        First of all, we will show that for every $a=u^s_0\in Y_{k-1}\cap Z_{k-1}$, we have 
        \begin{equation}\label{eq}\phi_i(N_{H_{k-1}}(a)\cap Y_{k-1}\cap Z_{k-1})= N_{H_k}(\phi_i(a))\cap \phi_i(Y_{k-1})\cap Z_k.\end{equation}
        By \zcref{prop:GGpivotgraph}(i), $N_{H_{k-1}}(a)\cap Z_{k-1}=\{ x^{S^-(s)}_0,x_0^{S^-(S^-(s))}\}$, so we have the following:
        \begin{itemize}
            \item If $s=010^{3k-5}$, then $ x^{S^-(s)}_0, x^{S^-(S^-(s))}_0\notin Y_{k-1}$.
            Note that $\phi_i(a)=u_0^{01i10^{3k-4}}$ and no element of $N_{H_k}(\phi_i(a))\cap Z_{k}=\{x^{01i01^{3k-4}}_0,x_0^{01i01^{3k-5}0}\}$ is in the image of $\phi_i$.
            \item If $s=010^{3k-6}1$, then $\phi_i(a)=u^{01i100^{3k-6}1}_0$ and $N_{H_k}(\phi_i(a))\cap Z_{k}=\{x^{01i10^{3k-4}}_0, x^{01i01^{3k-4}}_0\}$.
            Note that $x^{S^-(S^-(s))}_0\notin Y_{k-1}$, if $x^{S^-(s)}_0\in Y_{k-1}$, then $\phi_i(x^{S^-(s)}_0)=x^{01i10^{3k-4}}_0$, and $x^{01i01^{3k-4}}_0$ is not in the image of $\phi_i$.
            \item If $s=01r$ for some $r\in \{0,1\}^{3k-5}\setminus \{0^{3k-5},0^{3k-6}1\}$, then $\phi_i(a)=u^{01i10r}_0$ and $N_{H_k}(\phi_i(a))\cap Z_{k}=\{x^{01i10S^{-}(r)}_0, x^{01i10S^-(S^-(r))}_0\}$.
            Note that if $x_0^{01S^-(r)}\in Y_{k-1}$, then $\phi_i(x_0^{01S^-(r)})= x^{01i10S^{-}(r)}_0$, and if $x_0^{01S^-(S^-(r))}\in Y_{k-1}$, then $\phi_i(x_0^{01S^-(S^-(r))})=x^{01i10S^-(S^{-}(r))}_0$.
            \item If $s=10^{3k-4}$, then $\phi_i(a)=u^{01i110^{3k-5}}_0$ and $N_{H_k}(\phi_i(a))\cap Z_{k}=\{x^{01i101^{3k-5}}_0, x^{01i101^{3k-6}0}_0\}$. Note that if $x_0^{01^{3k-4}}\in Y_{k-1}$, then $\phi_i(x_0^{01^{3k-4}})=x^{01i101^{3k-5}}_0$, and if $x_0^{01^{3k-5}0}\in Y_{k-1}$, then $\phi_i(x_0^{01^{3k-5}0})= x_0^{01i101^{3k-6}0}$.
        \end{itemize}
        In all cases, we have $\phi_i(N_{H_{k-1}}(a)\cap Y_{k-1}\cap Z_{k-1})= N_{H_k}(\phi_i(a))\cap \phi_i(Y_{k-1})\cap Z_k$.

        Now suppose that $a$ and $b$ are adjacent in $H_{k-1}$.
        By \zcref{prop:GGpivotgraph}, without loss of generality, we may assume that $a=u^s_0$ for some $s\in \{0,1\}^{3k-3}\setminus \{0^{3k-3},0^{3k-4}1\}$.
        Then by (\ref{eq}), if $a$ and $b$ are adjacent in $H_{k-1}$, then $\phi_i(a)$ and $\phi_i(b)$ are adjacent in $H_k$.

        Conversely, suppose that $\phi_i(a)$ and $\phi_i(b)$ are adjacent in $H_{k}$.
        Since both $\phi_i(a)$ and $\phi_i(b)$ are indexed by length-$3k$ words, by \zcref{prop:GGpivotgraph}, without loss of generality, we may assume that $\phi_i(a)\in U_{3k}$ and $\phi_i(b)\in X_{3k}$, which implies $a\in Y_{k-1}\cap U_{3k-3}$ and $b\in Y_{k-1}\cap X_{3k-3}$.
        Hence we may assume that $a=u^s_0$ for some $s\in \{0,1\}^{3k-3}\setminus \{0^{3k-3},0^{3k-4}1\}$.
        Then by (\ref{eq}), $a$ and $b$ are adjacent in $H_{k-1}$.
    \end{subproof}
    
    Observe that $\phi_i$ maps vertices in $U_{3k-3}\cap Z_{k-1}$, $U_{3k-3}\setminus Z_{k-1}$, $X_{3k-3}\cap Z_{k-1}$, and $X_{3k-3}\setminus Z_{k-1}$ to vertices in $U_{3k}\cap Z_k$, $U_{3k}\setminus Z_k$, $X_{3k}\cap Z_k$, and $X_{3k}\setminus Z_k$, respectively.
    By \zcref{claim:GG,claim:GGG}, we deduce that $\phi_i$ is an isomorphism from $H_{k-1}[Y_{k-1}]$ to $H_k[\phi_i(Y_{k-1})]$.
    
    Lastly, by \zcref{prop:GGpivotgraph}, 
    \[P_k=x_0^{01001^{3k-4}} x_{3k-4}^{0101} u_{3k-4}^{0101} u_0^{0110^{3k-3}} u_{3k-3}^{010} x_{3k-3}^{010} x_0^{001^{3k-2}} x_{3k-2}^{01} u_{3k-2}^{01} u_0^{10^{3k-1}} u_{3k-4}^{0111} x_{3k-4}^{0111} x_0^{01101^{3k-4}}\]
    is an induced path in $H_k$.
    Moreover, the set of internal vertices of $P_k$ is disjoint with, and anticomplete to, $\phi_0(Y_{k-1})\cup \phi_1(Y_{k-1})\setminus \{x_0^{01001^{3k-4}}, x_0^{01101^{3k-4}}\}$ in $H_k$ by \zcref{claim:GG,claim:GGG}.

    Let $Y_k=\phi_0(Y_{k-1})\cup \phi_1(Y_{k-1})\cup V(P_k)$.
    Since $H_k[\phi_0(Y_{k-1})]$ and $H_k[\phi_1(Y_{k-1})]$ are isomorphic to a subdivision of $\bin_{k-2}$ rooted at $x_0^{01001^{3k-4}}$ and $x_0^{01101^{3k-4}}$, respectively, we deduce that $H_k[Y_k]$ is isomorphic to a subdivision of $\bin_{k-1}$ rooted at $x_0^{001^{3k-2}}$.
    Therefore, $Y_k$ satisfies the desired conditions.
\end{proof}

\subsection{$\obs(H,k)$}
We use the same labeling of vertices of $\obs(H,k)$ given as in the definition of $\obs(H,k)$.
As before, we first list the neighborhood of each vertex of $\obs(H,k)$.

\begin{lemma}\label{lem:nbdH}
    Let $k\geq 0$ and $G=\obs(H,k)$.
    For each $s\in \{0,1\}^{\leq k}$, if $|s|=k$, then
    \begin{align*}
        N_G(u^s_0)&=\{v^q_0\colon q\succcurlyeq s\},\\
        N_G(v^s_0)&=\{u^q_{k-|q|}\colon q=s\text{ or for some }i\in [|q|], s_i=1,q_i=0,\text{ and }s_j=q_j\text{ for all }j<i\}\\
        &\quad \cup \{w^q_{k-|q|}\colon q=s\text{ or for some }i\in [|q|], s_i=0,q_i=1,\text{ and }s_j=q_j\text{ for all }j<i\},\\
        N_G(w^s_0)&=\{v^q_0\colon q\preccurlyeq s\},
    \end{align*}
    and if $|s|<k$, then
    \begin{align*}
        N_G(u^s_{k-|s|})&=\{w^s_{k-|s|}\}\cup \{v^q_0\colon \text{ for some }i\in [|s|], s_i=0,q_i=1,\text{ and }s_j=q_j\text{ for all }j<i \},\\
        N_G(w^s_{k-|s|})&=\{u^s_{k-|s|}\}\cup \{v^q_0\colon \text{ for some }i\in [|s|], s_i=1,q_i=0,\text{ and }s_j=q_j\text{ for all }j<i \}.
    \end{align*}
    Thus, for $s,s'\in \{0,1\}^k$ with $s\prec s'$, we have $N_G(u^s_0)\supseteq N_G(u^{s'}_0)$.
\end{lemma}
\begin{proof}
    We proceed by induction on $k$.
    If $k=0$, then the statement is trivial.
    Now suppose that $k\geq 1$ and let $G'=\obs(H,k-1)$.
    Let $s\in \{0,1\}^{\leq k}$.
    If $s=\varepsilon$, then it is easy to check the statement holds, so suppose that $|s|\geq1$.
    Let $s'=s_2\cdots s_{|s|}\in \{0,1\}^{\leq k-1}$.
    By the induction hypothesis, if $|s|=k$, then $N_{G'}(u^{s'}_0)=\{v^{q'}_0\colon q'\succcurlyeq s'\}$, and if $|s|\leq k-1$, then $N_{G'}(u^{s'}_{k-1-|s'|})=\{w^{s'}_{k-1-|s'|}\}\cup \{v^{q'}_0\colon \text{ for some }i\in [|s'|], s'_i=0,q'_i=1,\text{ and }s'_j=q'_j\text{ for all }j<i \}$.
    By the definition of $\obs(H,k)$, if $s_1=0$,
    \begin{align*}
        N_G(u^s_{k-|s|})&=\{v^{s_1q'}_{0}\colon v^{q'}_{k-1-|q'|}\in N_{G'}(u^{s'}_{k-1-|s'|})\}\cup \{w^{s_1q'}_{k-1-|q'|}\colon w^{q'}_{k-1-|q'|}\in N_{G'}(u^{s'}_{k-1-|s'|})\}\\
        &\quad \cup \{v^{1q'}_{0}\colon q'\in \{0,1\}^{k-1}\},
    \end{align*}
    and if $s_1=1$, 
    \[N_G(u^s_{k-|s|})= \{v^{s_1q'}_{0}\colon v^{q'}_{k-1-|q'|}\in N_{G'}(u^{s'}_{k-1-|s'|})\}\cup \{w^{s_1q'}_{k-1-|q'|}\colon w^{q'}_{k-1-|q'|}\in N_{G'}(u^{s'}_{k-1-|s'|})\}.\]
    Now the conclusion for $N_G(u^s_{k-|s|})$ follows easily.
    Similarly, we can obtain the desired conclusion for $N_G(w^s_{k-|s|})$.

    By the construction of $\obs(H,k)$, $V_k$ is an independent set.
    Thus the neighbors of vertices in $V_k$ are contained in $U_k\cup W_k$.
    Therefore, the conclusion for $N_G(v^{r}_{0})$ with $r\in \{0,1\}^k$ follows from the results on $N_G(u^s_{k-|s|})$ and $N_G(w^s_{k-|s|})$.
\end{proof}

\begin{proposition}\label{prop:Hpivotgraph}
    Let $G=\obs(H,k)$.
    For each positive integer $k$, let $Z_k=\bigcup_{s\in \{0,1\}^k}\{u^s_0,v^s_0\}$ and let 
    \[H_k=G\wedge Z_k- (\{u^{0^k}_0\}\cup V_k\cup \{w^s_{0}\colon s\in \{0,1\}^k\}). \]
    For each $i\in \{0,1\}$, let $Y_i=\{u^{ir}_{k-1-|r|}\colon r\in \{0,1\}^{\leq k-1}\}\cup \{v^{ir}_0\colon r\in \{0,1\}^{k-1}\} \cup \{w^{ir}_{k-1-|r|}\colon r\in \{0,1\}^{\leq k-1}\}$.
    Then $H_1$ is a graph with three vertices $u^\varepsilon_1$, $w^\varepsilon_1$, and $u^1_0$, and one edge $u^\varepsilon_1w^\varepsilon_1$.
    If $k\geq 2$, let $\phi_i\colon V(\obs(H,k-1))\rightarrow V(\obs(H,k))$ be a function such that $\phi_i(u^s_{k-1-|s|})=u^{is}_{k-1-|s|}$, $\phi_i(v^s_0)=v^{is}_0$, and $\phi_i(w^s_{k-1-|s|})=w^{is}_{k-1-|s|}$.
    Then the following hold:
    \begin{enumerate}[label=(\roman*)]
        \item\label{item:h1} 
        The restriction of $\phi_i$ to $V(H_{k-1})$ is an isomorphism from $H_{k-1}$ to $H_k[Y_i\cap V(H_k)\setminus \{u^{10^{k-1}}_0\}]$.
        \item\label{item:h2} $Y_0\cap V(H_k)$ is anticomplete to $Y_1\cap V(H_k)\setminus \{u^{10^{k-1}}_0\}$ in $H_k$.
        \item\label{item:h3} $u^\varepsilon_kw^\varepsilon_k$ is an isolated edge in $H_k$.
\item\label{item:h4} $N_{H_k}(u^{10^{k-1}}_0)=\{u^{01^{m}}_{k-1-m}\colon m\leq k-2\}\cup \{ w^{10^{m}}_{k-1-m}\colon m\leq k-2 \}$.
        \item\label{item:h5} $V(H_k)=\phi_0(V(H_{k-1}))\cup \phi_1(V(H_{k-1}))\cup \{u^\varepsilon_k,w^\varepsilon_k,u^{10^{k-1}}_0\}$.
        \item\label{item:h6} $H_k$ protects $\sub(H,k)$.
    \end{enumerate}
\end{proposition}
\begin{proof}
    Suppose that $k\geq 2$.
    For each $i\in \{0,1\}$, let $Z_k^i=Z_k\cap Y_i$.
    By \zcref{cor:Matrixpivot}, $G\wedge Z_k=(G\wedge Z_k^1)\wedge Z_k^0$.
    Observe that by \zcref{lem:nbdH}, $N_G(Y_0)\cap (Z_k^1\cap U_k)=\emptyset$.
    By \zcref{lem:newpivot}, the adjacency between two vertices in $Y_0$ does not change by pivoting $Z_k^1$.
    Hence $(G\wedge Z_k^1)[Y_0]=G[Y_0]$.
    Note that $\phi_0$ is an isomorphism from $\obs(H,k-1)$ to $G[Y_0]$, where $Z_{k-1}$ is mapped to $Z_k^0$.
    Hence, $\phi_0$, restricted to $V(H_{k-1})$, is an isomorphism from $H_{k-1}$ to $H_k[Y_0\cap V(H_k)]$.
    Similarly, \zcref{cor:Matrixpivot} implies $G\wedge Z=(G\wedge Z_k^0)\wedge Z_k^1$, so $\phi_1$, restricted to $V(H_{k-1})$ is an isomorphism from $H_{k-1}$ to $H_k[Y_1\cap V(H_k)\setminus \{u^{10^{k-1}}_0\}]$.

    Now let us prove \ref{item:h2}.
    Suppose that $a\in Y_0\cap V(H_k)$ and $b\in Y_1\cap V(H_k)\setminus \{u_0^{10^{k-1}}\}$.
    Then by \zcref{lem:nbdH}, $a$ and $b$ are non-adjacent in $G$.
    We claim that $a$ and $b$ are non-adjacent in~$H_k$.
    
    If $a,b\notin Z_k$, then since $N_G(U_k\cap Z_k)\cap V(H_k)=\emptyset$, by \zcref{lem:newpivot}, $a$ and $b$ are non-adjacent in $H_k$.

    If $a\in U_k\cap Z_k$, then $a\neq u_0^{0^k}$, so by \zcref{lem:newpivot}, $N_{H_k}(a)$ is a subset of the symmetric difference of the closed neighborhoods of two vertices in $V_k\cap Y_0$.
    Note that in $G$, any two vertices in $V_k\cap Y_0$ have the same set of neighbors in $Y_1$ by \zcref{lem:nbdH}.
    Hence we have  $N_{H_k}(a)\subseteq Y_0$.

    If $b\in U_k\cap Z_k$, then by \zcref{lem:newpivot}, $N_{H_k}(b)$ is a subset of the symmetric difference of the closed neighborhoods of two vertices in $V_k\cap Y_1$.
    Observe that  in $G$, any two vertices in $V_k\cap Y_1$ have the same set of neighbors in $Y_0$ by \zcref{lem:nbdH}.
    Hence we have $N_{H_k}(b)\subseteq Y_1$.
    This proves \ref{item:h2}.

    Next, $u^\varepsilon_k w^\varepsilon_k$ is an isolated edge in $G$ and $u^\varepsilon_k,w^\varepsilon_k\not\in Z_k$, so $u^\varepsilon_kw^\varepsilon_k$ is an isolated edge in $H_k$, which proves \ref{item:h3}.
    Also it is easy to check \ref{item:h5}.

    By \zcref{lem:newpivot,lem:nbdH}, we have
    \begin{align*}
        N_{H_k}[u_0^{10^{k-1}}]&=V(H_k)\cap (N_{G}[v_0^{01^{k-1}}]\triangle N_{G}[v_0^{10^{k-1}}])\\
        &=\{u^{01^{m}}_{k-1-m}\colon m\leq k-1\}\cup \{ w^{10^{m}}_{k-1-m}\colon m\leq k-2 \}\cup \{u_0^{10^{k-1}}\},
    \end{align*} 
    which implies \ref{item:h4}.

    To prove \ref{item:h6}, we use induction on $k$.
    First, observe that each edge in $\sub(H,k)$ is not incident with $Z_k$.
    If $k=1$, it is easy to see that $H_k$ protects $\sub(H,k)$.
    Now suppose that $k\geq 2$.
    For each $r\in \{0,1\}^{\leq k-2}$, we have $u^r_{k-1-|r|}w^r_{k-1-|r|}\in E(H_{k-1})$ since $H_{k-1}$ protects $\sub(H,k-1)$.
    Then $\phi_0$ and $\phi_1$ are isomorphisms by \ref{item:h1}, so we have $u^{ir}_{k-1-|r|}w^{ir}_{k-1-|r|}\in E(H_k)$ for each $i\in \{0,1\}$.
    With \ref{item:h3}, this completes the proof.
\end{proof}

\begin{proposition}\label{prop:tree_in_H}
    For each $k\geq 2$, $\obs(H,k)$ has a pivot-minor isomorphic to a subdivision of $\bin_{k-2}$ protecting $\sub(H,k)$.
\end{proposition}
\begin{proof}
    Let $H_k$, $Y_0$, $Y_1$, $\phi_0$, and $\phi_1$ be as in \zcref{prop:Hpivotgraph}.
    
    First, for each $k\geq 2$, $u^\varepsilon_{k-1}w^\varepsilon_{k-1}$ is an isolated edge in $H_{k-1}$ by \zcref{prop:Hpivotgraph}, $\phi_0(u^\varepsilon_{k-1})=u^0_{k-1}$, and $\phi_0(w^\varepsilon_{k-1})=w^0_{k-1}$.
    Hence by \zcref{prop:Hpivotgraph}, for each $k\geq 2$, we have $N_{H_k}(u^0_{k-1})\cap \phi_0(V(H_{k-1}))=\{w^0_{k-1} \}$, $N_{H_k}(u^0_{k-1})\cap \phi_1(V(H_{k-1}))=\emptyset$, and $ u^{10^{k-1}}_0$ is adjacent to $u^0_{k-1}$.
    Thus $N_{H_k}(u^0_{k-1})=\{u^{10^{k-1}}_0,w^0_{k-1}\}$.
    Likewise, we have $N_{H_k}(w^0_{k-1})=\{u^0_{k-1}\}$, $N_{H_k}(u^1_{k-1})=\{w^1_{k-1}\}$, and $N_{H_k}(w^1_{k-1})=\{ u^{10^{k-1}}_0, u^1_{k-1} \}$.
    
    By repeating this argument, for each $k\geq 3$, we have
    \[\begin{array}{l l}
        N_{H_k}(u^{01}_{k-2})=\{ w^{01}_{k-2},u^{10^{k-1}}_0 \}, &\quad N_{H_k}(w^{01}_{k-2})=\{ u^{010^{k-2}}_0,u^{01}_{k-2} \},\\
        N_{H_k}(u^{10}_{k-2})=\{ u^{110^{k-2}}_0 ,w^{10}_{k-2} \}, &\quad N_{H_k}(w^{10}_{k-2})=\{ u^{10}_{k-2}, u^{10^{k-1}}_0 \}.\\
    \end{array}\]
    In particular, $u^{010^{k-2}}_0 w^{01}_{k-2} u^{01}_{k-2} u^{10^{k-1}}_0 w^{10}_{k-2} u^{10}_{k-2} u^{110^{k-2}}_0$ is an induced path in $H_k$ whose internal vertices except $u^{10^{k-1}}_0$ have degree $2$ in $H_k$.

    We claim that for each $k\geq 2$, $H_k-(\{w^{0^m}_{k-m}\colon m\leq k-1\}\cup \{u^{1^m}_{k-m}\colon m\leq k-1\} \cup \{u^0_{k-1},w^1_{k-1}\})$ contains an induced subdivision of $\bin_{k-2}$ rooted at $u^{10^{k-1}}_0$.
    We use induction on $k$.
    If $k=2$, the claim is trivial because $\bin_{0}$ is a tree with a single vertex.

    Now suppose that $k\geq 3$.
    Then by \zcref{prop:Hpivotgraph} and the induction hypothesis, $H_k$ contains two disjoint induced copies $H_k[X_0]$ and $H_k[X_1]$ of a subdivision of $\bin_{k-3}$ with
    \begin{itemize}
        \item the root of $H_k[X_0]$ is $u^{010^{k-2}}_0$ and the root of $H_k[X_1]$ is $u^{110^{k-2}}_0$,
        \item $X_0\subseteq Y_0\setminus ( \{ u^{01^m}_{k-1-m}\colon m\leq k-2 \}\cup \{w^{00^m}_{k-1-m}\colon  m\leq k-2\} \cup \{ u^{00}_{k-2}, w^{01}_{k-2} \})$, and
        \item $X_1\subseteq Y_1\setminus (\{u^{11^m}_{k-1-m}\colon m\leq k-2\}\cup\{ w^{10^{m}}_{k-1-m}\colon m\leq k-2 \}\cup\{ u^{10}_{k-2},w^{11}_{k-2},u^{10^{k-1}}_{0}\})$.
    \end{itemize}
    Moreover, by \zcref{prop:Hpivotgraph}, $X_0$, $X_1$, $\{u_0^{10^{k-1}}\}$ are pairwise anticomplete in $H_k$.
    As we observed previously, we have an induced path $u^{010^{k-2}}_0 w^{01}_{k-2} u^{01}_{k-2} u^{10^{k-1}}_0 w^{10}_{k-2} u^{10}_{k-2} u^{110^{k-2}}_0$ joining the roots of $H_k[X_0]$ and $H_k[X_1]$, so $H_k[X_0\cup X_1\cup \{ u^{01}_{k-2},u^{10}_{k-2},w^{01}_{k-2},w^{10}_{k-2},u^{10^{k-1}}_0 \}]$ is isomorphic to a subdivision of $\bin_{k-2}$ with a root $u^{10^{k-1}}_0$. 
    Moreover, it contains no vertices in $\{w^{0^m}_{k-m}\colon m\leq k-1\}\cup \{u^{1^m}_{k-m}\colon m\leq k-1\} \cup \{u^0_{k-1},w^1_{k-1}\}$.
    This completes the proof.
\end{proof}

\subsection{$\obs(I,k)$}
We use the same labeling of vertices of $\obs(I,k)$ given as in the definition of $\obs(I,k)$.
We first list the neighborhood of each vertex of $\obs(I,k)$.

\begin{lemma}\label{lem:nbdI}
    Let $k\geq 0$ and $G=\obs(I,k)$.
    For each $s\in \{0,1\}^{\leq k}$, if $|s|=k$,
    \begin{align*}
        N_G(u^s_0)&=\{v^q_0\colon s\preccurlyeq q\},\\
        N_G(v^s_0)&=\{u^q_{k-|q|}\colon s_i=q_i\text{ for all }i\in [|q|]\text{ or for some }i\in [|q|], s_i=1,q_i=0,\text{ and }s_j=q_j\text{ for all }j<i\}\\
        &\quad \cup \{w^q_{k-|q|}\colon\text{for some }i\in [|q|], s_i=1,q_i=0, \text{ and }s_j=q_j\text{ for all }j<i\},
    \end{align*}
    and if $|s|<k$,
    \begin{align*}
        N_G(u^s_{k-|s|})&=\{v^q_0\colon s_i=q_i\text{ for all }i\in [|s|]\text{ or for some }i\in [|s|], s_i=0,q_i=1,\text{ and }s_j=q_j\text{ for all }j<i \}\\
        &\quad \cup \{w^s_{k-|s|}\},\\
        N_G(w^s_{k-|s|})&=\{u^s_{k-|s|}\}\cup \{v^q_0\colon \text{ for some }i\in [|s|], s_i=0,q_i=1,\text{ and }s_j=q_j\text{ for all }j<i \}.
    \end{align*}
    Thus, for $s,s'\in \{0,1\}^k$ with $s\prec s'$, we have $N_G(u^s_0)\supseteq N_G(u^{s'}_0)$.
\end{lemma}
\begin{proof}
    We proceed by induction on $k$.
    If $k=0$, then the statement is trivial.
    Now suppose that $k\geq 1$ and let $G'=\obs(I,k-1)$.
    Let $s\in \{0,1\}^{\leq k}$.
    If $s=\varepsilon$, then it is easy to check the statement holds, so suppose that $|s|\geq1$.
    Let $s'=s_2\cdots s_{|s|}\in \{0,1\}^{\leq k-1}$.
    By the induction hypothesis, if $|s|=k$, then $N_{G'}(u^{s'}_0)=\{v^{q'}_0\colon s'\preccurlyeq q'\}$, and if $|s|\leq k-1$, then $N_{G'}(u^{s'}_{k-1-|s'|})=\{v^{q'}_0\colon \text{ for some }i\in [|s'|], s'_i=0,q'_i=1,\text{ and }s'_j=q'_j\text{ for all }j<i \}\cup \{w^{s'}_{k-1-|s'|}\}$.
    By the definition of $\obs(I,k)$, if $s_1=0$,
    \begin{align*}
        N_G(u^s_{k-|s|})&=\{v^{s_1q'}_{0}\colon v^{q'}_{0}\in N_{G'}(u^{s'}_{k-1-|s'|})\}\cup \{w^{s_1q'}_{k-1-|q'|}\colon w^{q'}_{k-1-|q'|}\in N_{G'}(u^{s'}_{k-1-|s'|})\}\\
        &\quad \cup \{v^{1q'}_{0}\colon q'\in \{0,1\}^{\leq k-1}\},
    \end{align*}
    and if $s_1=1$, 
    \[N_G(u^s_{k-|s|})= \{v^{s_1q'}_{0}\colon v^{q'}_{0}\in N_{G'}(u^{s'}_{k-1-|s'|})\}\cup \{w^{s_1q'}_{k-1-|q'|}\colon w^{q'}_{k-1-|q'|}\in N_{G'}(u^{s'}_{k-1-|s'|})\}.\]
    Now the conclusion for $N_G(u^s_{k-|s|})$ follows easily.

    Next, by the induction hypothesis, if $|s|\leq k-1$, then $N_{G'}(w^{s'}_{k-1-|s'|})=\{u^{s'}_{k-1-|s'|}\} \cup \{v^{q'}_0\colon \text{ for}\\ \text{some }i\in [|s'|],s'_i=0,q'_i=1,\text{ and }s'_j=q'_j\text{ for all }j<i\}$.
    Again by the definition of $\obs(I,k)$, if $s_1=0$,
    \begin{align*}
        N_G(w^s_{k-|s|})&=\{u^{s_1q'}_{k-1-|q'|}\colon u^{q'}_{k-1-|q'|}\in N_{G'}(w^{s'}_{k-1-|s'|})\}\cup \{v^{s_1q'}_{0}\colon v^{q'}_{0}\in N_{G'}(w^{s'}_{k-1-|s'|})\}\\
        &\quad \cup \{v^{1q'}_{0}\colon q'\in \{0,1\}^{\leq k-1}\},
    \end{align*}
    and if $s_1=1$,
    \[ N_G(w^s_{k-|s|})=\{u^{s_1q'}_{k-1-|q'|}\colon u^{q'}_{k-1-|q'|}\in N_{G'}(w^{s'}_{k-1-|s'|})\}\cup \{v^{s_1q'}_{0}\colon v^{q'}_{0}\in N_{G'}(w^{s'}_{k-1-|s'|})\}. \]
    Now the conclusion for $N_G(w^s_{k-|s|})$ follows easily.

    By the construction of $\obs(I,k)$, neighbors of $v^{r}_{0}$ are contained in $U_k\cup W_k$.
    Therefore, the conclusion for $N_G(v^{r}_{0})$ follows from the results on $N_G(u^s_{k-|s|})$ and $N_G(w^s_{k-|s|})$.
\end{proof}

\begin{proposition}\label{prop:Ipivotgraph}
    Let $k\geq 1$ and $G=\obs(I,k)$.
    Let $Z_k=\bigcup_{s\in \{0,1\}^k}\{u^s_0,v^s_0\}$ and let 
    \[H_k=G\wedge Z_k- V_k. \]
    Then $H_1$ is a graph with four vertices $u^\varepsilon_1$, $w^\varepsilon_1$, $u^0_0$, and $u^1_0$, and two edges $u^\varepsilon_1w^\varepsilon_1$ and $u^\varepsilon_1u^0_0$.
    
    For each $i\in \{0,1\}$, let $Y_i=\{u^{ir}_{k-1-|r|}\colon r\in \{0,1\}^{\leq k-1}\}\cup \{v^{ir}_0\colon r\in \{0,1\}^{k-1}\} \cup \{w^{ir}_{k-1-|r|}\colon r\in \{0,1\}^{\leq k-2}\}$.
    If $k\geq 2$, let $\phi_i\colon V(\obs(I,k-1))\rightarrow V(\obs(I,k))$ be a function such that $\phi_i(u^s_{k-1-|s|})=u^{is}_{k-1-|s|}$, $\phi_i(v^s_0)=v^{is}_0$, and $\phi_i(w^s_{k-1-|s|})=w^{is}_{k-1-|s|}$.
    Then the following hold:
    \begin{enumerate}[label=(\roman*)]
        \item\label{item:i1} 
        The restriction of $\phi_i$ to $V(H_{k-1})$ is an isomorphism from $H_{k-1}$ to $H_k[Y_i\cap V(H_k)]$.
        \item\label{item:i2} $Y_0\cap V(H_k)$ is anticomplete to $Y_1\cap V(H_k)\setminus \{u^{10^{k-1}}_0\}$ in $H_k$.
        \item\label{item:i3} $N_{H_k}(u^\varepsilon_k)=\{u^{0^k}_0,w^\varepsilon_k\}$ and $N_{H_k}(w^\varepsilon_k)=\{u^\varepsilon_k\}$.
        \item\label{item:i4} $N_{H_k}(u^{10^{k-1}}_0)=\{u^{10^{m}}_{k-1-m}\colon m\leq k-2\}\cup \{ w^{01^{m}}_{k-1-m}\colon m\leq k-2 \}$.
        \item\label{item:i5} $V(H_k)=\phi_0(V(H_{k-1}))\cup \phi_1(V(H_{k-1}))\cup \{u^\varepsilon_k,w^\varepsilon_k\}$.
        \item\label{item:i6} $H_k$ protects $\sub(I,k)$.
    \end{enumerate}
\end{proposition}
\begin{proof}
    Suppose that $k\geq 2$.
    For each $i\in \{0,1\}$, let $Z_k^i=Z_k\cap Y_i$.
    By \zcref{cor:Matrixpivot}, $G\wedge Z=(G\wedge Z_k^1)\wedge Z_k^0$.
    Observe that by \zcref{lem:nbdI}, $N_G(Y_0)\cap (Z_k^1\cap U_k)=\emptyset$.
    By \zcref{lem:newpivot}, the adjacency between two vertices in $Y_0$ does not change by pivoting $Z_k^1$.
    Hence $(G\wedge Z_k^1)[Y_0]=G[Y_0]$.
    Note that $\phi_0$ is an isomorphism from $\obs(I,k-1)$ to $G[Y_0]$, where $Z_{k-1}$ is mapped to $Z_k^0$.
    Hence, $\phi_0$ restricted to $V(H_{k-1})$ is an isomorphism from $H_{k-1}$ to $H_k[Y_0\cap V(H_k)]$.
    Similarly, \zcref{cor:Matrixpivot} implies $G\wedge Z=(G\wedge Z_k^0)\wedge Z_k^1$ and  since $N_G(Y_1)\cap (Z^0_k\cap V_k)=\emptyset $, $\phi_1$ restricted to $V(H_{k-1})$ is an isomorphism from $H_{k-1}$ to $H_k[Y_1\cap V(H_k)]$ by \zcref{lem:newpivot}.

    Now let us prove \ref{item:i2}.
    Suppose that $a\in Y_0\cap V(H_k)$ and $b\in Y_1\cap V(H_k)\setminus \{u_0^{10^{k-1}}\}$.
    Then by \zcref{lem:nbdI}, $a$ and $b$ are non-adjacent in $G$.
    We claim that $a$ and $b$ are non-adjacent in~$H_k$.
    
    If $a,b\notin Z_k$, then since $N_G(U_k\cap Z_k)\cap V(H_k)=\emptyset$, by \zcref{lem:newpivot}, $a$ and $b$ are non-adjacent in $H_k$.

    If $a\in U_k\cap Z_k$, then by \zcref{lem:newpivot}, $N_{H_k}(a)$ is either a subset of a closed neighborhood of a vertex in $V_k\cap Y_0$ or a subset of the symmetric difference of the closed neighborhoods of two vertices in $V_k\cap Y_0$.
    Note that in $G$, vertices in $V_k\cap Y_0$ do not have neighbors in $Y_1$ by \zcref{lem:nbdI}.
    Hence we have $N_{H_k}(a)\subseteq Y_0$.

    If $b\in U_k\cap Z_k$, then by \zcref{lem:newpivot}, $N_{H_k}(b)$ is a subset of the symmetric difference of the closed neighborhoods of two vertices in $V_k\cap Y_1$.
    Observe that  in $G$, any two vertices in $V_k\cap Y_1$ have the same set of neighbors in $Y_0$ by \zcref{lem:nbdI}.
    Hence we have $N_{H_k}(b)\subseteq Y_1$.
    This proves \ref{item:i2}.
    
    The unique neighbor of $w^\varepsilon_k$ in $G$ is $u^\varepsilon_k$ and $u^\varepsilon_k,w^\varepsilon_k\notin Z_k$, so we have $N_{H_k}(w^\varepsilon_k)=\{u^\varepsilon_k\}$.
    Next, by definition, $N_G(u^\varepsilon_k)=V_k\cup \{w^\varepsilon_k\}$.
    By \zcref{lem:newpivot}, $u^\varepsilon_k\in N_{H_k}(u_0^{0^k})$ and $u^\varepsilon_k\notin N_{H_k}(u_0^{s})$ for all $s\in \{0,1\}^k\setminus \{ 0^k\}$.
    Moreover, $N_G(U_k\cap Z_k)\cap (V(H_k)\setminus ((U_k\cap Z_k)\cup \{w^\varepsilon_k\}))=\emptyset$ and $N_G(U_k\cap Z_k)\cap\{u^\varepsilon_k\}=\emptyset$, so by \zcref{lem:newpivot}, $u^\varepsilon_k$ and vertices in $V(H_k)\setminus ((U_k\cap Z_k)\cup \{w^\varepsilon_k\})$ are non-adjacent in~$H_k$.
    This proves \ref{item:i3}.
    Also it is easy to check \ref{item:i5}.

    By \zcref{lem:newpivot,lem:nbdI},
    \begin{align*}
        N_{H_k}[u_0^{10^{k-1}}]&=V(H_k)\cap (N_{G}[v_0^{01^{k-1}}]\triangle N_{G}[v_0^{10^{k-1}}])\\
        &=\{u^{10^{m}}_{k-1-m}\colon m\leq k-1\}\cup \{ w^{01^{m}}_{k-1-m}\colon m\leq k-2 \}\cup \{u_0^{10^{k-1}}\},
    \end{align*}
    which proves \ref{item:i4}.
    
    Lastly, to prove \ref{item:i6}, we use induction on $k$.
    First, observe that each edge in $\sub(I,k)$ is not incident with $Z_k$.
    If $k=1$, it is easy to see that $H_k$ protects $\sub(I,k)$.
    Now suppose that $k\geq 2$.
    For each $r\in \{0,1\}^{\leq k-2}$, we have $u^r_{k-1-|r|}w^r_{k-1-|r|}\in E(H_{k-1})$ since $H_{k-1}$ protects $\sub(I,k-1)$.
    Then $\phi_0$ and $\phi_1$ are isomorphisms by \ref{item:i1}, so we have $u^{ir}_{k-1-|r|}w^{ir}_{k-1-|r|}\in E(H_k)$ for each $i\in \{0,1\}$.
    With \ref{item:i3}, this completes the proof.
\end{proof}

\begin{proposition}\label{prop:tree_in_I}
    For each $k\geq 2$, $\obs(I,k)$ has a pivot-minor isomorphic to a subdivision of~$\bin_{k-2}$ protecting $\sub(I,k)$.
\end{proposition}
\begin{proof}
    Let $H_k$, $Y_0$, $Y_1$, $\phi_0$, and $\phi_1$ be as in \zcref{prop:Ipivotgraph}.
    
    For each $k\geq 2$, we have $N_{H_{k-1}}(u^\varepsilon_{k-1})=\{u^{0^{k-1}}_0,w^{\varepsilon}_{k-1}\}$ by \zcref{prop:Ipivotgraph} and $\phi_0(u^\varepsilon_{k-1})=u^0_{k-1}$.
    Hence by \ref{item:i2} and \ref{item:i4} of \zcref{prop:Ipivotgraph}, we have $N_{H_{k}}(u^0_{k-1})\cap \phi_0(V(H_{k-1}))=\{u^{00^{k-1}}_0,w^{0}_{k-1}\}$ and $N_{H_{k}}(u^0_{k-1})\cap \phi_1(V(H_{k-1}))=\emptyset$.
    Thus $N_{H_{k}}(u^0_{k-1})=\{u^{00^{k-1}}_0,w^{0}_{k-1}\}$.
    Similarly, we have
    \[
     N_{H_k}(w^0_{k-1})=\{u^{10^{k-1}}_0,u^{0}_{k-1}\}, \quad N_{H_k}(u^1_{k-1})=\{u^{10^{k-1}}_0,w^{1}_{k-1}\}, \text{ and }\quad N_{H_k}(w^1_{k-1})=\{u^{1}_{k-1}\}.
    \]
    
    By repeating this argument, for each $k\geq 3$, we have
    \[\begin{array}{l l}
        N_{H_k}(u^{01}_{k-2})=\{ u^{010^{k-2}}_0 ,w^{01}_{k-2}\}, &\quad N_{H_k}(w^{01}_{k-2})=\{ u^{10^{k-1}}_0,u^{01}_{k-2} \},\\
        N_{H_k}(u^{10}_{k-2})=\{ u^{10^{k-1}}_0 ,w^{10}_{k-2} \}, &\quad N_{H_k}(w^{10}_{k-2})=\{ u^{10}_{k-2}, u^{110^{k-2}}_0 \}.\\
    \end{array}\]
    In particular, $u^{010^{k-2}}_0 u^{01}_{k-2} w^{01}_{k-2} u^{10^{k-1}}_0 u^{10}_{k-2} w^{10}_{k-2} u^{110^{k-2}}_0$ is an induced path in $H_k$ whose internal vertices except $u^{10^{k-1}}_0$ have degree $2$ in $H_k$.

    We claim that for each $k\geq 2$, $H_k-(\{u^{0^m}_{k-m}\colon m\leq k\}\cup \{w^{1^m}_{k-m}\colon m\leq k-1\} \cup \{u^1_{k-1},w^0_{k-1}\})$ contains an induced subdivision of $\bin_{k-2}$ rooted at $u^{10^{k-1}}_0$.
    We use induction on $k$.
    If $k=2$, the claim is trivial because $\bin_0$ is a tree with a single vertex.

    Now suppose that $k\geq 3$.
    Then by \zcref{prop:Ipivotgraph} and the induction hypothesis, $H_k$ contains two disjoint induced copies $H_k[X_0]$ and $H_k[X_1]$ of a subdivision of $\bin_{k-3}$ with
    \begin{itemize}
        \item the root of $H_k[X_0]$ is $u^{010^{k-2}}_0$ and the root of $H_k[X_1]$ is $u^{110^{k-2}}_0$,
        \item $X_0\subseteq Y_0\setminus ( \{ u^{00^m}_{k-1-m}\colon m\leq k-2 \}\cup \{w^{01^m}_{k-1-m}\colon m\leq k-2\} \cup \{ u^{01}_{k-2},w^{00}_{k-2} \})$, and
        \item $X_1\subseteq Y_1\setminus (\{u^{10^m}_{k-1-m}\colon m\leq k-2\}\cup\{ w^{11^{m}}_{k-1-m}\colon m\leq k-2 \}\cup\{u^{11}_{k-2}, w^{10}_{k-2},u^{10^{k-1}}_0\})$.
    \end{itemize}
    Moreover, by \zcref{prop:Ipivotgraph}, $X_0$, $X_1$, and $\{u^{10^{k-1}}_0\}$ are pairwise anticomplete in $H_k$.
    As previously observed, we have an induced path $u^{010^{k-2}}_0 u^{01}_{k-2} w^{01}_{k-2} u^{10^{k-1}}_0 u^{10}_{k-2} w^{10}_{k-2} u^{110^{k-2}}_0$ joining the roots of $H_k[X_0]$ and $H_k[X_1]$, so $H_k[X_0\cup X_1\cup \{ u^{01}_{k-2},u^{10}_{k-2},w^{01}_{k-2},w^{10}_{k-2},u^{10^{k-1}}_0 \}]$ is isomorphic to a subdivision of $\bin_{k-2}$ rooted at $u^{10^{k-1}}_0$.
    Moreover, it contains no vertices in $\{u^{0^m}_{k-m}\colon m\leq k\}\cup \{w^{1^m}_{k-m}\colon m\leq k-1\} \cup \{u^1_{k-1},w^0_{k-1}\}$.
    This completes the proof.
\end{proof}

\section{Proof of the main theorem}\label{sec:Finalproof}

The following proposition summarizes the two previous sections.

\begin{proposition}\label{prop:Finding_tree_summary}
    Let $k$ be a non-negative integer and let $G=\obs(O,4k+4)$ for some $O\in \mathcal{O}$.
    Then $G$ has a vertex-minor isomorphic to $\bin_k$.
    In particular, if $O\notin \{B,\overline{F}\}$, then $G$ has a pivot-minor isomorphic to a subdivision of $\bin_k$ protecting $\sub(O,4k+4)$ and if $O\in \{B,\overline{F}\}$, then $G$ has a pivot-minor isomorphic to $\obs(B,k)$ protecting $\sub(O,4k+4)$.
\end{proposition}
\begin{proof}
    $\mathsf{Bin}_0$ is a single vertex graph, so we may assume that $k\geq 1$.
    The following table summarizes the result of \zcref{sec:findingtree,sec:halfgraph} for each $k\geq 4$.
    
    \begin{center}
    \renewcommand{\arraystretch}{1.25}
    \begin{tabular}{| c | l || c | l |} 
    \hline
    Obstruction & \multicolumn{1}{c||}{Pivot-minor} & Obstruction & \multicolumn{1}{c|}{Pivot-minor}\\
    \hline\hline
    $\obs(A,k)$ & $\bin_{k}$ & $\obs(B,k)$ & $\obs(B,k)$ \\
    \hline
    $\obs(C,k)$ & $\bin_{\lfloor \frac{k}{2}\rfloor}$ &  $\obs(D,k)$ & $I(\bin_{\lfloor \frac{k-1}{2} \rfloor})$ \\ 
     \hline
    $\obs(E,k)$ & subdivision of $\bin_{k-2}$ & $\obs(F,k)$ & $I(\bin_{\lfloor \frac{k-3}{2} \rfloor})$ \\
     \hline
    $\obs(\overline{F},k)$ & $\obs(B,\lfloor \frac{k-4}{4} \rfloor)$ & $\obs(G,k)$ & subdivision of $\bin_{\lfloor \frac{k}{3} \rfloor -1}$ \\
     \hline
    $\obs(\overline{G},k)$ & subdivision of $\bin_{\lfloor\frac{k}{3}\rfloor-1}$ & $\obs(H,k)$ & subdivision of $\bin_{k-2}$\\
     \hline
    $\obs(I,k)$ & subdivision of $\bin_{k-2}$  \\
    \cline{1-2}
    \end{tabular}
    \end{center}
    Note that if $O\in \{C,D,F,\overline{F}\}$, then $\sub(O,4k+4)=\emptyset$, so any pivot-minor of $\obs(O,4k+4)$ protects $\sub(O,4k+4)$.
    Moreover, $\obs(B,4k+4)$ contains $\obs(B,k)$ as an induced subgraph, so $\obs(B,4k+4)$ contains a pivot-minor isomorphic to $\obs(B,k)$ protecting $\sub(B,4k+4)$. 

    Now it is easy to check that if $O\notin \{B,\overline{F}\}$, then $\obs(O,4k+4)$ has a pivot-minor isomorphic to a subdivision of $\bin_k$ protecting $\sub(O,4k+4)$, and if $O\in \{B,\overline{F}\}$, then $\obs(O,4k+4)$ has a pivot-minor isomorphic to $\obs(B,k)$ protecting $\sub(O,4k+4)$.
    Since each subdivision of $\bin_k$ and $\obs(B,k)$ has a vertex-minor isomorphic to $\bin_k$ by \zcref{prop:tree_in_B}, this completes the proof.
\end{proof}

We now prove our main theorem, which we restate here.

\getkeytheorem{thm:Main_Tree}
\begin{proof}
    Let $\mathcal{C}$ be a class of graphs that have no vertex-minors isomorphic to $T$.
    Since $T$ is a circle graph, by \zcref{thm:rwGridTheorem}, $\mathcal{C}$ has bounded rank-width.
    Suppose that $\mathcal{C}$ has unbounded linear rank-width.
    By \zcref{thm:The_blackbox}, there exist $t$ and an obstruction $O\in \mathcal{O}$ such that for every $m\geq 0$, some graph in $\mathcal{C}$ contains an induced subgraph isomorphic to a $t$-flipped graph of some subdivision of $\obs(O,m)$.
    
    Let $m\geq 20|V(T)|+4\lceil\log_2(t+1)\rceil+4$.
    Then there is a graph $G$ in $\mathcal{C}$ that contains an induced subgraph isomorphic to a $t$-flipped graph $H$ of some subdivision $H'$ of $\obs(O,m)$.
    By \zcref{prop:Finding_tree_summary}, $H'$ has a vertex-minor isomorphic to $\bin_{5|V(T)|+\lceil\log_2(t+1)\rceil}$.
    Hence by \zcref{Cor:undoingkflip}, $H$ has a vertex-minor isomorphic to $\bin_{5|V(T)|}$.
    Since $\bin_{5|V(T)|}$ has a vertex-minor isomorphic to~$T$ by \zcref{lem:Every_tree}, $H$ also has a vertex-minor isomorphic to $T$.
    Therefore, $G$ has a vertex-minor isomorphic to $T$, which contradicts the definition of $\mathcal{C}$.
\end{proof}

\paragraph{Acknowledgements.}
We would like to thank Miko{\l}aj Boja\'{n}czyk and Pierre Ohlmann for answering questions about their result.
We would also like to thank Eunjung Kim for helpful discussion.

\paragraph{AI disclosure.}
No proof of this paper is generated by AI.
Although the authors experimented with early ideas for \zcref{sec:kflip} with ChatGPT 5.6 Sol, the authors found an alternative simpler proof without AI assistance, which shortened and changed \zcref{sec:kflip} significantly.
Claude Opus 5.5 and ChatGPT 5.6 Sol model were used only for proofreading and spell-checking.
Claude Opus 5.5 was used to redraw figures initially drawn by the authors.

\bibliographystyle{amsplain}
\providecommand{\bysame}{\leavevmode\hbox to3em{\hrulefill}\thinspace}
\providecommand{\MR}{\relax\ifhmode\unskip\space\fi MR }
\providecommand{\MRhref}[2]{\href{http://www.ams.org/mathscinet-getitem?mr=#1}{#2}
}
\providecommand{\href}[2]{#2}

\end{document}